\pdfoutput=1 
\documentclass[11pt,letterpaper]{article}
\usepackage{MathStyle}
\usepackage[long]{PaperStyle} 

\usepackage{tikz}
\usepackage{pgfplots}
\usepackage{float} 
\usepackage{needspace} 
\pgfplotsset{compat=1.18}
\usetikzlibrary{patterns}
\colorlet{PDblue}{LinkBlue} 
\colorlet{PDgreen}{green!55!black}
\colorlet{PDorange}{orange}

\DeclareMathOperator{\disp}{disp}               
\DeclareMathOperator{\rd}{rd}                   
\DeclareMathOperator{\Nm}{N}                    
\newcommand{\cube}{[0,1]^d}                     
\newcommand{\F}{\mathbb{F}}                     
\newcommand{\OK}{\mathcal{O}_K}                 
\newcommand{\clamp}[1]{\kappa_{#1}}             
\newcommand{\vol}[1]{\lvert #1\rvert}           

\title{A Phase Diagram for Inverse Dispersion}
\author{Nicola Wengiel}
\affiliation{Department of Mathematics, FAU Erlangen-N\"urnberg}
\email{nicola.wengiel@fau.de}
\hypersetup{pdftitle={A Phase Diagram for Inverse Dispersion},pdfauthor={Nicola Wengiel}}

\begin{document}
\maketitle
\begin{abstract}
The inverse dispersion $N(\eps,d)$ is the smallest number of points needed to meet every axis-parallel box of volume greater than $\eps$ in the $d$-dimensional unit cube. We study its growth as $d\to\infty$ and $\eps\downarrow0$ together. For polynomial thresholds $\eps=d^{-\alpha}$ with fixed $\alpha>0$, we determine the power of $d$ that gives the order of $N(\eps,d)$ up to constant factors. The resulting exponent is a continuous piecewise linear function of $\alpha$ with infinitely many linear pieces. In particular, $N(1/d,d)\asymp d^{5/3}$, closing the gap between the previous lower bound of order $d^{3/2}$ and the upper bound of order $d^2\log\log d$. When $\alpha$ grows with $d$, $N(\eps,d)$ first reaches order $d/\eps$ in the quasipolynomial window $\alpha=\log_2\log(2d)+O(1)$.

These results suggest an explicit formula for $N(\eps,d)$, which we prove to be accurate to within a factor of $O(\log d)$ uniformly for $d\ge2$ and $0<\eps\le1/4$. The formula gives the correct order uniformly throughout this range if and only if the D'yachkov--Rykov lower bound on the ground-set size of cover-free families is sharp up to an absolute constant factor and the asymptotic dispersion constant $\lim_{\eps\downarrow0}\eps N(\eps,d)$ is $O(d)$. We improve Bukh and Chao's $O(d^2\log d)$ upper bound for this constant to $O(d\log d)$, which is within a logarithmic factor of the known linear lower bound.
\end{abstract}
\makepapercontents

\section{Introduction}
\label{sec:Introduction}

How many points must we place in the unit cube $\cube$ to hit every open axis-parallel box of volume greater than $\eps$? A \emph{box} is a product $B=\prod_{i=1}^d(a_i,b_i)$ of open intervals with $0\le a_i<b_i\le1$, and $\vol B$ denotes its volume. The \emph{dispersion} $\disp(P)$ of a finite set $P\subset\cube$ is the largest volume of a box in $\cube$ that contains no point of $P$, and the \emph{minimal dispersion} $\disp^*(n,d)$ is the smallest dispersion of an $n$-point set in $\cube$. This minimum is attained \cite[Section~1.1]{Sosnovec18}, so an $n$-point set meeting every box of volume greater than $\eps$ exists if and only if $\disp^*(n,d)\le\eps$. The answer to our question is therefore the \emph{inverse dispersion}
\begin{equation*}
    N(\eps,d)\coloneqq\min\set{n\in\N:\disp^*(n,d)\le\eps}.
\end{equation*}
We study this quantity for $d\ge2$ and $0<\eps<1$. Throughout, $\log$ denotes the natural logarithm. Rote and Tichy \cite{RoteTichy96} survey dispersion for several families of test sets. Here the test sets are axis-parallel boxes in the unit cube. Other examples include periodic axis-parallel boxes on the torus \cite{ArmanLitvak24} and spherical caps on the unit sphere \cite{LSS26}. The Danzer--Rogers problem asks the corresponding question for convex sets. For fixed $d$, one may equivalently consider boxes of arbitrary orientation, up to a dimension-dependent rescaling of the volume threshold \cite[Question~5.3 and Proposition~5.4]{SolomonWeiss16}. The axis-parallel problem is closely related to the largest empty box problem of computational geometry \cite{DumitrescuJiang13}, and its dependence on the dimension became important through the approximation of high-dimensional rank-one tensors \cite{BDDG14,NovakRudolf16,KriegRudolf19}. Temlyakov showed that a single point set of small dispersion gives a Marcinkiewicz-type discretization of the uniform norm of multivariate trigonometric polynomials simultaneously for all dyadic frequency rectangles of a given size \cite[Theorem~2.2]{Temlyakov18}. During the past decade, the axis-parallel dispersion problem has been studied intensively, with upper bounds in \cite{Rudolf18,Sosnovec18,UllrichVybiral18,Litvak21,LitvakLivshyts22,MacKay22,BukhChao22,ArmanLitvak24} and lower bounds in \cite{AHR17,BukhChao22,TVV24,TVV25}. Most of these results concern one of two classical regimes, in which one of the two parameters is fixed.

\paragraph{Two classical regimes.}
For fixed $d$ and $\eps\downarrow0$, the inverse dispersion $N(\eps,d)$ grows on the order of $1/\eps$. More precisely, the \emph{asymptotic dispersion constant}
\begin{equation}\label{eq:DefEll}
    \ell_d\coloneqq\lim_{\eps\downarrow0}\eps N(\eps,d)=\sup_{0<\eps<1}\eps N(\eps,d)
\end{equation}
exists by \cref{lem:Stripes}. Its order of growth in $d$ remains open. Aistleitner, Hinrichs and Rudolf \cite{AHR17} showed that $\ell_d$ grows at least logarithmically in $d$, while Larcher's construction in \cite{AHR17} gives an exponential upper bound. Bukh and Chao \cite{BukhChao22} improved both bounds to
\begin{equation}\label{eq:BukhChao}
    c\,d\le\ell_d\le C\,d^2\log d.
\end{equation}
\Cref{thm:Ell} gives $\ell_d\le(2+o(1))\,d\log d$, which improves the upper bound by a factor of order $d$; a logarithmic gap to the linear lower bound remains. Bukh and Chao suspect that the true order is $d\log d$. Litvak \cite[\S1.2]{Litvak21} recalls that $N(\eps,d)\asymp d/\eps$ was a natural conjecture in view of the corresponding bounds in the periodic setting, and that Sosnovec's bound $N(\eps,d)\le C_\eps\log d$ for fixed $\eps<1/4$ \cite{Sosnovec18} came as a surprise. It remains open whether $\ell_d=O(d)$, that is, whether $N(\eps,d)\lesssim d/\eps$ for all $\eps$ with an absolute constant.

For fixed $0<\eps\le1/4$ and $d\to\infty$, the inverse dispersion $N(\eps,d)$ grows on the order of $\log d$ \cite{AHR17,Sosnovec18}, while for fixed $\eps>1/4$ it stays bounded in $d$ \cite{Sosnovec18}. For $\eps\le1/4$ the interest lies in the sharp dependence of the implicit constants on $\eps$. Litvak \cite[Theorem~1.2]{Litvak21} saved a factor $\log(1/\eps)$ in the upper bound $C\eps^{-2}\log^2(1/\eps)\log d$ of Ullrich and Vyb\'iral \cite{UllrichVybiral18}, and Trödler, Volec and Vyb\'iral \cite{TVV24} proved a matching lower bound up to a factor $\log^2(1/\eps)$. Together, these bounds give
\begin{equation}\label{eq:FixedEps}
    c\,\frac{\log d}{\eps^2\log(1/\eps)}\;\le\;N(\eps,d)\;\le\;C\,\frac{\log d\,\log(1/\eps)}{\eps^2}.
\end{equation}
The lower bound holds for $1/(4\sqrt d)\le\eps\le1/4$ and the upper bound for $(\log d)/d\le\eps\le1/2$. For all sufficiently large $d$, \cref{prop:FirstPhase} removes the factor $\log(1/\eps)$ from the upper bound throughout the latter range. The uniform formula proposed in \cref{sec:MainResults} predicts that the lower bound gives the correct dependence on $\eps$ up to absolute constants.

\paragraph{Both parameters varying.}
How does $N(\eps,d)$ grow when $d$ increases and $\eps$ decreases at the same time? The diagonal $\eps=1/d$ shows how far apart the known bounds are. On the upper side, Rudolf \cite{Rudolf18} proved an upper bound of order $d\eps^{-1}\log(1/\eps)$, and Litvak \cite[Theorem~1.1]{Litvak21} improved it; the two parts of his theorem combine to $N(\eps,d)\le C\eps^{-1}(d\log\log(2/\eps)+\log d\,\log(1/\eps))$ for $0<\eps\le1/2$. Litvak and Livshyts \cite{LitvakLivshyts22} improved the additive term, proving $N(\eps,d)\le C\eps^{-1}(d\log\log(8/\eps)+\log(1/\eps))$ for $0<\eps\le1/2$, and Arman and Litvak \cite{ArmanLitvak24} removed it, obtaining $N(\eps,d)\le16e\,d\eps^{-1}\log\log(8/\eps)$ for $0<\eps<1$. On the lower side, Trödler, Volec and Vyb\'iral \cite{TVV25} obtain, for every fixed $k$, bounds of orders $\eps^{-(k+1)/k}$ and $d^{k/(k+1)}\eps^{-1}$ in suitable ranges. The result of Bukh and Chao implies a lower bound of order $d/\eps$ for $\eps\le(8d)^{-d}$. For sufficiently large $d$, \cite[Theorem~2(ii)]{TVV25} with $k=1$ and \cite[Theorem~1.1(ii)]{Litvak21} give
\begin{equation}\label{eq:DiagonalBefore}
    c\,d^{3/2}\le N(1/d,d)\le C\,d^2\log\log d .
\end{equation}

We close the gap in \eqref{eq:DiagonalBefore} by proving that $N(1/d,d)\asymp d^{5/3}$. On the diagonal, growth is already polynomial in $d$, well above the logarithmic growth seen at fixed small $\eps$. Yet $N(1/d,d)$ is still a factor of order $d^{1/3}$ below the scale $d/\eps=d^2$.

To trace the transition to this scale, we first consider the polynomial thresholds $\eps=d^{-\alpha}$, with the diagonal corresponding to $\alpha=1$. For every fixed $\alpha>0$ we determine the sharp order of $N(d^{-\alpha},d)$ and identify infinitely many phases as $\alpha$ varies. We then determine the quasipolynomial scale at which $N(\eps,d)$ first reaches order $d/\eps$. Building on these results, we give an explicit formula that describes $N(\eps,d)$ within a factor of $O(\log d)$ for all $d\ge2$ and $0<\eps\le1/4$. We show that this formula is sharp up to absolute constants if and only if two open problems have positive answers, one concerning disjunct matrices and the other the asymptotic dispersion constant.

\subsection{Main results}
\label{sec:MainResults}

Why does the exponent $5/3$ appear on the diagonal? We sketch the upper bound for $\eps=1/d$ up to logarithmic factors. Choose boundary strips $[0,x]$ and $[1-x,1]$ in every coordinate, with $d^{-1}<x<d^{-1/2}$. A box of volume larger than $1/d$ has at most one side interval contained in a boundary strip, since two such intervals would give volume at most $x^2<1/d$. For boxes without such a side we use Litvak's clamping, which restricts every coordinate to $[x,1-x]$; every side interval of length larger than $1-x$ contains this inner interval, and about $d/x$ points in $[x,1-x]^d$ suffice. If one side lies in a boundary strip, we take a point set for the larger volume threshold $1/(dx)$ and scale it back into that strip; its size is quadratic in $dx$, and one copy for each coordinate and each end gives the second cost $d(dx)^2$. For $x=d^{-2/3}$ both costs equal $d^{5/3}$. How does this balance change at other polynomial volume thresholds?

\paragraph{The polynomial regime.}
Let $T=1/\eps$ denote the reciprocal volume threshold. Write $T=d^\alpha$, so that $\alpha=\log T/\log d$. The \emph{phase boundaries} $\alpha_k$ and the \emph{phase formulas} $P_k$ are
\begin{equation}\label{eq:Defbk}
    \alpha_0\coloneqq0,\qquad \alpha_k\coloneqq k-1+2^{-k},\qquad P_k(d,T)\coloneqq dT\,(T/d^k)^{1/(2^k-1)}\qquad(k\ge1).
\end{equation}
The \emph{$k$th phase} is $\alpha_{k-1}<\alpha\le\alpha_k$, and for fixed $\alpha$ in this phase the order of $N(1/T,d)$ is given by $P_k$. In the first phase, $P_1(d,T)=T^2$. In the second phase, the diagonal construction at volume threshold $1/T$ suggests the costs $T/x$ and $d(Tx)^2$. Balancing them gives $P_2(d,T)=d^{1/3}T^{4/3}$, which equals $d^{5/3}$ at $T=d$.

\begin{theorem}[Polynomial regime]
    \label{thm:Polynomial}
    For every integer $k\ge1$ and every $\alpha\in(\alpha_{k-1},\alpha_k]$, there are constants $c_\alpha,C_\alpha>0$ such that, for every $d\ge2$ and $T=d^\alpha$,
    \begin{equation*}
        c_\alpha P_k(d,T)\le N(1/T,d)\le C_\alpha P_k(d,T).
    \end{equation*}
\end{theorem}

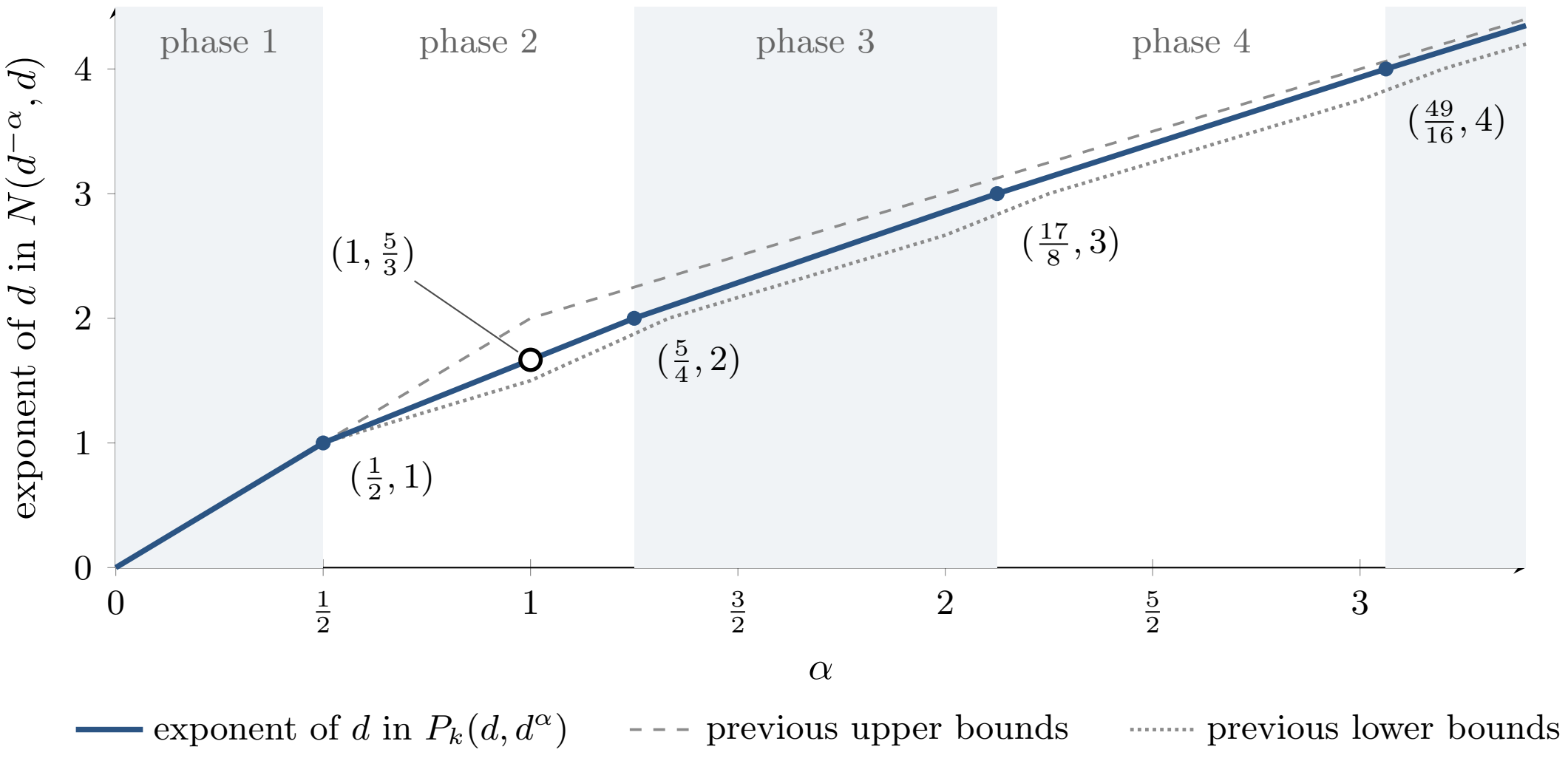
\begin{figure}[H]
    \centering
\begin{tikzpicture}
\begin{axis}[
    width=0.86\textwidth, height=0.4\textwidth,
    xmin=0, xmax=3.4, ymin=0, ymax=4.5,
    xtick={0,0.5,1,1.5,2,2.5,3},
    xticklabels={$0$,$\frac12$,$1$,$\frac32$,$2$,$\frac52$,$3$},
    ytick={0,1,2,3,4},
    xlabel={$\alpha$}, ylabel={exponent of $d$ in $N(d^{-\alpha},d)$},
    tick label style={font=\footnotesize}, label style={font=\small},
    axis lines=left, clip=false,
    legend cell align=left, legend columns=3,
    legend style={draw=none, fill=none, font=\footnotesize, at={(0.5,-0.23)}, anchor=north,
        /tikz/every even column/.append style={column sep=1.2em}},
]
\addlegendimage{PDblue, line width=1.4pt}
\addlegendentry{exponent of $d$ in $P_k(d,d^\alpha)$}
\addlegendimage{black!45, dashed, line width=0.7pt}
\addlegendentry{previous upper bounds}
\addlegendimage{black!45, densely dotted, line width=0.9pt}
\addlegendentry{previous lower bounds}
\fill[PDblue!7] (axis cs:0,0) rectangle (axis cs:0.5,4.5);
\fill[PDblue!7] (axis cs:1.25,0) rectangle (axis cs:2.125,4.5);
\fill[PDblue!7] (axis cs:3.0625,0) rectangle (axis cs:3.4,4.5);
\node[font=\footnotesize, text=black!60, anchor=north] at (axis cs:0.25,4.45) {phase 1};
\node[font=\footnotesize, text=black!60, anchor=north] at (axis cs:0.875,4.45) {phase 2};
\node[font=\footnotesize, text=black!60, anchor=north] at (axis cs:1.6875,4.45) {phase 3};
\node[font=\footnotesize, text=black!60, anchor=north] at (axis cs:2.59375,4.45) {phase 4};
\addplot[black!45, dashed, line width=0.7pt, forget plot] coordinates {(0,0) (1,2) (3.4,4.4)};
\addplot[black!45, densely dotted, line width=0.9pt, forget plot] coordinates {(0,0) (0.5,1) (1,1.5) (1.3333,2) (2,2.6667) (2.25,3) (3,3.75) (3.2,4) (3.4,4.2)};
\addplot[PDblue, line width=1.4pt, forget plot] coordinates {(0,0) (0.5,1) (1.25,2) (2.125,3) (3.0625,4) (3.4,4.3484)};
\addplot[only marks, mark=*, mark size=1.7pt, PDblue, forget plot] coordinates {(0.5,1) (1.25,2) (2.125,3) (3.0625,4)};
\node[font=\footnotesize, anchor=north west, inner sep=1pt] at (axis cs:0.55,0.92) {$(\frac12,1)$};
\node[font=\footnotesize, anchor=north west, inner sep=1pt] at (axis cs:1.29,1.86) {$(\frac54,2)$};
\node[font=\footnotesize, anchor=north west, inner sep=1pt] at (axis cs:2.17,2.8) {$(\frac{17}8,3)$};
\node[font=\footnotesize, anchor=north west, inner sep=1pt] at (axis cs:3.1,3.78) {$(\frac{49}{16},4)$};
\addplot[only marks, mark=*, mark size=2.6pt, draw=black, fill=white, line width=1pt, forget plot] coordinates {(1,1.6667)};
\draw[black!70, line width=0.4pt] (axis cs:0.97,1.73) -- (axis cs:0.72,2.3);
\node[font=\footnotesize, anchor=south, inner sep=2pt] at (axis cs:0.62,2.28) {$(1,\frac53)$};
\end{axis}
\end{tikzpicture}
    \caption{The solid curve gives the sharp exponent of $d$ in $N(d^{-\alpha},d)$ for fixed $\alpha>0$ (\cref{thm:Polynomial}). The dashed curve gives the exponent of the earlier upper bounds, $2\alpha$ for $0<\alpha<1$ \cite{Litvak21} and $1+\alpha$ for $\alpha\ge1$ \cite{ArmanLitvak24}. The dotted curve gives the largest lower exponent from \cite[Theorem~2]{TVV25} at each $\alpha$. All three curves coincide in the first phase, $0<\alpha\le1/2$.}
    \label{fig:Phases}
\end{figure}

The case $\alpha=1$ closes the diagonal gap in \eqref{eq:DiagonalBefore}. More generally, for every fixed $\alpha>\frac12$ the previous bounds were a power of $d$ apart, and \cref{thm:Polynomial} determines the sharp exponent. For fixed $0<\alpha\le\frac12$, the lower bound in \eqref{eq:FixedEps} already had the correct order $d^{2\alpha}$, and \cref{thm:Polynomial} removes the logarithmic loss of the upper bound in \eqref{eq:FixedEps}; \cref{fig:Phases} shows only powers of $d$.

\Cref{thm:Polynomial} gives the order for each fixed $\alpha$. Over what range of $\alpha$ is this estimate uniform? Starting a fixed positive distance above the lower boundary of a phase, the same constants apply all the way to its upper boundary and even beyond it. For example, the first-phase estimate $N(1/T,d)\asymp T^2$ continues past $T=\sqrt d$ up to $T_1=\sqrt{dL}$, where $L=\log(2d)$. More generally, the formula for phase $k$ remains valid beyond $T=d^{\alpha_k}$ up to the \emph{shifted threshold}
\begin{equation}\label{eq:DefTk}
    T_k\coloneqq d^{\,\alpha_k}L^{1-2^{-k}}\quad(k\ge1),\qquad T_0\coloneqq1.
\end{equation}
These thresholds satisfy $d^{\alpha_k}\le T_k\le d^k$ and $P_k(d,T_k)=d^kL$, and consecutive phase formulas agree at the phase boundaries, $P_k(d,d^{\alpha_k})=P_{k+1}(d,d^{\alpha_k})=d^k$. The following theorem makes this precise and controls the constants near the phase boundaries, where those of \cref{thm:Polynomial} may deteriorate.

\begin{theorem}[Polynomial regime with shifted thresholds]
    \label{thm:PolynomialRefined}
    There is an absolute constant $c>0$ with the following property. For every integer $k\ge1$ and every $0<\eta<1$ there is a constant $C_{k,\eta}>0$ such that, for every $d\ge2$ and $d^{\,\alpha_{k-1}+\eta}\le T\le T_k$,
    \begin{equation*}
        c\,P_k(d,T)\le N(1/T,d)\le C_{k,\eta}\,P_k(d,T).
    \end{equation*}
    The lower bound holds throughout the larger range $d^{\,\alpha_{k-1}}\le T\le T_k$ with $T>1$.
\end{theorem}

For $d\ge d_0(k,\eta)$ one can take $C_{k,\eta}=C\eta^{-2}$. \Cref{thm:Polynomial} follows with $T=d^\alpha$. At the first shifted threshold $T_1=\sqrt{dL}$, we have $P_1(d,T_1)=dL$, which is the order of $N(1/T_1,d)$ by \cref{thm:PolynomialRefined}, and $P_2(d,T_1)=dL^{2/3}$. Switching to the second formula already at $T=\sqrt d$ would underestimate the order at $T_1$ by a factor $L^{1/3}$. This also explains why the shift is invisible in \cref{fig:Phases}: on the exponent scale, $\log_dT_1\to1/2$.

\paragraph{The quasipolynomial transition.}
How fast must $\alpha$ grow with $d$ for $N(\eps,d)$ to first reach order $d/\eps$? We now allow the phase index $k$ to grow with $d$. At $\alpha=\alpha_k$, the identities $P_k(d,d^{\alpha_k})=d^k$ and $1+\alpha_k-k=2^{-k}$ give $N(\eps,d)\asymp_k (d/\eps)\exp(-(\log d)/2^k)$, with constants that may depend on $k$. The exponential factor is of constant order when $2^k$ is of order $\log d$. Since $\alpha_k=k-1+2^{-k}$, this suggests a transition near $\alpha=\log_2\log d$. The next theorem confirms this prediction with constants that depend only on the width of the transition window.

\begin{theorem}[Quasipolynomial transition]
    \label{thm:Transition}
    For every $w>0$ there are constants $c_w,C_w>0$ such that, for all $d\ge2$ and $T\ge4$ with $\abs{\alpha-\log_2\log(2d)}\le w$,
    \begin{equation*}
        c_w\,dT\le N(1/T,d)\le C_w\,dT.
    \end{equation*}
    For any sequence with $d\ge2$ and $T\ge4$, $N(1/T,d)=o(dT)$ exactly when $\alpha-\log_2\log(2d)\to-\infty$.
\end{theorem}

Does $N(\eps,d)$ remain of order $d/\eps$ as $\alpha$ increases further? For all $\alpha\ge\log_2L$, \cref{prop:Transition} gives a lower bound of order $d/\eps$, while the upper bound exceeds this scale by at most a factor $C\log(2+\alpha-\log_2L)$. A uniform $O(d/\eps)$ upper bound in this range is equivalent to $\ell_d=O(d)$. By \eqref{eq:DefEll}, $N(\eps,d)\le\ell_d/\eps$ for all $\eps$, and the converse follows by letting $\eps\downarrow0$ at fixed $d$.

\paragraph{A uniform formula.}
Can a single formula describe $N(1/T,d)$ up to absolute constant factors for all $d\ge2$ and $T\ge4$? For $T\ge4$ let $k\ge1$ be the index with $T_{k-1}<T\le T_k$. We call this interval the \emph{$k$th shifted phase}. For $d^{\,\alpha_{k-1}+\eta}\le T\le T_k$, \cref{thm:PolynomialRefined} gives the correct order $P_k$ with upper constant $C_{k,\eta}$. Near the lower end of a shifted phase, \cref{cor:LowerF} gives a lower bound that is stronger than $c\,P_k$ by a logarithmic correction factor; for $k=1$ this correction is visible in the lower bound in \eqref{eq:FixedEps}. We set
\begin{equation}\label{eq:DefF}
    v\coloneqq\min\set{L,\ 1+\log(T/T_{k-1})}\in[1,L],\qquad F(d,T)\coloneqq P_k(d,T)\Bigl(\frac Lv\Bigr)^{1/(2^k-1)}.
\end{equation}
Here $v$ measures on a logarithmic scale how far $T$ lies above $T_{k-1}$, capped at $L$. In the first shifted phase, $F(d,T)\asymp T^2\log(2d)/\log(2T)$, and for $\alpha\ge\log_2L$, $F\asymp dT$. When $v\asymp L$, the correction factor is bounded and $F(d,T)\asymp P_k(d,T)$.

\begin{theorem}[Uniform comparison]
    \label{thm:Uniform}
    There are absolute constants $c,C>0$ such that, for all $d\ge2$ and $T\ge4$,
    \begin{equation*}
        c\,F(d,T)\le N(1/T,d)\le C\log(2d)\,F(d,T).
    \end{equation*}
\end{theorem}

Can the logarithmic factor in \cref{thm:Uniform} be replaced by an absolute constant? Two open problems stand in the way. Trödler, Volec and Vyb\'iral \cite{TVV24} showed that a point set meeting all test boxes of the first phase yields a cover-free family. Conversely, our first-phase construction builds hitting sets from disjunct matrices. A binary matrix is \emph{$r$-disjunct} if for every column $i$ and every set $Q$ of at most $r$ other columns some row has a one in column $i$ and zeros in all columns of $Q$; equivalently, its columns are the incidence vectors of an $r$-cover-free family. Let $t(r,D)$ be the smallest number of rows of an $r$-disjunct matrix with $D$ columns. D'yachkov and Rykov \cite{DyachkovRykov82} proved the lower bound $t(r,D)\ge c\,r^2\log D/\log r$ for $2\le r\le\sqrt D$, with later proofs by Ruszinkó \cite{Ruszinko94} and Füredi \cite{Furedi96}. For this non-asymptotic form, see Alon and Asodi \cite[Lemma~2.8]{AlonAsodi05}. In the other direction, $t(r,D)\le C\,r^2\log D$ \cite{EFF85}. It remains open whether such matrices exist with $O(r^2\log D/\log r)$ rows \cite{HMST24}. Above the quasipolynomial transition, the question is whether $\ell_d=O(d)$, as discussed after \cref{thm:Transition}. \Cref{prop:UniformRefined} gives the following criterion.

\begin{corollary}
    \label{cor:Equivalence}
    The estimate $N(1/T,d)\asymp F(d,T)$ holds uniformly for all $d\ge2$ and $T\ge4$ if and only if both of the following hold.
    \begin{enumerate}[label=\textup{(\roman*)}]
        \item $t(r,D)\lesssim r^2\log D/\log r$ for all $D\ge4$ and $2\le r\le\sqrt D$;
        \item $\ell_d\lesssim d$ for all $d\ge2$.
    \end{enumerate}
    Moreover, \textup{(i)} alone is equivalent to $N(1/T,d)\lesssim T^2\log(2d)/\log(2T)$ for all $d\ge2$ and $4\le T\le\sqrt d$.
\end{corollary}

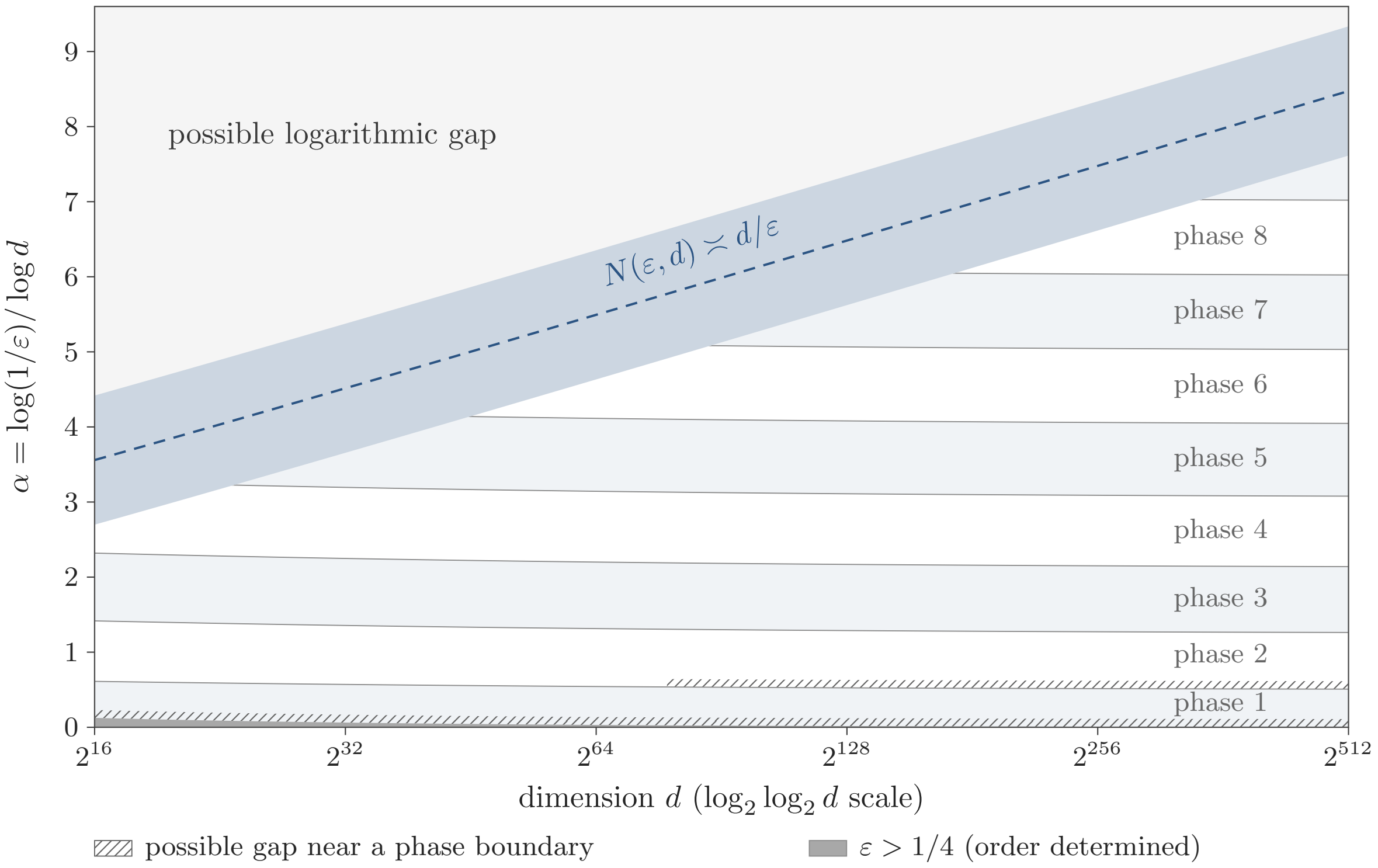
\begin{figure}[H]
    \centering

\begingroup
\providecolor{PDblue}{HTML}{2B5483}
\colorlet{dispPhase}{PDblue!7}
\colorlet{dispWindow}{PDblue!24}
\colorlet{dispUpper}{black!4}
\colorlet{dispGrey}{black!34}
\colorlet{dispRule}{black!45}
\colorlet{dispHatch}{black!60}

\begin{tikzpicture}[
    x=.172\linewidth, y=.0515\linewidth,
    font=\footnotesize, text=black!86,
    every node/.style={inner sep=0pt},
    declare function={
        displnd(\x)=ln(2)*2^(\x+4);
        dispL(\x)=ln(2)+displnd(\x);
        dispquarter(\x)=ln(4)/displnd(\x);
        dispcenter(\x)=ln(dispL(\x))/ln(2);
        dispedge(\k,\x)=\k-1+2^(-\k)+(1-2^(-\k))*ln(dispL(\x))/displnd(\x);
    },
    curve/.style={variable=\x, samples=43},
    phasename/.style={anchor=west, text=black!60},
]
\def\dispwidth{5}
\def\disptop{9.6}
\def\disphalfwindow{0.86}
\def\disphatchwidth{0.105}

\begin{scope}
    \clip (0,0) rectangle (\dispwidth,\disptop);
    \fill[dispUpper] (0,0) rectangle (\dispwidth,\disptop);

    \begin{scope}
        \clip (0,0) -- (\dispwidth,0)
            -- plot[curve,domain=\dispwidth:0] (\x,{dispcenter(\x)-\disphalfwindow}) -- cycle;
        \fill[white] (0,0) rectangle (\dispwidth,\disptop);
        \foreach \k in {1,3,5,7,9}{
            \ifnum\k=1
                \fill[dispPhase] (0,0) -- (\dispwidth,0)
                    -- plot[curve,domain=\dispwidth:0] (\x,{dispedge(1,\x)}) -- cycle;
            \else
                \fill[dispPhase] plot[curve,domain=0:\dispwidth] (\x,{dispedge(\k-1,\x)})
                    -- plot[curve,domain=\dispwidth:0] (\x,{dispedge(\k,\x)}) -- cycle;
            \fi
        }

        \fill[pattern=north east lines,pattern color=dispHatch]
            plot[curve,domain=0:\dispwidth] (\x,{dispquarter(\x)})
            -- plot[curve,domain=\dispwidth:0] (\x,{dispquarter(\x)+\disphatchwidth}) -- cycle;
        \pgfmathsetmacro{\dispstart}{ln(exp(4)/ln(2)-1)/ln(2)-4}
        \fill[pattern=north east lines,pattern color=dispHatch]
            plot[curve,domain=\dispstart:\dispwidth] (\x,{dispedge(1,\x)})
            -- plot[curve,domain=\dispwidth:\dispstart] (\x,{dispedge(1,\x)+\disphatchwidth}) -- cycle;
        \fill[dispGrey] (0,0) -- (\dispwidth,0)
            -- plot[curve,domain=\dispwidth:0] (\x,{dispquarter(\x)}) -- cycle;

        \foreach \k in {1,...,9}
            \draw[dispRule,line width=.35pt]
                plot[curve,domain=0:\dispwidth] (\x,{dispedge(\k,\x)});
    \end{scope}

    \fill[dispWindow] plot[curve,domain=0:\dispwidth] (\x,{dispcenter(\x)-\disphalfwindow})
        -- plot[curve,domain=\dispwidth:0] (\x,{dispcenter(\x)+\disphalfwindow}) -- cycle;
    \draw[PDblue,line width=.75pt,dash pattern=on 3.8pt off 2.8pt]
        plot[curve,domain=0:\dispwidth] (\x,{dispcenter(\x)});

    \node[anchor=west,font=\small,text=black!78] at (.29,7.88) {possible logarithmic gap};
    \node[rotate=17,anchor=center,text=PDblue,font=\small]
        at (2.38,{dispcenter(2.38)+.46}) {\(N(\varepsilon,d)\asymp d/\varepsilon\)};

    \def\displabelx{4.30}
    \pgfmathsetmacro{\dispfirstlabely}
        {(dispquarter(\displabelx)+\disphatchwidth+dispedge(1,\displabelx))/2}
    \node[phasename] at (\displabelx,\dispfirstlabely) {phase 1};
    \node[phasename] at (\displabelx,.96) {phase 2};
    \foreach \k in {3,...,8}{
        \pgfmathsetmacro{\displabely}{(dispedge(\k-1,\displabelx)+dispedge(\k,\displabelx))/2}
        \node[phasename] at (\displabelx,\displabely) {phase \k};
    }

\end{scope}

\draw[black!70,line width=.43pt] (0,0) rectangle (\dispwidth,\disptop);
\foreach \pos/\exponent in {0/16,1/32,2/64,3/128,4/256,5/512}{
    \draw[black!75,line width=.4pt] (\pos,0) -- ++(0,-2.5pt);
    \node[anchor=north,yshift=-4.5pt] at (\pos,0) {\(2^{\exponent}\)};
}
\foreach \val in {0,...,9}{
    \draw[black!75,line width=.4pt] (0,\val) -- ++(-2.5pt,0);
    \node[anchor=east,xshift=-5pt] at (0,\val) {\(\val\)};
}
\node[rotate=90,font=\small] at ([xshift=-24pt]0,4.8)
    {\(\alpha=\log(1/\varepsilon)/\log d\)};
\node[anchor=north,font=\small] at ([yshift=-18pt]2.5,0)
    {dimension \(d\) \((\log_2\log_2 d\text{ scale})\)};

\begin{scope}[shift={([yshift=-39pt]0,0)}]
    \filldraw[draw=dispHatch,line width=.35pt,pattern=north east lines,pattern color=dispHatch]
        (0,-2.5pt) rectangle ++(12pt,5pt);
    \node[anchor=west] at ([xshift=16pt]0,0) {possible gap near a phase boundary};
    \filldraw[fill=dispGrey,draw=dispRule,line width=.35pt]
        (2.85,-2.5pt) rectangle ++(12pt,5pt);
    \node[anchor=west] at ([xshift=16pt]2.85,0) {\(\varepsilon>1/4\) (order determined)};
\end{scope}
\end{tikzpicture}
\endgroup
    \caption{Phase diagram of the inverse dispersion, with $L=\log(2d)$. Thin solid lines separate the shifted phases $T_{k-1}<T\le T_k$, with formulas $P_k(d,T)$. The blue band represents the window $\alpha=\log_2L+O(1)$ of \cref{thm:Transition}, centred on the dashed line. The ratio of the upper to the lower bound is $\lesssim L^{1/[2(2^k-1)]}$ in the hatched part of phase $k$ and $\lesssim\log(2+\alpha-\log_2L)$ above the window. The window width and the extent of the hatching are schematic.}
    \label{fig:PhaseDiagram}
\end{figure}

\Cref{fig:PhaseDiagram} shows where the upper and lower bounds can still differ by an unbounded factor.

For fixed $d$, the least $K\ge1$ with $N(1/T,d)\le K\,F(d,T)$ for all $T\ge4$ is comparable to the larger of $\ell_d/d$ and the constant required in (i) at $D=d$. If $\ell_d\asymp d\log d$, as Bukh and Chao suspect, then the logarithmic factor in \cref{thm:Uniform} is optimal. Condition (i) is equivalent to the uniform estimate $N(1/T,d)\asymp F(d,T)$ for $4\le T\le d^{\log_2L}$ (see \eqref{eq:GdBound} and the last statement of \cref{cor:Equivalence}); it closes the possible gap in the hatched bands at the lower ends of the shifted phases. Condition (ii) is equivalent to the uniform estimate $N(\eps,d)\asymp d/\eps$ for $\alpha\ge\log_2L$; it closes the possible gap above the quasipolynomial window. The two factors in the caption of \cref{fig:PhaseDiagram} come from \eqref{eq:UniformBounds} and \cref{prop:Transition}(c).

The grey strip in \cref{fig:PhaseDiagram} covers the complementary range $\eps>1/4$. For $\eps=1/4+\delta$ with $\delta>0$, we have $N(\eps,d)\asymp1+\min\{\log(2d),\delta^{-1/2}\}$ (\cref{prop:LargeVolume}); the upper bound of order $\delta^{-1/2}$ is due to MacKay \cite[Theorem~1.1]{MacKay22}. Thus the logarithmic growth at the endpoint persists up to distances $\delta$ of order $(\log(2d))^{-2}$. For $\eps\ge1/2$ the centre of the cube meets every box of volume larger than $\eps$, so $N(\eps,d)=1$.

\paragraph{The asymptotic dispersion constant.}
Condition (ii) in \cref{cor:Equivalence} asks whether $\ell_d=O(d)$. Such a bound would close the possible gap above the transition window in \cref{fig:PhaseDiagram}, and our final theorem comes within a logarithmic factor of it.

\begin{theorem}[Asymptotic dispersion constant]
    \label{thm:Ell}
    For all $d\ge2$,
    \begin{equation*}
        \ell_d\le2d\log d+C\,d\log\log(3d).
    \end{equation*}
\end{theorem}

This improves the $O(d^2\log d)$ upper bound of Bukh and Chao by a factor of order $d$, bringing it down to the $d\log d$ scale they suggested. Their lower bound $\ell_d>2d/e$ \cite[Theorem~3]{BukhChao22} leaves a logarithmic gap. In the proof of \cref{thm:Uniform}, this improvement reduces the contribution of $\ell_d/d$ from $O(d\log d)$ to $O(\log d)$. Since $N(\eps,d)\le\ell_d/\eps$ by \eqref{eq:DefEll}, \cref{thm:Ell} also improves the uniform bound of Arman and Litvak for large $d$ and $\eps\le\exp(-d^{1/20})$.
\subsection{Relation to previous work}
\label{sec:RelatedWork}

\paragraph{Lower bounds.}
Trödler, Volec and Vyb\'iral \cite{TVV24} used test boxes with a single short side to derive lower bounds from cover-free families. In \cite{TVV25} they extended the construction to boxes with several short sides of equal length. Our test boxes allow short sides on different length scales. This yields sharp lower bounds in the higher polynomial phases, in the ranges of \cref{thm:PolynomialRefined}. In the first phase we also use the lower bound in \eqref{eq:FixedEps} when $4\le T\le4\sqrt d$. Our lower bound of order $d/\eps$ already applies for $\eps\le d^{-\log_2L}$, with $L=\log(2d)$ (\cref{prop:Transition}(a)); the result of Bukh and Chao \cite{BukhChao22} gives it for $\eps\le(8d)^{-d}$.

\paragraph{Upper bounds.}
The upper bounds of \cite{UllrichVybiral18,Litvak21,LitvakLivshyts22,ArmanLitvak24} combine random points with a finite family of test boxes. For each fixed $0<\eps\le1/4$, Ullrich and Vyb\'iral also gave a deterministic construction with $O_\eps(\log d)$ points \cite[Theorem~3.3]{UllrichVybiral22}. Our constructions start from Litvak's clamping map \cite[\S2, immediately before Definition~2.2]{Litvak21}, which pushes every coordinate into $[a,1-a]$ (\cref{sec:Clamping}). Litvak takes $a=\eps$; we choose the radius $a$ independently of $\eps$. If $0<\eps\le1/2$ and each of $n$ points is uniform in $\cube$, \cref{prop:UniformMarginals} bounds the probability of dispersion at most $\eps$ by $4n\eps/d$, even under arbitrary dependence. This tends to zero for $n=o(d/\eps)$. This complements the result of Hinrichs, Krieg, Kunsch and Rudolf \cite{HKKR20}: for each fixed, sufficiently small $\eps>0$, the number of independent uniformly distributed points needed to achieve expected dispersion at most $\eps$ grows linearly in $d$.

Our first-phase construction, described in \cref{sec:Overview}, gives
\begin{equation}\label{eq:FirstPhaseIntro}
    N(1/T,d)\le C\,T^2\min\Bigl\{\log(2d),\Bigl(\frac{\log(2d)}{\log(2T)}\Bigr)^2\Bigr\}\qquad(2\le T\le d).
\end{equation}
Within its range $2\le T\le d$, \eqref{eq:FirstPhaseIntro} saves at least the factor $\log T$ compared with the upper bound in \eqref{eq:FixedEps} when $T\le d/\log d$. For $4\le T\le4\sqrt d$ with $T\le d$, \eqref{eq:FirstPhaseIntro} is within a factor of order $\min\{\log(2T),\log(2d)/\log(2T)\}$ of the lower bound in \eqref{eq:FixedEps}. We also obtain $N(1/T,d)\le C\,dT\log(2+\log(2T)/\log(2d))$ for all $d$ and $T$ (\cref{prop:ProductMeasure}), which improves the factor $\log\log(8T)$ of \cite{ArmanLitvak24} to $\log(2+\alpha)$.

\paragraph{Cover-free families.}
Trödler, Volec and Vyb\'iral \cite{TVV24} obtain disjunct matrices from hitting sets. Our construction uses disjunct matrices to build hitting sets. By \cref{cor:Equivalence}, an optimal upper bound for disjunct matrices therefore yields an optimal upper bound for the inverse dispersion when $4\le T\le\sqrt d$. This direction needs a robust form of disjunctness (\cref{lem:RobustDisjunct}).

\paragraph{The constant $\ell_d$.}
Bukh and Chao \cite{BukhChao22} modify the Halton--Hammersley sets and take $d+1$ translates, which costs a factor of order $d$. Simmons and Solomon \cite[Theorem~1.3 and Corollary~1.4]{SimmonsSolomon16} used lattices from totally real number fields to obtain $O_d(1/\eps)$ points for fixed $d$. Our construction uses the arithmetic of the ring of integers of a totally real field to reduce the family of all boxes of volume one, with arbitrary aspect ratios, to at most $\exp(2d\log d+O(d\log\log d))$ test sets in a finite group, which are then hit by random cosets. The factor $2$ comes from counting positions and shapes of boxes.

\subsection{Overview of the proofs}
\label{sec:Overview}

We use the diagonal case $\eps=1/d$, so $T=d$ and $k=2$, as a running example. The lower bound produces an empty box with two short sides, of lengths of order $d^{-2/3}$ and $d^{-1/3}$, whose other sides are nearly full and whose volume is still larger than $1/d$. The length $d^{-2/3}$ reappears in the upper bound as the width of the boundary strips: rescaling a strip of width $d^{-2/3}$ to $[0,1]$ lowers the reciprocal volume threshold from $d$ to order $d^{1/3}$, which lies in the first phase.

\paragraph{Lower bound: boxes on two scales.}
The classical test boxes have one short \emph{target} side $(0,h)$ and several \emph{blocking} sides $(h,1)$. On the diagonal a single scale does not suffice, because the box must have volume larger than $1/d$ while the number of affordable blockers is about $1/h$. We choose two disjoint groups $G_1,G_2$ of coordinates, each of size proportional to $d$, and use thresholds $h_1\asymp d^{-2/3}$ and $h_2\asymp d^{-1/3}$. Given $n$ points, we choose in each group a random target and of order $1/h_j$ random blockers, and call a coordinate low if its value is at most $h_j$. A point survives if, in both groups, the target is low and no blocker is low. The expected number of survivors with at least two low coordinates in $G_1$ is $O(nh_1h_2)$, and each of them can be excluded by one more blocker in $G_1$, of which we can afford about $1/h_1$; this leads to the term $nh_1^2h_2$. If $G_1$ contains exactly one low coordinate, it must be chosen as the target, an event of probability $O(1/d)$. Survivors with exactly one low coordinate in $G_1$ and at least two in $G_2$ therefore lead to the term $nh_2^2/d$, and the expected number of survivors with exactly one low coordinate in each group is $O(n/d^2)$. Both terms $nh_1^2h_2$ and $nh_2^2/d$ are of order $nd^{-5/3}$, and this balance explains the exponents $2/3$ and $1/3$. For $n\le c\,d^{5/3}$ all survivors can be excluded, and the box with sides $(0,h_j)$ at the targets and $(h_j,1)$ at the blockers is empty and has volume larger than $1/d$.

For general $k$ we set $r_1=P_k(d,T)/T$ and $\lambda_k(d,T)=\log(d/r_1)$, so that $r_1=d\,e^{-\lambda_k}$. The reciprocal scales satisfy $r_{j+1}=r_j^2/d$ and $r_1\cdots r_k=T$; on the diagonal $r_1=d^{2/3}$ and $r_2=d^{1/3}$. We use at most $k$ groups, with $h_j$ of order $1/r_j$ for each fixed $j$. Summing the contributions of the individual groups gives a bound independent of $k$. A stripe decomposition (\cref{lem:Stripes}) then yields the lower bound $N(1/T,d)\ge c\,Tr_1=c\,P_k(d,T)$ of \cref{thm:LowerUniform}. A reserve group of coordinates, combined with a lower bound for disjunct matrices, adds the logarithmic correction in $F$ (\cref{thm:Transfer}).

\paragraph{Upper bound: why the marginals have to change.}
For $T\ge2$, \cref{prop:UniformMarginals} shows that $n$ random points, each uniformly distributed in $\cube$ and with arbitrary dependence, meet every box of volume larger than $1/T$ with probability at most $4n/(dT)$. On the diagonal, this probability tends to zero if $n=o(d^2)$. The reason is that the points with $x_1<2/T$ can be removed by raising, for each of them, the lower end of one other side to its smallest coordinate. The total length $S$ removed satisfies $\E S\le2n/(dT)$. If $S<1/2$, an empty box of volume larger than $1/T$ remains, so by Markov's inequality the success probability is at most $\Prob(S\ge1/2)\le2\,\E S\le4n/(dT)$. Litvak's clamping map $\clamp a(x)=\min\{1-a,\max\{a,x\}\}$ changes the marginals: if every side of a box meets $(a,1-a)$, then the preimage of the box under coordinatewise clamping contains the box, and all sides with deficit less than $a$ become full. Counting the inner grid boxes of these preimages shows that $O(T(1+a^{-1}\log T)\log(d+T))$ clamped random points meet all such boxes (\cref{lem:CoreWitnesses}). On the diagonal, $a\approx d^{-2/3}$ up to logarithmic factors gives cost $d^{5/3}$. A clamped point has all coordinates in $[a,1-a]$, so it misses every box with a whole side interval below the clamping radius, that is, inside $[0,a)$, or symmetrically inside $(1-a,1]$.

\paragraph{Upper bound: sides at the boundary and polynomial masks.}
For a box with such a boundary side $I_i$, one coordinate of a point should hit the target interval $I_i$ while the other side conditions remain satisfied. We fix a dyadic band $[X,2X]$ that contains a large part of $I_i$, draw a value $z\in[X,2X]$, and overwrite a structured set of coordinates of a clamped point by $z$. A coordinate $j\ne i$ is \emph{disturbing} if its side does not contain the whole band; each disturbing side has length at most $1-X$, so there are at most about $\log(T\vol{I_i})/X$ of them. The overwritten set must contain the target $i$ and avoid all disturbing coordinates. We take as masks the sets $\{j:f_j(t)=s\}$, $t,s\in\F_q$, where $f_1,\dots,f_d$ are distinct polynomials over $\F_q$, as in the codes of Kautz and Singleton \cite{KautzSingleton64}. On the diagonal, these polynomials have bounded degree, so two distinct coordinates share only a bounded number of masks, since their polynomials agree at only a bounded number of field elements. Hence few disturbing coordinates block few of the $q$ masks through $i$, and all boxes with a boundary side in the band are handled at cost $O(T/X)$. In the first-phase construction of \cref{prop:FirstPhase}, the degree $g$ may grow, and \cref{lem:Masks} gives a cost of $O(g^2T/X)$ per band. On the diagonal, summing over bands down to a width $x_0$ costs $O(T/x_0)$, and we take $x_0\asymp d^{-2/3}$, which again costs $d^{5/3}$.

\paragraph{Upper bound: the recursion and the phases.}
A boundary side contained in the strip $[0,4x_0]$ is handled by an affine rescaling of this strip to $[0,1]$: a hitting set for volume $1/(4Tx_0)$, placed in the strip for each of the $d$ axes and both ends, meets all such boxes, at cost $2d\,N(1/(4Tx_0),d)$. On the diagonal, $4Tx_0\asymp d^{1/3}$ lies in the first phase, so this term is $d\cdot(d^{1/3})^2=d^{5/3}$. All three contributions balance, and the diagonal case of \cref{thm:Polynomial} follows. In general, the rescaling maps phase $k$ to phase $k-1$: with $r=d\,e^{-\lambda_k}$ and $U=T/r$ one has $\lambda_{k-1}(d,U)=2\lambda_k(d,T)$ and $dP_{k-1}(d,U)=P_k(d,T)$ (\cref{lem:Identities}). Boxes with two sides in the boundary strips are rescaled on both axes and lead to phase $k-2$. Iterating gives \cref{thm:Polynomial}.

\paragraph{Absolute constants and the transition.}
A direct iteration would lose a factor $C^k$ over $k$ stages. This is harmless for fixed $k$, but near the transition, where $k\approx\log_2\log d$, it would cost a power of $\log d$. Choosing a sufficiently small absolute prefactor in $x_0$ makes the recursive contribution at most a quarter of the target bound (\cref{thm:Recursion}). Then every stage repays its own losses. This works as long as $\lambda_k\ge16\log\log(2d)$. Closer to the transition, boxes may have several sides near the boundary at different scales, and rescaling these sides one at a time would again multiply the losses. We therefore treat them jointly: all boxes with at least $t$ sides in strips of width $a_t$, for $t\le k$, are removed by rescaling these strips together. For the remaining boxes, we sample each coordinate independently from a mixture of clamping distributions at several radii. Once the width of the boundary strips is fixed, these samples suffice for every box that intersects the open cube between them. To handle a side confined to a boundary strip, we use the masks of \cref{lem:Masks} to overwrite selected coordinates with a common value from the corresponding band (\cref{thm:Several}).

\paragraph{The first phase and cover-free families.}
To relate the possible logarithmic loss in the first phase to $t(r,D)$, we replace the polynomial masks by the rows of an $r$-disjunct matrix. For this we need that each target is separated from any $r$ other columns by many rows, not just one; we obtain such robust matrices from optimal ones by deleting heavy columns and columns with small private sets (\cref{lem:RobustDisjunct}), and then use the bounded-differences inequality to show that the rows which hit a given witness still separate (\cref{prop:DisjunctBase}).

\paragraph{The asymptotic dispersion constant.}
For \cref{thm:Ell} we work in $\R^r$ with the lattice $\Lambda$ of the ring of integers of a totally real field $K$ of degree $r\approx d$ under its real embeddings. For a box $B$ of volume one, Minkowski's theorem gives an integer $a\ne0$ of $K$ whose embeddings are bounded by the side lengths of $B$ up to a common factor of order $\sqrt{\rd K}$. Dividing by $a$ maps $B$ to a box whose side lengths all have a common lower bound, and the lattice becomes that of the fractional ideal $a^{-1}\OK$. This lower bound allows us to approximate the transformed box from inside by a box on a fine grid and to count the shapes that occur. Two such divisions with the same principal ideal differ by a unit, whose action on the finite group $(q^{-1}\Lambda)/\Lambda$ is determined modulo $q$. A Fourier argument with the codifferent counts the lattice points in every box accurately with a denominator $q=O((\log d)^2)$. Altogether, all boxes of volume one are reduced to $\exp(2r\log r+O(r\log\log r+r\log\rd K))$ test sets, each of relative mass $(1-o(1))/\det\Lambda$, and random cosets of density $(2+o(1))r\log r$ hit all of them.

We need $\rd K=O(\log d)$ and a degree $r$ close to $d$. Martinet's infinite class field tower \cite{Martinet78} gives totally real fields of bounded root discriminant, but only in degrees that are powers of two, and the smallest such degree $\ge d$ can be almost $2d$. We therefore take a field of degree $m$ from the tower, where $m$ is the largest power of two with $m\le d/\log d$, and a totally real field of the smallest odd degree $s\ge d/m$, so that $s\le2\log d+2$, with root discriminant $O(s)$. As $m$ and $s$ are coprime, the compositum $K$ is totally real of degree $r=ms$ with $d\le r<d+2d/\log d$ and $\rd K=O(\log d)$. The leading term then satisfies $2r\log r\le2d\log d+O(d)$, and the bound passes from dimension $r$ to dimension $d$ because $N(\eps,d)\le N(\eps,r)$ for $d\le r$.

\paragraph{Organization.}
\Cref{sec:Preliminaries} contains notation and basic facts. \Cref{sec:LowerBounds} proves the lower bounds. \Cref{sec:Witnesses} develops clamping, grid witnesses and polynomial masks. \Cref{sec:FirstPhase} treats the first phase, including the reduction to disjunct matrices, and \cref{sec:Recursion} contains the recursion with absolute constants, the joint rescaling of several boundary sides, and a product-measure bound. The main theorems are proved in \cref{sec:MainProofs}, and \cref{thm:Ell} in \cref{sec:AsymptoticConstant}. \Cref{sec:Conclusion} discusses open problems.

\section{Preliminaries}
\label{sec:Preliminaries}

\paragraph{Notation.}
Throughout, $c,C$ denote positive absolute constants whose values may change from one occurrence to the next, while indexed constants such as $C_0,C_1,\dots$ stay fixed within the statement and proof in which they appear; dependence of constants on parameters is indicated by subscripts. We write $X\lesssim Y$ if $X\le CY$, and $X\asymp Y$ if $X\lesssim Y\lesssim X$. All logarithms are natural unless a base is indicated, and $L=\log(2d)$ as in the introduction. For $x\in\R$ we write $x_+\coloneqq\max\{x,0\}$, and $\log^+x\coloneqq\max\{\log x,0\}$ for $x>0$. Boxes are products of open intervals in $\cube$, as in the introduction; the sides of a box $B=\prod_iI_i$ are the intervals $I_i$, and $\vol{I_i}$ are its side lengths. The \emph{deficit} of an interval $I\subseteq[0,1]$ is $1-\vol I$. A set $P\subset\cube$ \emph{meets} a box $B$ if $P\cap B\ne\varnothing$. In the proofs it is convenient to parametrize by the inverse volume, and we write
\begin{equation*}
    N_d(T)\coloneqq N(1/T,d)\qquad(T>1).
\end{equation*}

\subsection{Basic properties of the inverse dispersion}

\begin{lemma}
    \label{lem:Basic}
    Let $d\ge1$ and $\eps\in(0,1)$.
    \begin{enumerate}[label=\textup{(\alph*)}]
        \item $N(\eps,d)$ is the smallest cardinality of a \emph{hitting set} for volume $\eps$, that is, a set $P\subset\cube$ that meets every box $B$ with $\vol B>\eps$.
        \item $N(\eps,d)$ is nonincreasing in $\eps$, and $N(\eps,d')\le N(\eps,d)$ for $d'\le d$.
        \item $N_d(T)\ge\lceil T\rceil-1\ge T/2$ for all $T>1$.
        \item If $P$ meets every box of volume larger than $1/U$ in $\cube$ and $\phi$ is an affine map of the form $\phi(x)=(c_i+w_ix_i)_{i\le d}$ with $w_i>0$, then $\phi(P)$ meets every box $B\subseteq\phi(\cube)$ with $\vol B>\prod_iw_i/U$.
    \end{enumerate}
\end{lemma}

\begin{proof}
    (a) If $P$ meets every box of volume larger than $\eps$, then $\disp(P)\le\eps$ and hence $\disp^*(\abs P,d)\le\eps$. Conversely, if $\disp^*(n,d)\le\eps$, then an $n$-point set $P$ with $\disp(P)=\disp^*(n,d)$ exists \cite[Section~1.1]{Sosnovec18}, and it meets every box of volume larger than $\eps$.
    (b) The first statement is clear, and the second follows by projecting a hitting set in $\cube$ onto the first $d'$ coordinates, since every box $B'\subseteq[0,1]^{d'}$ extends to the box $B'\times(0,1)^{d-d'}$ of the same volume.
    (c) The first coordinates of $n$ points cut $(0,1)$ into at most $n+1$ open intervals, one of which has length at least $1/(n+1)$; its product with $(0,1)^{d-1}$ is an empty box. For a hitting set this volume is at most $1/T$, so $n+1\ge T$ and hence $n\ge\lceil T\rceil-1$. Finally, $\lceil T\rceil-1=1\ge T/2$ for $1<T\le2$, and $\lceil T\rceil-1\ge T-1\ge T/2$ for $T>2$.
    (d) The preimage of $B$ under $\phi$ is a box of volume $\vol B/\prod_iw_i>1/U$.
\end{proof}

The following stripe argument is used for lower bounds and for the recursion.

\begin{lemma}[Stripes]
    \label{lem:Stripes}
    Let $0\le j<d$, $T>1$ and let $m$ be a positive integer. Then $N_d(mT)\ge m\,N_{d-j}(T)$. In particular, $N_{d-j}(t)/t\le2N_d(V)/V$ for $1<t\le V$, and
    \begin{equation}\label{eq:EllSup}
        \ell_d=\lim_{T\to\infty}\frac{N_d(T)}{T}=\sup_{T>1}\frac{N_d(T)}{T}=\lim_{n\to\infty}n\disp^*(n,d).
    \end{equation}
\end{lemma}

\begin{proof}
    Let $P$ meet all boxes of volume larger than $1/(mT)$ in $\cube$. For $1\le\nu\le m$ consider the open stripe $S_\nu=((\nu-1)/m,\nu/m)\times(0,1)^{d-1}$, and let $\phi_\nu(x)\coloneqq(mx_1-\nu+1,x_2,\dots,x_d)$, which maps $S_\nu$ onto $(0,1)^d$. For every box $B\subseteq\cube$ with $\vol B>1/T$, the box $\phi_\nu^{-1}(B)\subseteq S_\nu$ has volume $\vol B/m>1/(mT)$, so it contains a point of $P\cap S_\nu$. Hence $\phi_\nu(P\cap S_\nu)$ meets every box of volume larger than $1/T$, and $\abs{P\cap S_\nu}\ge N_d(T)$. The stripes are disjoint, so $N_d(mT)\ge m\,N_d(T)$. This is the stripe argument used in the proof of \cite[Lemma~3]{TVV25}. Moreover, $N_d(T)\ge N_{d-j}(T)$ by \cref{lem:Basic}(b). For $1<t\le V$ we take $m=\lfloor V/t\rfloor\ge V/(2t)$ and use that $N_d$ is nondecreasing in $T$.

    For $V\ge T>1$ and $m=\lfloor V/T\rfloor$ we get $N_d(V)\ge mN_d(T)$, hence $\liminf_{V\to\infty}N_d(V)/V\ge N_d(T)/T$ for every $T>1$. This shows that the limit in \eqref{eq:EllSup} exists and equals the supremum. The limit is finite: for $d\ge3$, Bukh and Chao \cite[Theorem~2]{BukhChao22} give $N_d(T)=O_d(T)$, and for $d=1,2$ the same bound follows from $N_d(T)\le N_3(T)$ by \cref{lem:Basic}(b). For the last identity let $\eps_n\coloneqq\disp^*(n,d)$, which is positive by part~(c) of \cref{lem:Basic} and tends to $0$ because $N(\eps,d)$ is finite for every $\eps>0$. Then $N(\eps_n,d)\le n$, and $N(\eps,d)\ge n+1$ for $\eps<\eps_n$ since $\disp^*(\cdot,d)$ is nonincreasing. Hence $\eps_nN(\eps_n,d)\le n\eps_n$ and, letting $\eps\uparrow\eps_n$, $(n+1)\eps_n\le\sup_{0<\eps<\eps_n}\eps N(\eps,d)$. Letting $n\to\infty$ gives $\ell_d\le\liminf_nn\eps_n$ and $\limsup_n(n+1)\eps_n\le\ell_d$, so $n\disp^*(n,d)\to\ell_d$. The existence of $\lim_nn\disp^*(n,d)$ also follows from the inequality $n\disp^*(n,d)\ge(b+1)\disp^*(b,d)-o(1)$ for fixed integers $d,b\ge2$ \cite[Lemma~1]{DumitrescuJiang14}.
\end{proof}

We repeatedly use the elementary inequality
\begin{equation}\label{eq:SumProduct}
    \sum_{j=1}^mx_j\le m-1+\prod_{j=1}^mx_j\qquad(x_1,\dots,x_m\ge1),
\end{equation}
which follows from $x+y\le1+xy$ by induction. For a box $B=\prod_iI_i$ of volume larger than $1/U$ it gives $\sum_i1/\vol{I_i}<d-1+U$, and the inequality $1-x\le-\log x$ gives $\sum_i(1-\vol{I_i})<\log U$.

\subsection{The functions \texorpdfstring{$P_k$}{P\_k} and the phases}

We use $\alpha_k$, $P_k$ and $T_k$ from \eqref{eq:Defbk} and \eqref{eq:DefTk}. We write $B_k\coloneqq2^k-1$ and
\begin{equation}\label{eq:DefLambda}
    \lambda_k(d,T)\coloneqq\frac{k\log d-\log T}{B_k}\qquad(k\ge1),\qquad\text{so that}\qquad P_k(d,T)=dT\,e^{-\lambda_k(d,T)}.
\end{equation}
For $T\le d^k$, $\lambda_k(d,T)$ measures on a logarithmic scale how far $P_k(d,T)$ lies below $dT$.
The following identities are direct computations from \eqref{eq:Defbk}, \eqref{eq:DefTk} and \eqref{eq:DefLambda}. Parts (c) and (d) show how the phase formula changes when the recursion rescales boundary strips in one or two coordinates.

\begin{lemma}
    \label{lem:Identities}
    Let $d\ge2$, $k\ge1$ and $T>0$, and write $\lambda=\lambda_k(d,T)$.
    \begin{enumerate}[label=\textup{(\alph*)}]
        \item $P_k(d,T)=dT\,e^{-\lambda}$. Moreover, $T\le d^k$ if and only if $\lambda\ge0$, and $T\ge d^{\,\alpha_{k-1}}$ if and only if $2^{k-1}\lambda\le\log d$.
        \item For $0<U\le T$, $P_k(d,U)=P_k(d,T)(U/T)^{1+1/B_k}$ and $\lambda_k(d,U)=\lambda+\log(T/U)/B_k$.
        \item Let $k\ge2$, $r\coloneqq d\,e^{-\lambda}$ and $U\coloneqq T/r$. Then $\lambda_{k-1}(d,U)=2\lambda$ and $d\,P_{k-1}(d,U)=Tr=P_k(d,T)$.
        \item Let $k\ge3$, $r$ as in \textup{(c)} and $U_2\coloneqq Td/r^3$. Then $\lambda_{k-2}(d,U_2)=4\lambda$ and $d^2P_{k-2}(d,U_2)=P_k(d,T)$.
        \item $P_k(d,d^{\alpha_k})=P_{k+1}(d,d^{\alpha_k})=d^k$, $\lambda_k(d,T_k)=2^{-k}\log(d/L)$, $P_k(d,T_k)=d^kL$ and $P_{k+1}(d,T_k)=d^kL^{1-1/B_{k+1}}$.
    \end{enumerate}
\end{lemma}

\begin{proof}
    (a) and (b) are immediate from the definitions; for the last part of (a) note that $k-\alpha_{k-1}=2-2^{1-k}=2^{1-k}B_k$. For (c), $\log U=\log T+\lambda-\log d$, so $(k-1)\log d-\log U=k\log d-\log T-\lambda=(B_k-1)\lambda=2B_{k-1}\lambda$, and $dP_{k-1}(d,U)=d^2Ue^{-2\lambda}=dTe^{-\lambda}$. For (d), $\log U_2=\log T-2\log d+3\lambda$, so $(k-2)\log d-\log U_2=(B_k-3)\lambda=4B_{k-2}\lambda$, and $d^2P_{k-2}(d,U_2)=d^3U_2e^{-4\lambda}=dTe^{-\lambda}$.

    For (e), $\lambda_k(d,d^{\alpha_k})=(k-\alpha_k)\log d/B_k=2^{-k}\log d$ and $\lambda_{k+1}(d,d^{\alpha_k})=(k+1-\alpha_k)\log d/B_{k+1}=2^{-k}\log d$, so both $P$'s equal $d^{1+\alpha_k-2^{-k}}=d^k$. Further $\lambda_k(d,T_k)=2^{-k}\log d-(1-2^{-k})\log L/B_k=2^{-k}\log(d/L)$, which gives $P_k(d,T_k)=d^kL$, and $\lambda_{k+1}(d,T_k)=2^{-k}\log d-(1-2^{-k})\log L/B_{k+1}$, which gives $P_{k+1}(d,T_k)=d^kL^{(1-2^{-k})(1+1/B_{k+1})}=d^kL^{1-1/B_{k+1}}$.
\end{proof}

For $d\ge2$ and $T>1$, let $k$ be the unique index satisfying $T_{k-1}<T\le T_k$. As in the introduction, we call the interval $(T_{k-1},T_k]$ the \emph{$k$th shifted phase}, and $k$ the \emph{phase index} of $T$, or briefly its phase. Within this interval, the polynomial index of $\alpha=\log T/\log d$ from \eqref{eq:Defbk} equals $k$ up to and including $T=d^{\alpha_k}$, and $k+1$ above it. The next lemma collects the size of the relevant parameters in the phase.

\begin{lemma}
    \label{lem:PhaseParameters}
    There is an absolute $d_0$ such that the following holds for $d\ge d_0$. Let $T>1$ have phase $k$, let $\alpha=\log T/\log d$, and set $s\coloneqq\lambda_k(d,T)-\log L/B_k$. Then
    \begin{equation*}
        \frac{L}{2^{k+1}}\le s\le\lambda_k(d,T)\le 2^{1-k}\log d,\qquad \alpha-1\le k\le\alpha+2,\qquad s\ge\frac{L}{8\cdot2^{\alpha}}.
    \end{equation*}
    Moreover $T>T_{k-1}\ge d^{\,\alpha_{k-1}}$. Only the lower bounds on $s$ require $d\ge d_0$.
\end{lemma}

\begin{proof}
    For $k=1$ we have $T\le T_1=\sqrt{dL}$ and $s=\log(d/(TL))\ge\frac12\log d-\frac32\log L\ge L/4$ for large $d$. Let $k\ge2$. Since $T\le T_k$, \cref{lem:Identities}(b) and (e) give $\lambda_k(d,T)\ge2^{-k}\log(d/L)$, hence
    \begin{equation*}
        s\ge2^{-k}\log d-\frac{(2-2^{-k})\log L}{B_k}\ge2^{-k}(\log d-4\log L)\ge\frac{L}{2^{k+1}}
    \end{equation*}
    for large $d$, where we used $(2-2^{-k})/B_k\le4\cdot2^{-k}$.

    For every $k\ge1$, since $T>T_{k-1}\ge d^{\alpha_{k-1}}$, \cref{lem:Identities}(a) gives $\lambda_k\le2^{1-k}\log d$. Next, $\alpha\ge \alpha_{k-1}\ge k-2$, and $\alpha\le\log T_k/\log d\le \alpha_k+1\le k+1$. Finally $2^{k+1}\le8\cdot2^\alpha$.
\end{proof}

\subsection{Disjunct matrices}

Recall that a binary matrix is $r$-disjunct if for every column $i$ and every set $Q$ of at most $r$ other columns there is a row with a one in column $i$ and zeros in the columns of $Q$; we say that such a row \emph{separates} $i$ from $Q$. For integers $r,D\ge1$ let $t(r,D)$ be the smallest number of rows of an $r$-disjunct matrix with $D$ columns. For $r\ge D-1$ we have $t(r,D)=D$: the identity matrix is $r$-disjunct, and each column needs its own row with a one in this column and zeros in all other columns.

\begin{lemma}
    \label{lem:Disjunct}
    Let $D\ge2$ and $1\le r\le D-1$.
    \begin{enumerate}[label=\textup{(\alph*)}]
        \item $t(r,D)\le N_D((r+1)e)$.
        \item $t(r,D)\le (r+1)^2e\log D+1$.
        \item There is an absolute $c>0$ such that $t(r,D)\ge c\,r^2\log D/\log r$ for $2\le r\le\sqrt D$.
        \item $t(r,mD)\le m\,t(r,D)$ for $m\in\N$, and $t(r,D)$ is nondecreasing in $r$ and in $D$.
    \end{enumerate}
\end{lemma}

\begin{proof}
    (a) Following the argument of Trödler, Volec and Vyb\'iral \cite[\S2, Claim~2]{TVV24}, let $h=1/(r+1)$ and let $P$ be a hitting set for volume $1/((r+1)e)$ in $[0,1]^D$ with $\abs P=N_D((r+1)e)$. For a column $i$ and a set $Q$ of $r$ other columns, the box with side $(0,h)$ at $i$, sides $(h,1)$ at the columns of $Q$ and full sides elsewhere has volume $h(1-h)^r>1/((r+1)e)$. Hence the matrix with rows $(\one_{\{x_j<h\}})_{j\le D}$, $x\in P$, is $r$-disjunct. Sets $Q$ with fewer than $r$ elements are contained in sets with $r$ elements.
    (b) Take $n$ independent rows with independent $\Ber(1/(r+1))$ entries. A fixed column is separated from a fixed set of $r$ other columns by a given row with probability $(r+1)^{-1}(1-1/(r+1))^r\ge1/((r+1)e)$. There are fewer than $D^{r+1}$ such pairs, so for $n>(r+1)^2e\log D$ the expected number of pairs without a separating row is less than one.
    (c) This is the classical bound of D'yachkov and Rykov \cite{DyachkovRykov82}, Ruszink\'o \cite{Ruszinko94} and F\"uredi \cite{Furedi96}; in this form see \cite[Lemma~2.8]{AlonAsodi05}.
    (d) Place $m$ copies of an $r$-disjunct matrix with $D$ columns on disjoint sets of rows and columns. Monotonicity is clear.
\end{proof}

\section{Lower bounds}
\label{sec:LowerBounds}

In this section we prove the lower bounds in \cref{thm:PolynomialRefined,prop:Transition,thm:Uniform}. In \cref{sec:EmptyBoxes}, \cref{thm:LowerUniform} constructs empty boxes on $k$ scales and gives $N_d(T)\ge c\,P_k(d,T)$ up to the shifted threshold $T_k$. In \cref{sec:Reserve}, \cref{thm:Transfer,cor:LowerPhaseStart} explain the logarithmic gain at the beginning of the next shifted phase, which leads to the lower bound $c\,F(d,T)$ of \cref{cor:LowerF}.

\subsection{Empty boxes on several scales}
\label{sec:EmptyBoxes}

Let $k\ge1$, $d\ge2$ and $d^{\alpha_{k-1}}\le T\le d^k$. Write $\lambda=\lambda_k(d,T)\ge0$ and define the \emph{scales}
\begin{equation}\label{eq:Scales}
    r_j\coloneqq d\exp(-2^{j-1}\lambda)\qquad(1\le j\le k+1).
\end{equation}
By \cref{lem:Identities}(a), $r_k\ge1$, and the scales satisfy
\begin{equation}\label{eq:ScaleIdentities}
    \prod_{j=1}^kr_j=T,\qquad r_{j+1}=\frac{r_j^2}{d},\qquad r_1\prod_{\ell<j}\frac{r_\ell}{d}=r_j,\qquad Tr_1=P_k(d,T),\qquad r_{k+1}=\frac{P_k(d,T)}{d^k}.
\end{equation}
Indeed, $\prod_{j\le k}r_j=d^ke^{-B_k\lambda}=T$, and the remaining identities follow from $r_{j+1}=r_j^2/d$ and \cref{lem:Identities}(a). On the diagonal $T=d$, taking $k=2$ gives $r_1=d^{2/3}$ and $r_2=d^{1/3}$, so $Tr_1=d^{5/3}$. We set $\gamma_k\coloneqq32^{k(k+1)/2}/20^k$; note that $\gamma_k\ge1$.

\begin{theorem}
    \label{thm:LowerUniform}
    For all $k\ge1$, $d\ge2$ and $d^{\,\alpha_{k-1}}\le T\le d^k$ with $T>1$,
    \begin{equation*}
        N_d(T)\ge c\min\set{P_k(d,T),\ \gamma_kd^kL}.
    \end{equation*}
    In particular, $N_d(T)\ge c\,P_k(d,T)$ for $d^{\,\alpha_{k-1}}\le T\le T_k$, and $N_d(T)\ge c\,dT\exp(-4\log d/2^\alpha)$ for every $T>1$, where $\alpha=\log T/\log d$.
\end{theorem}

\begin{proof}
    Let $p\in\{0,\dots,k\}$ be the largest integer such that $r_j\ge256^j$ for all $j\le p$. If $p=0$, then $r_1<256$ and $P_k(d,T)=Tr_1<256T$, so the claim follows from $N_d(T)\ge T/2$ (\cref{lem:Basic}(c)). Let $p\ge1$; then $d\ge r_1\ge256$.

    \emph{Parameters.} Reserve one coordinate for a stripe decomposition at the end. Among the remaining $d-1$ coordinates choose disjoint groups $G_1,\dots,G_p$ of sizes $m_j\coloneqq\lfloor d/2^{j+1}\rfloor$ and a disjoint reserve group $R$ of size $m_*\coloneqq\lceil d/4\rceil$; this is possible since $\sum_jm_j+m_*+1\le d$. For $1\le j\le p$ let
    \begin{equation*}
        s_j\coloneqq\Bigl\lfloor\frac{r_j}{64^j}\Bigr\rfloor,\qquad t_j\coloneqq\Bigl\lfloor\frac{s_j}{2^j}\Bigr\rfloor,\qquad \sigma_j\coloneqq s_j+t_j,\qquad h_j\coloneqq\frac1{1+\sigma_j},\qquad v_j\coloneqq h_j(1-h_j)^{\sigma_j}.
    \end{equation*}
    Here $s_j$ counts the blockers chosen at the start in $G_j$, and $t_j$ the additional blockers available for excluding surviving points. With $\sigma_j$ blockers in total, $h_j=1/(1+\sigma_j)$ maximizes the volume factor $h(1-h)^{\sigma_j}$, whose maximum is $v_j$. Since $256^j\le r_j\le d$, we have $s_j\ge4^j$, $m_j\ge d/2^{j+2}$ and $s_j/m_j\le4\cdot32^{-j}$. Since $\sigma_j\le\frac32s_j$, we get $v_j^{-1}=(1+\sigma_j)(1+1/\sigma_j)^{\sigma_j}\le (1+\sigma_j)e\le5s_j\le r_j/2$.

    \emph{Random targets and blockers.} Independently across groups, first choose a uniform \emph{target} $i_j\in G_j$ and then choose a set $Q_j$ of $s_j$ \emph{blockers} uniformly from the remaining coordinates $G_j\setminus\{i_j\}$. Fix a point $x$ and call a coordinate $i\in G_j$ \emph{low} if $x_i\le h_j$. The point \emph{survives in $G_j$} if $i_j$ is low and no blocker is low. If $x$ has $a$ low coordinates in $G_j$, this happens with probability zero for $a=0$, with probability $1/m_j$ for $a=1$, and for $a\ge2$ with probability
    \begin{equation}\label{eq:SurvivalBound}
        \frac{a}{m_j}\cdot\frac{\binom{m_j-a}{s_j}}{\binom{m_j-1}{s_j}}\le\frac{a}{m_j}\exp\Bigl(-s_j\frac{a-1}{m_j-1}\Bigr)\le q_j\coloneqq\frac{\exp(s_j/(m_j-1))}{e\,s_j},
    \end{equation}
    where the last step maximizes $ye^{-y}$ over $y=s_ja/(m_j-1)$. Since $m_j\ge es_j$, also $1/m_j\le q_j$. The survival events of different groups are independent. We record two estimates:
    \begin{equation}\label{eq:LowerA}
        \prod_{\ell=j}^p\frac{q_\ell}{v_\ell}\le C_A,\qquad \frac1{m_jv_j}\le20\cdot32^{-j}\,\frac{r_j}{d}.
    \end{equation}
    For the first, $(1+1/\sigma_\ell)^{\sigma_\ell}\le e$ gives $q_\ell/v_\ell\le\exp(s_\ell/(m_\ell-1)+t_\ell/s_\ell+1/s_\ell)\le\exp(8\cdot32^{-\ell}+2^{-\ell}+4^{-\ell})$, whose product over $\ell$ is bounded. The second follows from $v_j^{-1}\le5s_j\le5r_j/64^j$ and $m_j\ge d/2^{j+2}$.

    \emph{Counting survivors.} Let $\rho\coloneqq\min\{1,\gamma_kL/r_{k+1}\}$, and let $n$ points on the $d-1$ coordinates be given with
    \begin{equation}\label{eq:LowerN}
        n<c_1\rho\,r_1\Big/\prod_{\ell=1}^pv_\ell,
    \end{equation}
    where $c_1>0$ is a small absolute constant chosen below. A point that survives in all groups has at least one low coordinate in every group. Such a point has \emph{type} $j\in\{1,\dots,p\}$ if $G_j$ is the first group in which it has at least two low coordinates, and \emph{type} $0$ if it has exactly one low coordinate in every group. For $0\le j\le p$ let $Y_j$ be the number of points of type $j$. For $1\le j\le p$, by independence, \eqref{eq:SurvivalBound}, \eqref{eq:LowerA} and \eqref{eq:ScaleIdentities},
    \begin{equation*}
        \E\frac{Y_j}{t_j+1}\le\frac{n}{t_j+1}\prod_{\ell<j}\frac1{m_\ell}\prod_{\ell\ge j}q_\ell
        \le\frac{c_1\rho\,r_1C_A}{t_j+1}\prod_{\ell<j}\frac{20\,r_\ell}{32^\ell d}
        \le\frac{c_1C_Ar_j}{t_j+1}\,20^{j-1}32^{-j(j-1)/2}.
    \end{equation*}
    Since $t_j+1\ge s_j/2^j\ge r_j/(2\cdot128^j)$, the right-hand side is at most $2c_1C_A\,128^j20^{j-1}32^{-j(j-1)/2}$, which is summable over $j$. Similarly,
    \begin{equation*}
        \E Y_0\le n\prod_{\ell\le p}\frac1{m_\ell}\le c_1\rho\,r_1\prod_{\ell\le p}\frac{20\,r_\ell}{32^\ell d}=c_1\rho\,\frac{r_{p+1}}{\gamma_p}.
    \end{equation*}
    If $p=k$, then $\rho r_{k+1}/\gamma_k\le L$ by the definition of $\rho$. If $p<k$, then $r_{p+1}<256^{p+1}$ and $\sup_{p\ge1}256^{p+1}/\gamma_p<\infty$. Since $\log_2m_*\ge c_0L$ for $d\ge256$, in both cases $\E[Y_0/\log_2m_*]\le Cc_1$. For $c_1$ small enough,
    \begin{equation*}
        \E\Bigl[\sum_{j=1}^p\frac{Y_j}{t_j+1}+\frac{Y_0}{\log_2m_*}\Bigr]<1,
    \end{equation*}
    so there is a choice of targets and blockers with $Y_j\le t_j$ for all $j\ge1$ and $Y_0<\log_2m_*$.

    \emph{The empty box.} Fix such a choice. For each of the $Y_j$ points of type $j\ge1$, choose a low coordinate in $G_j$ other than $i_j$ and add it to the blockers; then $G_j$ contains at most $\sigma_j$ blockers. For each fixed reserve coordinate $i\in R$, form the binary pattern $(\one_{\{x_i<1/2\}})_x$ over the $Y_0$ points $x$ of type $0$. There are only $2^{Y_0}<m_*$ such patterns, so two reserve coordinates $i\ne i'$ have the same pattern, as in the proof of \cite[Lemma~2]{AHR17}. Consider the box with side $(0,h_j)$ at $i_j$ and sides $(h_j,1)$ at all blockers of $G_j$ $(1\le j\le p)$, sides $(0,1/2)$ at $i$ and $(1/2,1)$ at $i'$, and full sides elsewhere. A point that does not survive in some group $G_j$ is not low at $i_j$ or is low at a blocker, so it lies outside the box. A surviving point of type $j\ge1$ is low at an added blocker, and a point of type $0$ lies outside the sides at $i$ and $i'$. Hence the box is empty. Its volume is at least $\frac14\prod_{j\le p}h_j(1-h_j)^{\sigma_j}=\frac14\prod_jv_j$. With $U\coloneqq8/\prod_{j\le p}v_j$ we have shown that no set of $n$ points satisfying \eqref{eq:LowerN} meets all boxes of volume larger than $1/U$ in $[0,1]^{d-1}$, that is,
    \begin{equation*}
        N_{d-1}(U)\ge c_1\rho\,r_1\Big/\prod_{\ell\le p}v_\ell=\frac{c_1}{8}\rho\,r_1U.
    \end{equation*}

    \emph{Stripes.} Since $v_1^{-1}\le5r_1/64$, $v_\ell^{-1}\le r_\ell$ for $\ell\ge2$ and $r_\ell\ge1$ for $\ell\le k$, we have $U\le\prod_{\ell\le p}r_\ell\le\prod_{\ell\le k}r_\ell=T$. \Cref{lem:Stripes} with $m=\lfloor T/U\rfloor\ge T/(2U)$ gives
    \begin{equation*}
        N_d(T)\ge\frac{T}{2U}N_{d-1}(U)\ge\frac{c_1}{16}\rho\,Tr_1=\frac{c_1}{16}\min\set{P_k(d,T),\ \gamma_kLd^k},
    \end{equation*}
    by \eqref{eq:ScaleIdentities}. This proves the first claim.

    For $T\le T_k$ we have $P_k(d,T)\le P_k(d,T_k)=d^kL\le \gamma_kd^kL$, which gives the second claim. For the third, choose $k$ with $\alpha_{k-1}\le\alpha\le \alpha_k$. Then $P_k(d,T)\le d^k$, so $N_d(T)\ge cP_k(d,T)=c\,dTe^{-\lambda}$, and $\lambda=(k-\alpha)\log d/B_k\le2\log d/2^{\alpha-1}$ because $k-\alpha\le k-\alpha_{k-1}\le2$ and $B_k\ge2^{k-1}\ge2^{\alpha-1}$.
\end{proof}

\subsection{A reserve group and disjunct matrices}
\label{sec:Reserve}

The proof of the next theorem uses the same reserve group $R$ as the proof of \cref{thm:LowerUniform}. There, few points survive with exactly one low coordinate in every group, so two reserve coordinates have the same pattern on them, and the sides $(0,1/2)$ and $(1/2,1)$ at these two coordinates exclude all of them. Here the reserve group receives its own target and blockers at a smaller threshold. The matrix that records the low reserve coordinates of the remaining points has fewer than $t(s,D)$ rows, so it is not $s$-disjunct, and the missing disjunctness provides a target coordinate in $R$ together with matching blockers. This is why $t(s,D)$ enters the bound.

\begin{theorem}
    \label{thm:Transfer}
    Let $k\ge1$, $d\ge2$, $u\ge128$ with $u\le d/4$, and $T>1$ with $d^{\,\alpha_{k-1}}\le T/u\le d^k$. Let $s\coloneqq\lfloor u/64\rfloor$ and $D\coloneqq\lfloor d/32\rfloor$. Then
    \begin{equation*}
        N_d(T)\ge c\min\set{u\,P_k(d,T/u),\ \gamma_kd^k\,t(s,D)}.
    \end{equation*}
\end{theorem}

\begin{proof}
    Write $S\coloneqq T/u$, let $r_j$ be the scales \eqref{eq:Scales} for $(d,S)$, and let $p$, $G_j$, $m_j$, $s_j$, $t_j$, $h_j$, $v_j$, $R$ and $m_*$ be as in the proof of \cref{thm:LowerUniform}, applied to $(d,S)$. Write $N_*\coloneqq t(s,D)$. If $p=0$, then $uP_k(d,S)=Tr_1<256T$ and the claim follows from $N_d(T)\ge T/2$. Let $p\ge1$ and set
    \begin{equation*}
        \rho\coloneqq\min\Bigl\{1,\frac{\gamma_kN_*}{u\,r_{k+1}}\Bigr\},\qquad n<c_1\rho\,u\,r_1\Big/\prod_{\ell\le p}v_\ell .
    \end{equation*}
    Let $n$ points on $d-1$ coordinates be given. Choose targets and blockers in $G_1,\dots,G_p$ as before and, independently, a uniformly random set $Q_*\subseteq R$ of $s$ \emph{pre-blockers}. A coordinate in $R$ is low if its value is at most $h\coloneqq2/u$. For every $i\in R\setminus Q_*$ and $1\le j\le p$ let $Y_j(i)$ be the number of points of type $j$ (as in the previous proof) that are low at $i$ and not low at any pre-blocker, and let $Y_0$ be the number of points of type $0$, without any condition on $R$.

    If $i$ is chosen uniformly in $R\setminus Q_*$, then $Q_*\cup\{i\}$ is a uniform $(s+1)$-subset of $R$ and $i$ is uniform in it. A point is low at $i$ and at no pre-blocker only if exactly one of these $s+1$ coordinates is low and this coordinate is $i$, which has probability at most $1/(s+1)\le64/u$. This additional factor $64/u$ compensates for the factor $u$ in the admissible number $n$ of points. Hence, as in the previous proof, with $A\coloneqq\abs{R\setminus Q_*}^{-1}\sum_{i\in R\setminus Q_*}\sum_{j=1}^pY_j(i)/(t_j+1)$,
    \begin{equation*}
        \E A\le Cc_1,\qquad \E Y_0\le c_1\rho\,u\,\frac{r_{p+1}}{\gamma_p}\le Cc_1N_*.
    \end{equation*}
    For the last inequality we use the definition of $\rho$ if $p=k$; if $p<k$, we use $r_{p+1}<256^{p+1}$, $\rho\le1$ and $N_*\ge s+1\ge u/64$; here $D\ge\lfloor u/8\rfloor\ge s+1$ since $u\le d/4$ and $u\ge128$, and the bound $N_*\ge s+1$ holds because among any $s+1$ columns of an $s$-disjunct matrix each needs its own separating row. For $c_1$ small we have $\E[2A+Y_0/N_*]<1$, so there is a choice with $Y_0<N_*$ and $A<1/2$. Since $A$ is the average of $\sum_jY_j(i)/(t_j+1)$ over $i\in R\setminus Q_*$, more than half of these coordinates satisfy $\sum_jY_j(i)/(t_j+1)<1$. Since $\abs{R\setminus Q_*}\ge d/4-d/256$, at least $D$ coordinates have this property; fix a set $J$ of $D$ of them.

    Consider the matrix with rows indexed by the $Y_0$ points of type $0$, columns indexed by $J$, and entries $\one_{\{x_i\le h\}}$. It has fewer than $N_*=t(s,D)$ rows, so it is not $s$-disjunct: there are $i\in J$ and a set $Q'\subseteq J\setminus\{i\}$ with $\abs{Q'}\le s$ such that every point of type $0$ that is low at $i$ is low at some coordinate of $Q'$. For this $i$ we have $Y_j(i)\le t_j$ for all $j$, and we exclude the corresponding points by additional blockers in the groups $G_j$ as before. Consider the box with the sides in $G_1,\dots,G_p$ as in the previous proof, side $(0,h)$ at $i$, sides $(h,1)$ at all coordinates of $Q_*\cup Q'$, and full sides elsewhere. Points that do not survive the groups are excluded as before. A surviving point of type $j\ge1$ is either excluded in $R$ (not low at $i$ or low at a pre-blocker) or counted in $Y_j(i)$ and excluded by an added blocker. A point of type $0$ is either not low at $i$ or low at a coordinate of $Q'$. Hence the box is empty. Its volume is at least $\prod_jv_j\cdot h(1-h)^{2s}\ge\prod_jv_j\cdot\frac2u(1-\frac{4s}{u})>\prod_jv_j/u$. With $U\coloneqq2u/\prod_jv_j$ we obtain $N_{d-1}(U)\ge\frac{c_1}2\rho\,r_1U$. As before, $U\le u\prod_{\ell\le k}r_\ell=uS=T$, and \cref{lem:Stripes} gives
    \begin{equation*}
        N_d(T)\ge\frac{c_1}{4}\rho\,Tr_1=\frac{c_1}{4}\rho\,u\,P_k(d,S)=\frac{c_1}{4}\min\set{u\,P_k(d,S),\ \gamma_kd^kN_*},
    \end{equation*}
    where we used $P_k(d,S)/r_{k+1}=d^k$.
\end{proof}

\begin{corollary}
    \label{cor:LowerPhaseStart}
    For all $k\ge1$, $d\ge2$, $1\le Y\le\sqrt d$ and $T=T_kY$,
    \begin{equation*}
        N_d(T)\ge c\,P_{k+1}(d,T)\Bigl(\frac{L}{1+\log Y}\Bigr)^{1/B_{k+1}}.
    \end{equation*}
\end{corollary}

\begin{proof}
    Write $B=B_k$, $B'=B_{k+1}=2B+1$ and $w=1+\log Y$. Using $\gamma_k\ge1$ and the lower bound for $t(s,D)$ from \cref{lem:Disjunct}(c), we choose $u$ to balance $uP_k(d,T/u)$ and $d^ku^2L/w$, and set $u\coloneqq128\,Y^{(B+1)/B'}w^{B/B'}$. We may assume that $d$ is large; for bounded $d$ we have $P_{k+1}(d,T)(L/w)^{1/B'}\le dTL$, since $P_{k+1}(d,T)\le dT$ and $1\le w$, $1\le L$. As $dL$ is then bounded, the claim follows from $N_d(T)\ge T/2$ (\cref{lem:Basic}(c)), uniformly in $k$. Since $\frac12\le(B+1)/B'\le\frac23$ and $B/B'<\frac12$, we have $128\sqrt Y\le u\le128d^{1/3}(1+\log d)^{1/2}$, so $u\le d/4$ and $s=\lfloor u/64\rfloor\le\sqrt D$ with $D=\lfloor d/32\rfloor$, and $\log(2u)\asymp w$. Moreover $T/u\le T_k\sqrt Y\le d^{\alpha_k}Ld^{1/4}\le d^k$, and $T/u\ge T_kY^{1/3}/(128w)\ge d^{\alpha_{k-1}}$ since $\alpha_k-\alpha_{k-1}\ge\frac12$. By \cref{lem:Disjunct}(c), $t(s,D)\ge c\,u^2L/\log(2u)\ge c\,u^2L/w$. By \cref{lem:Identities}(b) and (e), $P_k(d,T)=d^kLY^{1+1/B}$ and hence
    \begin{equation*}
        u\,P_k(d,T/u)=u^{-1/B}P_k(d,T)\ge c\,d^kLY^{1+1/B'}w^{-1/B'},\qquad d^k\frac{u^2L}{w}\ge c\,d^kLY^{1+1/B'}w^{-1/B'},
    \end{equation*}
    where we used $B'=2B+1$ to simplify the exponents. Hence \cref{thm:Transfer} gives $N_d(T)\ge c\,d^kLY^{1+1/B'}w^{-1/B'}$. Finally, by \cref{lem:Identities}(b) and (e),
    \begin{equation*}
        P_{k+1}(d,T)\Bigl(\frac Lw\Bigr)^{1/B'}=d^kL^{1-1/B'}Y^{1+1/B'}\Bigl(\frac Lw\Bigr)^{1/B'}=d^kLY^{1+1/B'}w^{-1/B'}. \qedhere
    \end{equation*}
\end{proof}

\begin{corollary}
    \label{cor:LowerF}
    For all $d\ge2$ and $T\ge4$, $N_d(T)\ge c\,F(d,T)$.
\end{corollary}

\begin{proof}
    Let $k$ be the phase of $T$ and $v$ as in \eqref{eq:DefF}; recall $T>T_{k-1}\ge d^{\alpha_{k-1}}$. If $k=1$ and $4\le T\le4\sqrt d$, then $v\asymp\log(2T)$ and $F(d,T)\asymp T^2L/\log(2T)$, and the claim follows from \cite[Theorem~1]{TVV24}, which gives $N(\eps,d)>c\log d/(\eps^2\log(1/\eps))$ for $1/(4\sqrt d)\le\eps\le1/4$. If $k=1$ and $T>4\sqrt d$, or if $k\ge2$ and $T/T_{k-1}>\sqrt d$, then $T/T_{k-1}>\sqrt d$, so $v\ge\min\{L,1+\frac12\log d\}\ge L/2$ and $F(d,T)\le2P_k(d,T)$, and \cref{thm:LowerUniform} applies. If $k\ge2$ and $T/T_{k-1}\le\sqrt d$, then $v=1+\log(T/T_{k-1})$ and \cref{cor:LowerPhaseStart}, applied with $k-1$ in place of $k$ and $Y=T/T_{k-1}$, gives $N_d(T)\ge cF(d,T)$.
\end{proof}

\section{Clamping, witnesses and polynomial masks}
\label{sec:Witnesses}

This section collects the tools for the upper bounds. All constructions are probabilistic: we exhibit a finite family of \emph{witnesses}, that is, events of positive probability, and we use the union bound over the witnesses. For clamping, the event $\xi\in W$ guarantees that the clamped point lies in the box. When coordinates are overwritten, the witness event and a mask that contains the target coordinate and avoids the disturbing coordinates together guarantee a hit.

\subsection{Why the marginal distributions must change}

For $T\ge2$, the following proposition shows that if $n=o(dT)$, the probability that $n$ random points, each uniformly distributed in $\cube$, meet every box of volume greater than $1/T$ tends to zero, even under arbitrary dependence between the points. This bound applies to independent uniform samples as well as to randomized designs such as scrambled nets and Latin hypercube samples. In particular, for every fixed $\alpha>0$, the success probability tends to zero at the sample sizes given by \cref{thm:Polynomial}.

\begin{proposition}
    \label{prop:UniformMarginals}
    Let $d\ge2$, $T\ge2$, and let $X^1,\dots,X^n$ be random points in $\cube$, each of which is uniformly distributed in $\cube$; the joint distribution is arbitrary. Then the probability that $\{X^1,\dots,X^n\}$ meets every box of volume larger than $1/T$ is at most $4n/(dT)$.
\end{proposition}

\begin{proof}
    Let $A$ be the set of indices $\nu$ with $X^\nu_1\in(0,2/T)$, and for $\nu\in A$ let $j_\nu\in\{2,\dots,d\}$ be a coordinate with $X^\nu_{j_\nu}=\min_{j\ge2}X^\nu_j$. For $2\le j\le d$ let $c_j$ be the maximum of $X^\nu_j$ over $\nu\in A$ with $j_\nu=j$, and $c_j=0$ if there is no such $\nu$. The box with side $(0,2/T)$ at the first coordinate and sides $(c_j,1)$ at the coordinates $j\ge2$ contains no point $X^\nu$: if $\nu\notin A$, the first coordinate is outside, and if $\nu\in A$, then $X^\nu_{j_\nu}\le c_{j_\nu}$. A related construction, which assigns each point to its largest coordinate, appears in \cite[\S2.2.2]{HKKR20}. With $S\coloneqq\sum_{\nu\in A}\min_{j\ge2}X^\nu_j\ge\sum_jc_j$, the volume of the box is at least $(2/T)(1-S)$, which exceeds $1/T$ if $S<1/2$. Since the coordinates of each $X^\nu$ are independent and uniform, $\E S=n\cdot(2/T)\cdot(1/d)$, and Markov's inequality gives $\Prob(S\ge1/2)\le4n/(dT)$.
\end{proof}

\subsection{Clamping and grid witnesses}
\label{sec:Clamping}

For $0<a<1/2$ let $\clamp a(x)\coloneqq\min\{1-a,\max\{a,x\}\}$ for $x\in[0,1]$, and apply $\clamp a$ coordinatewise to points of $\cube$ \cite[\S2, immediately before Definition~2.2]{Litvak21}.

\begin{lemma}
    \label{lem:Clamp}
    Let $0<a<1/2$ and let $I\subseteq[0,1]$ be an open interval that meets $(a,1-a)$. Then $\clamp a^{-1}(I)$ is an interval containing $I$. If $I\supseteq[a,1-a]$, then $\clamp a^{-1}(I)=[0,1]$; otherwise the deficit of $I$ is at least $a$.
\end{lemma}

\begin{proof}
    The map $\clamp a$ is the identity on $[a,1-a]$ and constant on $[0,a]$ and on $[1-a,1]$, which gives the first two statements. If $I=(x,y)$ misses $a$, then $x\ge a$ because $I$ meets $(a,1-a)$, so $1-\vol I\ge x\ge a$; the case $1-a\notin I$ is symmetric.
\end{proof}

For an interval $J\subseteq[0,1]$ and $M\in\N$, the \emph{inner rounding} of $J$ to the grid $M^{-1}\Z$ is $J$ itself if $J\supseteq(0,1)$, and otherwise the largest open interval with endpoints in $M^{-1}\Z$ contained in $J$; it is empty if $J$ contains no such interval of positive length.

\begin{lemma}
    \label{lem:Rounding}
    Let $J_1,\dots,J_m\subseteq[0,1]$ be intervals of positive length and let $M\ge16\sum_j1/\vol{J_j}$. Then the inner roundings $J_j'$ satisfy $\prod_j\vol{J_j'}\ge\frac78\prod_j\vol{J_j}$.
\end{lemma}

\begin{proof}
    Each endpoint moves by less than $1/M$, so $\vol{J_j'}\ge\vol{J_j}(1-x_j)$ with $x_j=2/(M\vol{J_j})$, and $\prod_j(1-x_j)\ge1-\sum_jx_j\ge7/8$.
\end{proof}

The next lemma is our version of Litvak's approximation of boxes by a finite family \cite{Litvak21}; it treats all boxes whose sides meet the interior band $(a,1-a)$.

\begin{lemma}[Core witnesses]
    \label{lem:CoreWitnesses}
    Let $d\ge1$, $U>1$ and $0<a\le1/4$, and let $\calB$ be the family of boxes in $\cube$ of volume larger than $1/U$ all of whose sides meet $(a,1-a)$. Let $M\coloneqq\lceil16(d+U)\rceil$.
    \begin{enumerate}[label=\textup{(\alph*)}]
        \item For every $B=\prod_jI_j\in\calB$, the inner rounding $W$ of $\prod_j\clamp a^{-1}(I_j)$ to $M^{-1}\Z$ satisfies $W\subseteq\clamp a^{-1}(B)$, $\vol W\ge\frac78\prod_j\vol{\clamp a^{-1}(I_j)}\ge\frac78\vol B$, and $W$ has fewer than $a^{-1}\log U$ non-full sides. The number of boxes $W$ arising in this way is at most $\exp\bigl(C(1+a^{-1}\log U)\log(2d+2U)\bigr)$.
        \item Let $X^1,\dots,X^n$ be independent and uniformly distributed in $\cube$, where $n\ge C\,U(1+a^{-1}\log U)\log(2d+2U)$. Then with positive probability the points $\clamp a(X^1),\dots,\clamp a(X^n)$ meet every box in $\calB$. In particular, at most $\lceil C\,U(1+a^{-1}\log U)\log(2d+2U)\rceil$ points meet every box in $\calB$.
    \end{enumerate}
\end{lemma}

\begin{proof}
    (a) By \cref{lem:Clamp}, $J_j\coloneqq\clamp a^{-1}(I_j)\supseteq I_j$, and $J_j$ is not full only if the deficit of $I_j$ is at least $a$. Since $\sum_j(1-\vol{I_j})<\log U$, fewer than $a^{-1}\log U$ of the $J_j$ are not full. Moreover $\sum_j1/\vol{J_j}\le\sum_j1/\vol{I_j}<d+U$ by \eqref{eq:SumProduct}, so \cref{lem:Rounding} applies. A box $W$ is determined by its set of non-full sides and two grid points on each of them, which gives the bound on their number.

    (b) Every $W$ from (a) has volume larger than $7/(8U)$, so it misses all $X^\nu$ with probability at most $(1-7/(8U))^n\le\exp(-7n/(8U))$. By the union bound, with positive probability every $W$ contains some $X^\nu$, and then $\clamp a(X^\nu)\in B$.
\end{proof}

\subsection{Polynomial masks}

The following family of coordinate sets is the classical code of Kautz and Singleton \cite{KautzSingleton64}.

\begin{lemma}
    \label{lem:KautzSingleton}
    Let $g\ge1$ be an integer and $q$ a prime power with $q^{g+1}\ge d$. There are sets $S_{t,s}\subseteq\{1,\dots,d\}$, $(t,s)\in\F_q^2$, such that every coordinate lies in exactly $q$ of them, and any two distinct coordinates lie together in at most $g$ of them.
\end{lemma}

\begin{proof}
    Choose distinct polynomials $f_1,\dots,f_d\in\F_q[x]$ of degree at most $g$ and let $S_{t,s}\coloneqq\{j:f_j(t)=s\}$. Coordinate $i$ lies in $S_{t,f_i(t)}$ for each $t\in\F_q$ and in no other set. If $i\ne j$ lie in a common set $S_{t,s}$, then $t$ is a root of the nonzero polynomial $f_i-f_j$, which has at most $g$ roots.
\end{proof}

We now formulate the mask construction in an abstract form, which is used in \cref{sec:FirstPhase,sec:Recursion} with different random points. Let $0<X\le1/8$. For a box $B=\prod_jI_j$ and a coordinate $i$, a coordinate $j\ne i$ is \emph{disturbing} for $(B,i)$ if $I_j\not\supseteq[X,2X]$; let $K(B,i)$ be the number of disturbing coordinates. Each disturbing side has length at most $1-X$. Let $R(B,i)\coloneqq0$ if $K(B,i)X\le1$, and otherwise let $R(B,i)$ be the power of two with $R<K(B,i)X\le2R$. For $y\in\cube$, $z\in[0,1]$ and $S\subseteq\{1,\dots,d\}$ let $y^{S\gets z}$ be the point obtained from $y$ by replacing all coordinates in $S$ by $z$. In the next lemma the witness event guarantees $z\in I_i$ and $y_j\in I_j$ for all $j\ne i$. The point $y^{S\gets z}$ then lies in $B$ if the mask $S$ contains the target coordinate $i$ and avoids all disturbing coordinates, since $z\in[X,2X]\subseteq I_j$ for every other $j\in S$. The small pairwise overlap of the masks in \cref{lem:KautzSingleton} ensures that the few disturbing coordinates block only few of the masks through $i$.

\begin{lemma}[Masks]
    \label{lem:Masks}
    Let $d\ge2$, $T>1$, $0<X\le1/8$ with $TX\ge1/4$, and let $g\ge1$ be an integer with $d\le X^{-(g+1)}$. Let $c_0,\sigma,C_0>0$. Let $\calA$ be a set of pairs $(B,i)$ of a box $B=\prod_jI_j$ and a coordinate $i$ such that $K(B,i)X\le\log(4TX)$ for all $(B,i)\in\calA$. Let $(z,y)$ be a random pair on a probability space $\Omega$, with $z\in[X,2X]$ and $y\in\cube$, and assume that to every $(B,i)\in\calA$ an event $W(B,i)\subseteq\Omega$ and an integer $h(B,i)\ge0$ are assigned such that:
    \begin{enumerate}[label=\textup{(\roman*)}]
        \item on $W(B,i)$, we have $z\in I_i$ and $y_j\in I_j$ for all $j\ne i$;
        \item $\Prob(W(B,i))\ge c_0e^{\sigma R(B,i)}2^{h(B,i)}/(TX)$;
        \item for all $R$ and $h$, the number of distinct pairs $(i,W(B,i))$ with $R(B,i)=R$ and $h(B,i)=h$ is at most $\exp(C_0g2^h/X)$.
    \end{enumerate}
    Then there is a set of at most $C g^2T/X$ points of the form $y^{S\gets z}$ that meets every box $B$ with $(B,i)\in\calA$ for some $i$; here $C$ depends only on $c_0,\sigma,C_0$.
\end{lemma}

\begin{proof}
    Let $C_1,C_2$ be large constants depending on $c_0,\sigma,C_0$. For each value $R\in\{0\}\cup\{2^\nu:\nu\in\Z_{\ge0},\ 2^\nu\le\log(4TX)\}$ let $q_R$ be a power of two with $C_1g(1+R)/X\le q_R<2C_1g(1+R)/X$; then $q_R\ge1/X$, so $q_R^{g+1}\ge d$, and \cref{lem:KautzSingleton} provides masks $S^R_{t,s}$, $(t,s)\in\F_{q_R}^2$. Let $m_R\coloneqq\lceil C_2TXe^{-\sigma R}\rceil$. For every $R$ and every mask $S^R_{t,s}$ draw $m_R$ independent repetitions $\omega^1,\dots,\omega^{m_R}\in\Omega$ of the whole experiment, independently for different masks, let $(z^\mu,y^\mu)$ be the random pair at $\omega^\mu$, and take the points $(y^\mu)^{S^R_{t,s}\gets z^\mu}$. Call the mask \emph{successful} for $(B,i)$ if $\omega^\mu\in W(B,i)$ for at least one $\mu$.

    Fix $(B,i)\in\calA$ with $R(B,i)=R$ and $h(B,i)=h$. Each of the $q_R$ masks containing $i$ fails to be successful with probability at most $\exp(-m_R\Prob(W(B,i)))\le\exp(-C_2c_02^h)$, independently. Hence at most $q_R/2$ of them are successful with probability at most $2^{q_R}\exp(-C_2c_02^hq_R/2)\le\exp(-2^hq_R)$ for $C_2$ large. By (iii) and $q_R\ge C_1g(1+R)/X$ with $C_1\ge C_0+1$, the probability that this happens for some pair with these values of $R$ and $h$ is at most $\exp(C_0g2^h/X-2^hq_R)\le\exp(-8(1+R)2^h)$, since $g/X\ge8$. The sum over all $R$ and $h$ is less than one. Hence there is an outcome in which, for every $(B,i)\in\calA$, more than $q_R/2$ masks containing $i$ are successful for $(B,i)$.

    In this outcome, let $(B,i)\in\calA$. The number of disturbing coordinates satisfies $K\le2(1+R)/X$, so by \cref{lem:KautzSingleton} at most $gK\le2g(1+R)/X\le q_R/4$ masks containing $i$ also contain a disturbing coordinate. Hence some successful mask $S\ni i$ contains no disturbing coordinate. Let $\mu$ be such that $\omega^\mu\in W(B,i)$ for this mask. The point $(y^\mu)^{S\gets z^\mu}$ has coordinate $z^\mu\in I_i$ at $i$, coordinate $z^\mu\in[X,2X]\subseteq I_j$ at every $j\in S\setminus\{i\}$, since such $j$ are not disturbing, and coordinate $y^\mu_j\in I_j$ at every $j\notin S$. So it lies in $B$.

    The number of points is $\sum_Rq_R^2m_R\le Cg^2X^{-2}\sum_R(1+R)^2(1+TXe^{-\sigma R})\le Cg^2T/X$, where we used $\sum_R(1+R)^2\le C(1+\log(4TX))^2\le C\,TX$ for $TX\ge1/4$ and $\sum_R(1+R)^2e^{-\sigma R}\le C_\sigma$.
\end{proof}

The next lemma selects the band for a side inside a boundary strip.

\begin{lemma}[Bands]
    \label{lem:Bands}
    Let $T>1$, $0<x_0\le a\le1/16$, and let $I\subseteq[0,2a]$ be an open interval of length $\ell>1/T$. Then either $I\subseteq[0,4x_0]$, or there is an integer $\nu\ge0$ such that $X\coloneqq2^\nu x_0<2a$ and $J\coloneqq I\cap(X,2X)$ has length at least $\ell/4$; in the latter case $\ell\le4X$ and $TX>1/4$. The same holds for intervals $I\subseteq[1-2a,1]$ after the reflection $x\mapsto1-x$.
\end{lemma}

\begin{proof}
    Let $v=\sup I$ and suppose $v>4x_0$. Since $\ell\le v$, the right half of $I$ lies in $[v/2,v]$, and $v/2>2x_0$. The interval $[v/2,v]$ meets the interiors of at most two of the intervals $[2^\nu x_0,2^{\nu+1}x_0]$, $\nu\ge0$, and these cover $[v/2,v]$. Hence one of them, $[X,2X]$, contains a part $J$ of the right half of length at least $\ell/4$. Then $X<v\le2a$, and $v/2\le2X$ gives $\ell\le v\le4X$; finally $TX\ge T\ell/4>1/4$.
\end{proof}

\section{The first phase}
\label{sec:FirstPhase}

The constructions of this section apply for $2\le T\le d$ and provide the base case of the induction in \cref{sec:Recursion}. We prove \eqref{eq:FirstPhaseIntro} and the reduction of the first phase to disjunct matrices.

\subsection{An unconditional bound}

\begin{proposition}
    \label{prop:FirstPhase}
    For all $d\ge2$ and $2\le T\le d$,
    \begin{equation*}
        N_d(T)\le C\,T^2\min\set{L,\ (L/\log(2T))^2}.
    \end{equation*}
\end{proposition}

The two terms in the minimum come from two constructions: independent points, uniformly distributed in an inner cube, give $CT^2L$, and clamping together with polynomial masks gives $CT^2(L/\log(2T))^2$. The second term is smaller once $\log(2T)>\sqrt L$.

\begin{proof}
    \emph{The bound $CT^2L$.} Let $b\coloneqq1/(16T)$ and let $X^1,\dots,X^n$ be independent and uniformly distributed in the inner cube $[b,1-b]^d$; write $X^\nu=b+(1-2b)\xi^\nu$ with $\xi^\nu$ uniform in $\cube$. For a box $B=\prod_jI_j$ of volume larger than $1/T$ with side lengths $\ell_j\coloneqq\vol{I_j}$ let $J_j\coloneqq\{u\in[0,1]:b+(1-2b)u\in I_j\}$ and $p_j\coloneqq\vol{J_j}$. Call the side $I_j$ \emph{active} if $J_j\ne[0,1]$. An active side of length $\ell_j\ge3/4$ can stick out of $[b,1-b]$ at only one end, so $p_j\ge(\ell_j-b)/(1-2b)\ge\ell_j(1+b/2)\ge\ell_je^{b/4}$. A side with $\ell_j<3/4$ satisfies $\ell_j>1/T=16b$ and $p_j\ge\ell_j-2b\ge\ell_je^{-4b/\ell_j}$. Since $1/\ell_j-1\ge1/(4\ell_j)$ for $\ell_j<3/4$, \eqref{eq:SumProduct} gives $\sum_{\ell_j<3/4}1/\ell_j\le4\sum_j(1/\ell_j-1)<4T$. Hence, if $k_1$ denotes the number of active sides of length at least $3/4$,
    \begin{equation*}
        \prod_jp_j\ge\vol B\,e^{bk_1/4}e^{-16bT}>e^{-1}e^{bk_1/4}/T .
    \end{equation*}
    There are fewer than $4\log T$ sides of length less than $3/4$, so the number $k$ of active sides satisfies $k\le k_1+4\log T$. All $p_j\ge\ell_j/2$, so $\sum_j1/p_j<2(d+T)\le4d$, and by \cref{lem:Rounding} the inner rounding $W$ of $\prod_jJ_j$ to the grid of mesh $1/\lceil64d\rceil$ satisfies $\vol W\ge\frac78\prod_jp_j\ge c\,e^{bk/4}/T$, since $b\log T\le1$. The number of such grid boxes with $k$ non-full sides is at most $(Cd)^{3k}$. For $n=\lceil C_1T^2L\rceil$, the probability that some such grid box with $k$ non-full sides contains no $\xi^\nu$ is at most $(Cd)^{3k}\exp(-cC_1LTe^{k/(64T)})$. Since $Te^{k/(64T)}\ge(k+1)/65$ (consider $k\le64T$ and $k>64T$ separately), the sum over $k\ge0$ is less than one for $C_1$ large. If $\xi^\nu\in W$, then $X^\nu\in B$.

    \emph{The bound $CT^2(L/s)^2$, $s\coloneqq\log(2T)$.} By the first part we may assume $T\ge T_*$ for a large absolute $T_*$. Let $a\coloneqq s^2/T\le1/32$. By \cref{lem:CoreWitnesses} with radius $2a$ and $U=T$, all boxes of volume larger than $1/T$ whose sides meet $(2a,1-2a)$ are met by $CT(1+a^{-1}\log T)\log(4d)\le CT^2L/s$ points. Every other box has a side $I_i$ contained in $[0,2a]$ or in $[1-2a,1]$; by symmetry we consider $[0,2a]$. We apply \cref{lem:Bands} with $x_0\coloneqq1/(4T)$. Since $\vol{I_i}>1/T=4x_0$, the first alternative is impossible, so there is a band $[X,2X]$ with $X=2^\nu x_0<2a$ such that $J\coloneqq I_i\cap(X,2X)$ has length at least $\vol{I_i}/4$, and $\vol{I_i}\le4X$, $TX>1/4$. Fix $X$ and let $\calA_X$ be the set of such pairs $(B,i)$. We verify the hypotheses of \cref{lem:Masks} with $g\coloneqq\lceil2L/s\rceil$, $\sigma=1$ and $h\equiv0$.

    Since $X\le2s^2/T$, we have $\log(1/X)\ge s/2$ for $T\ge T_*$, hence $X^{-(g+1)}\ge e^{L}\ge d$. The box obtained from $B$ by deleting the side $I_i$ has volume larger than $1/(T\vol{I_i})\ge1/V$ with $V\coloneqq4TX\le8s^2$, so $K(B,i)X\le-\sum_{j\ne i}\log\vol{I_j}<\log V$. Let $z$ be uniform in $[X,2X]$, let $\xi$ be uniform in $\cube$ and independent of $z$, and set $y\coloneqq\clamp b(\xi)$ with $b\coloneqq1/(8V)$. Every side $I_j$, $j\ne i$, has length larger than $1/V=8b$ and hence meets $(b,1-b)$. Let $W'$ be the grid box of \cref{lem:CoreWitnesses}(a) for the box $\prod_{j\ne i}I_j$ in dimension $d-1$, with radius $b$ and $U$ replaced by $V$, extended by a full side at $i$. Let $J'$ be the inner rounding of $J$ to the grid $X\lceil64TX\rceil^{-1}\Z$. Under $x\mapsto x/X-1$ the band $[X,2X]$ becomes $[0,1]$ and $J$ becomes an interval of length $\vol J/X$; since $\vol J>1/(4T)$, we have $\lceil64TX\rceil\ge16X/\vol J$, so \cref{lem:Rounding} applies and gives $\vol{J'}\ge\frac78\vol J$. Set $W(B,i)\coloneqq\{z\in J'\}\cap\{\xi\in W'\}$. Then (i) of \cref{lem:Masks} holds: on $W(B,i)$ we have $z\in J'\subseteq I_i$, and $\xi\in W'$ gives $\clamp b(\xi_j)\in I_j$ for all $j\ne i$ by \cref{lem:CoreWitnesses}(a). For (ii), every disturbing side whose preimage under $\clamp b$ is full gains the factor $1/\vol{I_j}\ge e^X$; at most $b^{-1}\log V=8V\log V$ preimages are not full, and $8XV\log V\le1$ for $T\ge T_*$. Therefore
    \begin{equation*}
        \Prob(W(B,i))\ge\frac78\cdot\frac{\vol{I_i}}{4X}\cdot\frac78\prod_{j\ne i}\vol{\clamp b^{-1}(I_j)}\ge\frac{c}{X}\vol{I_i}\cdot\frac{e^{K(B,i)X-1}}{T\vol{I_i}}\ge\frac{c\,e^{R(B,i)}}{TX}.
    \end{equation*}
    For (iii), a pair $(i,W(B,i))$ is determined by $i$, two grid points for $J'$ and the box $W'$, so by \cref{lem:CoreWitnesses}(a) the logarithm of the number of pairs is at most $C(1+V\log V)L\le Cs^2\log(2s)L$, which is at most $LT/s^3\le g/X$ for $T\ge T_*$. Hence \cref{lem:Masks} gives $Cg^2T/X\le C(L/s)^2T/X$ points for the band $[X,2X]$, and the sum over $X=2^\nu/(4T)$ and over both boundary strips is at most $C(L/s)^2T^2$.
\end{proof}

\subsection{Robust disjunct matrices}

To replace the polynomial masks by disjunct matrices we need more than disjunctness. For a fixed overwrite value $z$, only the coordinates $j\ne i$ for which $z\notin I_j$ need to be avoided. For a fixed witness, only a random subset of the masks is successful. For each set $Q$ of at most $r$ disturbing coordinates, at least one successful mask must contain the target $i$ and avoid $Q$. We therefore need that a target column is separated from any $r$ other columns by many rows.

\needspace{6\baselineskip}
\begin{lemma}
    \label{lem:RobustDisjunct}
    There are absolute constants $\eta_1\in(0,1)$ and $c>0$ with the following property. Let $d\ge2$, let $2\le r\le d^{\eta_1}$ be an integer, and let $n\coloneqq t(4r,4d)$. Then there is a binary matrix with $d$ columns and at most $n$ rows in which every column has at most $n/r$ ones and, for every column $i$ and every set $Q$ of at most $r$ other columns, at least $c\,rL/\log(2r)$ rows separate $i$ from $Q$.
\end{lemma}

\begin{proof}
    By \cref{lem:Disjunct}(b), $n\le C_0r^2L$. Start with a $4r$-disjunct matrix with $4d$ columns and $n$ rows. As long as some column has more than $n/r$ ones, delete this column together with all rows in which it has a one. The deleted row sets are disjoint and each has more than $n/r$ elements, so fewer than $r$ columns are deleted. The remaining matrix, which we call the \emph{intermediate} matrix, has at least $4d-r$ columns of weight at most $n/r$, and it is $3r$-disjunct: given a column $i$ and a set $Q$ of $3r$ other columns, the original matrix has a row separating $i$ from $Q$ together with the deleted columns, and this row has not been deleted because all deleted columns vanish on it.

    Call a set $P$ of rows \emph{private} for a column $i$ of the intermediate matrix if $i$ is the only column of the intermediate matrix that has a one on every row of $P$. Distinct columns have distinct private sets. Let $\tau\coloneqq\lfloor c_1L/\log(2r)\rfloor$, where $c_1>0$ is small; choosing $\eta_1$ small in terms of $c_1$, we have $\tau\ge1$ and $\tau\ge c_1L/(2\log(2r))$. The number of row sets of size at most $\tau$ is at most
    \begin{equation*}
        \sum_{j\le\tau}\binom nj\le\Bigl(\frac{en}{\tau}\Bigr)^\tau\le\exp\Bigl(\frac{c_1L}{\log(2r)}\log\frac{2eC_0r^2\log(2r)}{c_1}\Bigr)<d
    \end{equation*}
    for $c_1$ small, since $\log(r^2\log(2r))\le C\log(2r)$ and $c_1(C+\log(1/c_1))\to0$ as $c_1\to0$. Hence fewer than $d$ columns of the intermediate matrix have a private set of size at most $\tau$, and we can choose $d$ columns without such a private set. Their restriction to the rows of the intermediate matrix is the required matrix.

    Suppose that a column $i$ of this matrix is separated from a set $Q$ of $r$ other columns by at most $r\tau$ rows. Partition these rows into at most $r$ sets of size at most $\tau$. None of these sets is private for $i$, so each of them is covered by a column of the intermediate matrix other than $i$. These at most $r$ columns together with $Q$ cover all rows on which $i$ has a one, which contradicts the $3r$-disjunctness of the intermediate matrix. Private sets and this partition of the remaining rows follow Füredi's proof of~(3) in \cite[p.~173]{Furedi96}. Hence at least $r\tau\ge c_1rL/(2\log(2r))$ rows separate $i$ from $Q$. Sets $Q$ with fewer than $r$ elements are contained in sets with $r$ elements.
\end{proof}

\subsection{Reduction to disjunct matrices}

\begin{proposition}
    \label{prop:DisjunctBase}
    There are absolute constants $\eta_0\in(0,1/8)$ and $T_*\ge2$ such that for all $d\ge2$ and $T_*\le T\le d^{\eta_0}$, with $q\coloneqq\log(2T)$,
    \begin{equation*}
        N_d(T)\le C\,\frac{T^2L}{q}\,\Gamma,\qquad \Gamma\coloneqq\max\Bigl(\set{1}\cup\Bigl\{\frac{t(8r,4d)\log(2r)}{r^2L}:r\in\N,\ \frac{T}{8q^2}\le r\le16T\Bigr\}\Bigr).
    \end{equation*}
\end{proposition}

\begin{proof}
    Let $a\coloneqq q^2/T$. As in the proof of \cref{prop:FirstPhase}, the boxes whose sides all meet $(2a,1-2a)$ cost $CT^2L/q$ points. Consider the boxes with a side $I_i\subseteq[0,2a]$; the other boundary strip is symmetric. Choose $u\in\{1,2,4,\dots\}$ with $h\coloneqq u/T\le\vol{I_i}<2h$; then $u\le2q^2$. The grid $\{jh/4:j\in\N,\ jh/4\le2a\}$ has a point $z$ in the interior of $I_i$. Fix $u$ and such a value $z=jh/4$, and let $\calA_{u,z}$ be the set of pairs $(B,i)$ with these properties.

    For $(B,i)\in\calA_{u,z}$, the box $\prod_{j\ne i}I_j$ has volume larger than $1/(2u)$. Every side $I_j$, $j\ne i$, that does not contain $z$ has deficit at least $z$, so the number of such sides is less than $\log(2u)/z\le r\coloneqq\lceil\log(2u)/z\rceil$. Since $u/(4T)\le z\le2q^2/T$, we have $T/(8q^2)\le r\le16T$, and $2r\le32T\le d^{\eta_1}$ if $\eta_0<\eta_1$ and $T_*$ is large. Let $M$ be the matrix of \cref{lem:RobustDisjunct} with parameter $2r$; it has $n_r\le t(8r,4d)$ rows, each column has at most $w\coloneqq t(8r,4d)/(2r)\le C_1rL$ ones, and every column is separated from any $2r$ other columns by at least $b_*\coloneqq c\,rL/\log(2r)$ rows. We regard each row of $M$ as a mask $S\subseteq\{1,\dots,d\}$.

    Let $b\coloneqq1/(8u)$. Every side $I_j$, $j\ne i$, has length larger than $1/(2u)=4b$, so \cref{lem:CoreWitnesses}(a), applied in dimension $d-1$ with radius $b$ and $U=2u$, gives a grid box in dimension $d-1$ that is contained in $\prod_{j\ne i}\clamp b^{-1}(I_j)$ and has volume at least $7/(16u)$; as in the proof of \cref{prop:FirstPhase}, let $W'$ be this grid box extended by a full side at $i$. The pairs $(i,W')$ arising in this way number at most $\exp(C_2u\log(2u)L)$. For every mask $S$ draw $m\coloneqq\lceil2u\rceil$ independent uniform points $\xi^{S,1},\dots,\xi^{S,m}\in\cube$, and take the points $\clamp b(\xi^{S,\mu})^{S\gets z}$. A mask $S$ is \emph{successful} for $(i,W')$ if some $\xi^{S,\mu}$ lies in $W'$; this has probability at least $1-e^{-7/8}\ge1/2$, independently for different masks.

    Fix $(i,W')$ and let $\calS_i$ be the set of the $w_i\le w$ masks containing $i$. By independent thinning of the successful masks we obtain a random set $A\subseteq\calS_i$ of successful masks that contains each mask of $\calS_i$ independently with probability exactly $1/2$. For $A'\subseteq\calS_i$ let $f(A')$ be the minimum, over all sets $Q$ of at most $r$ coordinates other than $i$, of the number of masks in $A'$ disjoint from $Q$. For any two such sets $Q_1,Q_2$ at least $b_*$ masks in $\calS_i$ are disjoint from $Q_1\cup Q_2$, and each of them belongs to $A$ or to its complement $A^c$ in $\calS_i$; hence $f(A)+f(A^c)\ge b_*$. Since $A$ and $A^c$ have the same distribution, $\E f(A)\ge b_*/2$. Changing the membership of one mask changes $f$ by at most one. We use the bounded-differences inequality of McDiarmid \cite{McDiarmid89}: if $Y_1,\dots,Y_p$ are independent and $g$ changes by at most one when one of its arguments is changed, then
    \begin{equation}\label{eq:McDiarmid}
        \Prob\bigl(g(Y_1,\dots,Y_p)\le\E g(Y_1,\dots,Y_p)-\theta\bigr)\le\exp(-2\theta^2/p)\qquad(\theta\ge0).
    \end{equation}
    Applied to $f(A)$ as a function of the $w_i$ independent indicators of the events $S\in A$, $S\in\calS_i$, with $\theta=b_*/2$, it gives
    \begin{equation*}
        \Prob(f(A)=0)\le\exp\Bigl(-\frac{b_*^2}{2w_i}\Bigr)\le\exp\Bigl(-c\,\frac{rL}{\log^2(2r)}\Bigr)\le\exp\Bigl(-c\,\frac{TL}{q^4}\Bigr),
    \end{equation*}
    using $r\ge T/(8q^2)$ and $\log(2r)\le2q$. For $T\ge T_*$ this is smaller than $\exp(-C_2u\log(2u)L-1)$, since $u\le2q^2$. By the union bound there is an outcome with $f(A)\ge1$ for all pairs $(i,W')$. Now let $(B,i)\in\calA_{u,z}$, let $W'$ be its grid box and $Q$ the set of coordinates $j\ne i$ with $z\notin I_j$. Since $\abs Q\le r$, some successful mask $S\ni i$ is disjoint from $Q$, and the point $\clamp b(\xi^{S,\mu})^{S\gets z}$ with $\xi^{S,\mu}\in W'$ lies in $B$: its $i$-th coordinate is $z\in I_i$, its coordinates in $S\setminus\{i\}$ are $z\in I_j$, and its other coordinates lie in $I_j$ by \cref{lem:CoreWitnesses}(a), since $\xi^{S,\mu}\in W'$.

    For fixed $(u,z)$ we used $n_rm\le C\,u\,t(8r,4d)\le C\Gamma ur^2L/\log(2r)\le C\Gamma ur^2L/q$ points, since $\log(2r)\ge q/2$ for $T\ge T_*$. With $z=ju/(4T)\le2a\le1$ we have $r\le10\,T\log(2u)/(ju)$, and summing over $j\ge1$ and dyadic $u$ gives
    \begin{equation*}
        \sum_{u}\sum_{j\ge1}ur^2\le100\,T^2\sum_u\frac{\log^2(2u)}{u}\sum_{j\ge1}\frac1{j^2}\le C\,T^2.
    \end{equation*}
    Together with the core and the other boundary strip we obtain the claim.
\end{proof}

For $d\ge2$ we measure the disjunct-matrix problem in condition \textup{(i)} of \cref{cor:Equivalence} for $D=d$ by
\begin{equation}\label{eq:DefG}
    G_d\coloneqq\max\Bigl(\set{1}\cup\Bigl\{\frac{t(r,d)\log(2r)}{r^2\log(2d)}:2\le r\le\sqrt d\Bigr\}\Bigr).
\end{equation}
The random construction gives $t(r,d)\le Cr^2\log d$ and hence $G_d\lesssim\log d$.

\begin{corollary}
    \label{cor:FirstPhaseG}
    For all $d\ge2$ and $2\le T\le d$,
    \begin{equation*}
        N_d(T)\le C\,T^2\min\set{L,\ (L/\log(2T))^2,\ G_dL/\log(2T)}.
    \end{equation*}
    Moreover, condition \textup{(i)} of \cref{cor:Equivalence} holds if and only if $N_d(T)\lesssim T^2L/\log(2T)$ for all $d\ge2$ and $4\le T\le\sqrt d$.
\end{corollary}

\begin{proof}
    The first two terms are \cref{prop:FirstPhase}. For the third, if $d<d_0$, then $\log(2T)\le\log(2d_0)$ since $T\le d$, so $G_dL/\log(2T)\ge L/\log(2d_0)$ by $G_d\ge1$, and the bound follows from the first one. Now let $d\ge d_0$ and first $T_*\le T\le d^{\eta_0}$, so that $8r\le128T+8\le\sqrt d$ for all $r$ in the definition of $\Gamma$. By \cref{lem:Disjunct}(d) and the definition of $G_d$, $t(8r,4d)\le4t(8r,d)\le4G_d(8r)^2L/\log(16r)$, so $\Gamma\le CG_d$ and \cref{prop:DisjunctBase} gives the bound. For $T<T_*$ the third term exceeds a constant multiple of the first, and for $T>d^{\eta_0}$ the second is at most $\eta_0^{-1}$ times the third, since $G_d\ge1$.

    If (i) holds, then $G_d\le C$ for all $d$, and the first part gives the bound for $T\le d$. Conversely, let $D\ge4$ and $2\le r\le\sqrt D$. If $(r+1)e\le\sqrt D$, then by \cref{lem:Disjunct}(a) and the assumption, $t(r,D)\le N_D((r+1)e)\lesssim r^2\log D/\log r$. Otherwise $D<e^2(r+1)^2$ and $t(r,D)\le D\lesssim r^2\le r^2\log D/\log r$.
\end{proof}

\section{The recursion over the phases}
\label{sec:Recursion}

In this section we prove upper bounds in all phases. \Cref{sec:FirstPhase} provides the base case $k=1$. For fixed $d$, rescaling one boundary strip leads from index $k$ to index $k-1$, and rescaling two boundary strips together leads to index $k-2$ (\cref{lem:Identities}(c) and (d)). \Cref{thm:Recursion} carries out this recursion in the range $\lambda_k(d,T)\ge16\log L$. Closer to the transition, \cref{thm:Several} rescales several sides near the boundary together, and \cref{prop:ProductMeasure} gives a bound beyond the transition.

\subsection{A recursion with an absolute constant}

By \cref{prop:FirstPhase}, the bound \eqref{eq:BaseHypothesis} below holds with $G=\infty$; this gives the first two terms in the minimum. By \cref{cor:FirstPhaseG}, it holds with $G=G_d$, which adds the term from the bound for disjunct matrices. The price $A_k$ records the correction factors that the recursion carries from the base case to phase $k$, and in \cref{thm:Recursion} it enters with exponent $1/B_k$.

For $d\ge2$, $G\in[1,\infty]$, $k\ge1$ and $T>1$ we define the \emph{price}
\begin{equation}\label{eq:Price}
    A_k(d,T)\coloneqq
    \begin{cases}
        L, & T<T_{k-1},\\
        \min\set{L,\ (L/v)^2,\ GL/v}, & T\ge T_{k-1},
    \end{cases}
    \qquad v\coloneqq\min\set{L,\ 1+\log(T/T_{k-1})},
\end{equation}
where the last term in the minimum is omitted if $G=\infty$. Note that $1\le A_k(d,T)\le L$.

\begin{theorem}
    \label{thm:Recursion}
    Let $d\ge2$ and $G\in[1,\infty]$, and suppose that for some $C_0\ge1$
    \begin{equation}\label{eq:BaseHypothesis}
        N_d(t)\le C_0\,t^2\min\set{L,\ (L/\log(2t))^2,\ GL/\log(2t)}\qquad\text{for all }2\le t\le d.
    \end{equation}
    There is $M$ depending only on $C_0$, and in particular not on $k$, such that for all integers $2\le k\le2\log_2L+4$ and all $T>1$ with $\lambda_k(d,T)\ge16\log L$,
    \begin{equation*}
        N_d(T)\le M\,P_k(d,T)\,A_k(d,T)^{1/B_k}.
    \end{equation*}
\end{theorem}

In both applications above, \eqref{eq:BaseHypothesis} holds for every $d\ge2$ with an absolute $C_0$, so $M$ is absolute.

\begin{proof}
    We prove the claim together with the case $k=1$, which reads $N_d(T)\le MP_1(d,T)A_1(d,T)$ for $1<T\le d$, by induction on $k$, with $d$ fixed throughout. For $k=1$ and $2\le T\le d$ we have $\log(2T)\le v\le2\log(2T)$, so \eqref{eq:BaseHypothesis} gives the claim for $M\ge4C_0$; for $1<T<2$, $N_d(T)=1$. We may assume that $d\ge d_0$ for a large absolute $d_0$: for $d<d_0$ we have $N_d(T)\le Cd_0^2\log d_0\cdot T$ by \eqref{eq:BukhChao} and \eqref{eq:EllSup}, while $P_k(d,T)\ge T$ because $\lambda_k(d,T)\le\log d$.

    Let $k\ge2$, write $B=B_k$, $B'=B_{k-1}$, $\lambda=\lambda_k(d,T)$, $A=A_k(d,T)$, and let $r=de^{-\lambda}$ and $U=T/r$ as in \cref{lem:Identities}(c); thus $P_k(d,T)=Tr$. Since $T>1$, we have $\lambda<k\log d/B\le\frac23\log d$, so $r>d^{1/3}$; since $k\le2\log_2L+4$, we have $\log T\le k\log d\le CL\log L$. Let
    \begin{equation*}
        a\coloneqq L^3/r,\qquad b\coloneqq L^6/r,
    \end{equation*}
    so that $2a\le d^{-1/4}$ and $b\le1/16$. Every box of volume larger than $1/T$ belongs to one of the following classes:
    \begin{enumerate}[label=\textup{(\Roman*)}]
        \item all sides meet $(2a,1-2a)$;
        \item some side $I_i$ lies in $[0,2a]$ or in $[1-2a,1]$, and all other sides meet $(2b,1-2b)$;
        \item some side $I_i$ lies in $[0,2a]$ or in $[1-2a,1]$, and some other side $I_j$ lies in $[0,2b]$ or in $[1-2b,1]$.
    \end{enumerate}

    \emph{Class \textup{(I)}.} By \cref{lem:CoreWitnesses} with radius $2a$ and $U=T$, this class costs at most $CT(1+a^{-1}\log T)\log(2d+2T)\le CT(r/L^3)(L\log L)^2\le CTr$ points.

    \emph{Class \textup{(III)}.} For every ordered pair $(i,j)$ of distinct coordinates and every choice of the two boundary strips, place an affine image of a hitting set for volume $1/W$, $W\coloneqq4Tab$, into the region where coordinate $i$ ranges over the strip of width $2a$ and coordinate $j$ over the strip of width $2b$. By \cref{lem:Basic}(d) this meets all boxes of class (III), and it costs at most $4d^2N_d(W)$ points. If $W\le1$, the class is empty. For $k=2$ we have $T/r^2=e^{-\lambda}$ and hence $W=4L^9e^{-\lambda}<1$. For $k\ge3$ let $U_2=Td/r^3$ as in \cref{lem:Identities}(d); then $W/U_2=4L^9e^{-\lambda}\le4L^{-7}$, and $\lambda_{k-2}(d,W)\ge\lambda_{k-2}(d,U_2)=4\lambda\ge16\log L$ (and $W\le U_2\le d$ if $k=3$). By the induction hypothesis with the trivial bound $A_{k-2}\le L$, \cref{lem:Identities}(b) and (d),
    \begin{equation*}
        4d^2N_d(W)\le4Md^2P_{k-2}(d,U_2)\Bigl(\frac{W}{U_2}\Bigr)^{1+1/B_{k-2}}L^{1/B_{k-2}}\le16ML^{-6}P_k(d,T)\le\frac M4P_k(d,T)
    \end{equation*}
    for $d\ge d_0$.

    \emph{Class \textup{(II)}.} Let $\delta\in(0,1/4]$ be an absolute constant chosen below, and let $x_0\coloneqq\delta/(rA^{1/B})\le a$. Consider a box of class (II) with $I_i\subseteq[0,2a]$; the other strip is symmetric. By \cref{lem:Bands}, either $I_i\subseteq[0,4x_0]$, or there is a band $[X,2X]$ with $x_0\le X<2a$ containing a part $J$ of $I_i$ of length at least $\vol{I_i}/4$, and $\vol{I_i}\le4X$, $TX>1/4$.

    \emph{Bands.} Fix $X$ and let $\calA_X$ be the set of pairs $(B,i)$ of class (II) with this band. We apply \cref{lem:Masks} with $g=4$, $\sigma=1$ and $h\equiv0$; note $X^{-5}\ge d$ since $X<2a\le d^{-1/4}$. The box $\prod_{j\ne i}I_j$ has volume larger than $1/(T\vol{I_i})\ge1/(4TX)$, so $K(B,i)X\le\log(4TX)$. Let $z$ be uniform in $[X,2X]$, $\xi$ uniform in $\cube$ and independent of $z$, and $y=\clamp b(\xi)$. All sides $I_j$, $j\ne i$, meet $(b,1-b)$. Let $J'$ be the inner rounding of $J$ to the grid $X\lceil64TX\rceil^{-1}\Z$, so that $\vol{J'}\ge\frac78\vol J$ as in the proof of \cref{prop:FirstPhase}, let $W'$ be the grid box of \cref{lem:CoreWitnesses}(a) for $\prod_{j\ne i}I_j$ in dimension $d-1$ with radius $b$ and $U$ replaced by $4TX$, extended by a full side at $i$, and let $W(B,i)\coloneqq\{z\in J'\}\cap\{\xi\in W'\}$. Condition (i) of \cref{lem:Masks} holds by \cref{lem:CoreWitnesses}(a), as in the proof of \cref{prop:FirstPhase}. At most $b^{-1}\log(4TX)$ of the preimages $\clamp b^{-1}(I_j)$ are not full, and $Xb^{-1}\log(4TX)\le2(a/b)\log(8Ta)\le C\log L/L^2\le1$; every disturbing side with full preimage gains a factor $1/\vol{I_j}\ge e^X$. Hence
    \begin{equation*}
        \Prob(W(B,i))\ge\frac78\cdot\frac{\vol{I_i}}{4X}\cdot\frac78\cdot\frac{e^{K(B,i)X-1}}{T\vol{I_i}}\ge\frac{c\,e^{R(B,i)}}{TX}.
    \end{equation*}
    For (iii), by \cref{lem:CoreWitnesses}(a) the logarithm of the number of pairs $(i,W(B,i))$ is at most
    \begin{equation*}
        \begin{split}
            &\log d+2\log(64TX+2)+C\bigl(1+b^{-1}\log(4TX)\bigr)\log(2d+8TX)\\
            &\qquad\le CL\log L+C\,\frac{r}{L^6}(L\log L)^2\le\frac{C}{X},
        \end{split}
    \end{equation*}
    since $1/X\ge r/(2L^3)\ge d^{1/3}/(2L^3)$. \Cref{lem:Masks} gives a set of $CT/X$ points for the band $[X,2X]$. Summing over $X=2^\nu x_0$ and both strips, the bands cost at most
    \begin{equation*}
        \frac{CT}{x_0}=\frac{C}{\delta}\,Tr\,A^{1/B}=\frac C\delta P_k(d,T)A^{1/B}.
    \end{equation*}

    \emph{The strip $[0,4x_0]$.} The boxes with $I_i\subseteq[0,4x_0]$, for any $i$ and either end, are met by affine images of a hitting set for volume $1/V$, $V\coloneqq4Tx_0$, placed in the strips of width $4x_0$ at each of the $d$ coordinates; this costs at most $2dN_d(V)$ points, and nothing if $V\le1$. Suppose $V>1$. Since $V=4\delta UA^{-1/B}\le U$, \cref{lem:Identities}(b) and (c) give $\lambda_{k-1}(d,V)\ge2\lambda\ge16\log L$ and, for $k=2$, $V\le U\le d$. Let $A'\coloneqq A_{k-1}(d,V)$. By the induction hypothesis and \cref{lem:Identities}(b),(c),
    \begin{equation}\label{eq:ContractionStep}
        2dN_d(V)\le2Md\,P_{k-1}(d,U)\Bigl(\frac VU\Bigr)^{1+1/B'}A'^{1/B'}=2M(4\delta)^{1+1/B'}P_k(d,T)\,A^{1/B}\Bigl(\frac{A'}{A}\Bigr)^{1/B'},
    \end{equation}
    where we used $-(1+1/B')/B+1/B'=1/B$, which follows from $B=2B'+1$. We claim that
    \begin{equation}\label{eq:PriceRatio}
        A'/A\le\Theta^2,\qquad\Theta\coloneqq4(1+\abs{\log\delta}).
    \end{equation}
    If $T<T_{k-1}$, then $A=L\ge A'$. Let $T\ge T_{k-1}$ and $Y\coloneqq T/T_{k-1}$, so that $v=\min\{L,1+\log Y\}$. A direct computation from \eqref{eq:DefTk} and \cref{lem:Identities}(c) gives $U/T_{k-2}=Y^{1-1/B}L^{1/B}$, hence
    \begin{equation*}
        Y'\coloneqq\frac{V}{T_{k-2}}=4\delta\,Y^{1-1/B}\Bigl(\frac LA\Bigr)^{1/B}.
    \end{equation*}
    If $Y'<1$, then $A'\le L$ and $Y^{1-1/B}<(4\delta)^{-1}$; since $1-1/B\ge2/3$, this gives $v\le1+\frac32\abs{\log(4\delta)}$, and $L/A\le\max\{1,v^2/L,v/G\}\le v^2\le\Theta^2$. If $Y'\ge1$, then $A'=\min\{L,(L/v')^2,GL/v'\}$ with $v'=\min\{L,1+\log Y'\}$, and $\log Y'\ge\frac23\log Y-\abs{\log(4\delta)}$ because $L/A\ge1$. If $\log Y\le3(1+\abs{\log(4\delta)})$, then $v\le4(1+\abs{\log(4\delta)})\le\Theta v'$ since $v'\ge1$; otherwise $1+\log Y'\ge\frac13(1+\log Y)$ and again $v'\ge v/3$. In both cases $v/v'\le\Theta$, and comparing the three terms of the minimum gives $A'\le\Theta^2A$. This proves \eqref{eq:PriceRatio}. By \eqref{eq:ContractionStep} and \eqref{eq:PriceRatio},
    \begin{equation*}
        2dN_d(V)\le8M\delta\,\Theta^2\,P_k(d,T)A^{1/B}\le\frac M4P_k(d,T)A^{1/B},
    \end{equation*}
    once $\delta$ is chosen as a small absolute constant with $32\delta\Theta^2\le1$.

    \emph{Conclusion.} Class (I) costs at most $CP_k(d,T)$, the bands at most $\frac C\delta P_k(d,T)A^{1/B}$, class (III) at most $\frac M4P_k(d,T)$, and the strip $[0,4x_0]$ at most $\frac M4P_k(d,T)A^{1/B}$. Adding these four contributions and using $A\ge1$,
    \begin{equation*}
        N_d(T)\le\Bigl(C+\frac C\delta+\frac M4+\frac M4\Bigr)P_k(d,T)A^{1/B}\le MP_k(d,T)A^{1/B}
    \end{equation*}
    for $M\ge4C(1+1/\delta)$. Since $\delta$ is absolute, $M$ depends only on $C_0$.
\end{proof}

\subsection{Several sides at the boundary}
\label{sec:Several}

Near the transition, boxes can have many sides close to the boundary, and the strips of \cref{thm:Recursion} are no longer thin enough. For $s>0$ let $J(s)\coloneqq1+\log^+(1/s)$.

\begin{theorem}
    \label{thm:Several}
    There is an absolute constant $M$ such that for all $d\ge2$, all integers $1\le k\le2\log_2L+4$ and all $T>1$ with
    \begin{equation*}
        s\coloneqq\frac{k\log d-\log T-\log L}{B_k}>0
    \end{equation*}
    we have $N_d(T)\le M\,dT\,e^{-s}\log(2+J(s))$.
\end{theorem}

Note that $dTe^{-s}=P_k(d,T)L^{1/B_k}$ and $s=\lambda_k(d,T)-\log L/B_k$.

\begin{proof}
    We argue by induction on $k$ and may assume $d\ge d_0$: for $d<d_0$ we have $N_d(T)\le\ell_dT\lesssim T$ by \eqref{eq:EllSup} and \eqref{eq:BukhChao}, while $s\le k\log d/B_k\le\log d$ gives $dTe^{-s}\ge T$. For $k=1$, the condition $s>0$ means $T<d/L$, and $dTe^{-s}=T^2L$. For $2\le T<d/L$, \cref{prop:FirstPhase} applies. For $1<T<2$, the centre of the cube meets every box of volume larger than $1/T>1/2$, so $N_d(T)=1$. Let $k\ge2$. If $s\ge16\log L$, then $\lambda_k(d,T)\ge16\log L$ and \cref{thm:Recursion} with $G=\infty$ and $A_k\le L$ gives the claim, with $M$ at least the constant of \cref{thm:Recursion}. So let $k\ge2$ and $0<s<16\log L$. In particular $T<d^k$. Step~1 uses rescaling to treat boxes with at least $t$ sides in boundary strips of width $a_t$ for some $1\le t\le k$. For the remaining boxes, Step~2 constructs a mixed product measure and Step~3 counts the witnesses with weights; Steps~4 and~5 complete the argument for bounded and for large $s$.

    \emph{Step 1: several hard sides.} Let $\eta\coloneqq1/200$, $a_*\coloneqq d^{-1/2}$ and
    \begin{equation*}
        a_t\coloneqq\min\Bigl\{a_*,\ \frac\eta d\,e^{B_ts/t}\Bigr\}\quad(1\le t\le k),\qquad a_{k+1}\coloneqq a_*.
    \end{equation*}
    A side is \emph{hard at $a$} if it lies in $[0,a]$ or in $[1-a,1]$. For $1\le t\le k$, the boxes with at least $t$ sides hard at $a_t$ are met by affine images of hitting sets for volume $1/V_t$, $V_t\coloneqq Ta_t^t$, placed in the corresponding strips, over all $t$-sets of coordinates and all choices of ends. This costs at most $\binom dt2^tN_d(V_t)$ points, and nothing if $V_t\le1$. For $t=k$ we have $V_k\le\eta^kTd^{-k}e^{B_ks}=\eta^k/L<1$. For $t<k$ and $V_t>1$, using $\log a_t\le\log(\eta/d)+B_ts/t$ and $B_k-B_t=2^tB_{k-t}$,
    \begin{equation*}
        s'\coloneqq\frac{(k-t)\log d-\log V_t-\log L}{B_{k-t}}\ge\frac{B_ks-B_ts}{B_{k-t}}=2^ts>0.
    \end{equation*}
    Since $s'\ge s$, we have $J(s')\le J(s)$. Applying the induction hypothesis to $N_d(V_t)$ and using $d^ta_t^t\le\eta^te^{B_ts}$, we obtain
    \begin{equation*}
        \binom dt2^tN_d(V_t)\le\frac{d^t2^t}{t!}\,M\,d\,Ta_t^te^{-2^ts}\log(2+J(s))\le\frac{(2\eta)^t}{t!}\,M\,dTe^{-s}\log(2+J(s)),
    \end{equation*}
    since $B_t-2^t=-1$. The sum over $1\le t<k$ is at most $\frac M4dTe^{-s}\log(2+J(s))$. All remaining boxes satisfy
    \begin{equation}\label{eq:H1}
        \#\{i:I_i\text{ hard at }a_t\}<t\quad(1\le t\le k),\qquad\#\{i:I_i\text{ hard at }a_*\}<2k,
    \end{equation}
    where the last bound holds because $2k$ sides of length at most $d^{-1/2}$ give volume at most $d^{-k}<1/T$.

    \emph{Step 2: a mixed product measure.} For $0<b<1/2$ let $\nu_b$ be the distribution of $\clamp b(\xi)$ for $\xi$ uniform in $[0,1]$. For $0<y_0\le a_*$ let
    \begin{equation*}
        \mu\coloneqq\Bigl(1-\sum_{t=1}^{k+1}p_t\Bigr)\nu_{y_0}+\sum_{t=1}^{k+1}p_t\,\nu_{\max\{y_0,a_t\}},\qquad p_t\coloneqq\frac1{100(t+1)^3}.
    \end{equation*}
    Let $B$ be a box with sides $I_1,\dots,I_d$ satisfying \eqref{eq:H1}, and let $E\subseteq[d]$ be such that $I_j\cap(y_0,1-y_0)\ne\varnothing$ for every $j\in E$. By \cref{lem:Clamp}, $\nu_b(I)\ge\vol I$ for every open interval $I$ meeting $(b,1-b)$, and $\nu_b(I)=1$ if $I\supseteq[b,1-b]$. A side $I$ fails to meet $(b_t,1-b_t)$, $b_t\coloneqq\max\{y_0,a_t\}$, only if it is hard at $a_t$, and then we use $\nu_{b_t}(I)\ge0$. Hence $\mu(I_j)\ge(1-\sum_{t\in H(I_j)}p_t)\vol{I_j}$ for $j\in E$, where $H(I)$ is the set of $t$ for which $I$ is hard at $a_t$. By \eqref{eq:H1}, $\sum_{j\in E}\sum_{t\in H(I_j)}p_t\le\sum_{t\le k}(t-1)p_t+2kp_{k+1}\le\frac1{40}$, so
    \begin{equation}\label{eq:MixLoss}
        \prod_{j\in E}\frac{\mu(I_j)}{\vol{I_j}}\ge e^{-1/10}\prod_{j\in E:\,1-\vol{I_j}\le a_*/2}\frac{\mu(I_j)}{\vol{I_j}},\qquad \mu(I_j)\ge\frac{\vol{I_j}}2\text{ for all }j\in E.
    \end{equation}
    Now let $I$ be a side with deficit $\Delta\le a_*/2$. Such a side is not hard at any $a_t$, so $\mu(I)\ge\vol I$. Let $t(\Delta)$ be the smallest $t\le k+1$ with $a_t\ge2\Delta$ (with $t(0)=1$). Both endpoints of $I$ are within distance $\Delta<b_{t(\Delta)}$ of the boundary, so $\nu_{b_{t(\Delta)}}(I)=1$ and
    \begin{equation}\label{eq:MixGain}
        \log\frac{\mu(I)}{\vol I}\ge\log\bigl(1+p_{t(\Delta)}\Delta\bigr)\ge\frac{c\,\Delta}{(t(\Delta)+1)^3}.
    \end{equation}
    Moreover, $\mu(I)=1$ if $I\supseteq[y_0,1-y_0]$, and $\Delta\ge y_0$ otherwise. We need two bounds on $t=t(\Delta)$ in terms of $z\coloneqq d\Delta$:
    \begin{equation}\label{eq:IndexBounds}
        (t+1)^3\le C\,J(s)^3\max\{1,\sqrt z\},\qquad (t+1)^3\le C\sqrt{z/e^s}\quad\text{if }s\ge1\text{ and }z\ge e^s.
    \end{equation}
    Both are trivial for $t=1$. If $t\ge2$, then $a_{t-1}<2\Delta\le a_*$, so $a_{t-1}$ is not capped and $B_{t-1}s/(t-1)<\log(2z/\eta)$. Since $B_{t-1}/(t-1)\ge c2^{t/2}$, this gives $t\le C(J(s)+\log(2+\log(2+z)))$, and the first bound follows from $(\log(2+\log(2+z)))^3\le C\max\{1,\sqrt z\}$. For the second, $B_{t-1}/(t-1)\ge1$ and $s\ge1$ give $\log(2z/\eta)-s>B_{t-1}/(t-1)-1$, so $z/e^s>\frac\eta2\exp(B_{t-1}/(t-1)-1)$, which exceeds $(t+1)^6$ for $t$ larger than an absolute constant; for smaller $t$ the bound follows from $z\ge e^s$.

    \emph{Step 3: a weighted count of witnesses.} Let $\Phi$ be the quantile function of $\mu$, so that $\Phi(\xi)$ has distribution $\mu$ for $\xi$ uniform in $[0,1]$, and the preimage $\Phi^{-1}(I)$ of an open interval $I$ is an interval of length $\mu(I)$ up to its endpoints. For $B$ and $E$ as above, call $j\in E$ \emph{exceptional} if $1-\vol{I_j}>a_*/2$; there are fewer than $2\sqrt d\log T$ exceptional coordinates. Round $\Phi^{-1}(I_j)$ inward to the grid of mesh $1/\lceil32(d+T)\rceil$ for exceptional $j$ and of mesh $1/m$, $m\coloneqq\lceil64d\rceil$, for the other $j$, keeping full intervals full. By \eqref{eq:MixLoss}, \eqref{eq:SumProduct} and \cref{lem:Rounding} (applied to both groups), the resulting grid box $W$ has volume at least $\frac12\prod_{j\in E}\mu(I_j)$. A non-full rounded side at a non-exceptional coordinate is described by two nonnegative integers, the distances of its endpoints from $0$ and $1$ in units of $1/m$; their sum $n$ satisfies $n\le m(1-\mu(I_j))+2\le65z_j+2$ with $z_j=d(1-\vol{I_j})$. We record each rounded grid box $W$ together with its set of exceptional coordinates, which is already accounted for in the count below; then the non-exceptional coordinates of $W$ are determined. For a weight function $w\colon\N_0\to[0,\infty)$ let $S(W)$ be the sum of $w(n)$ over the non-full rounded sides at non-exceptional coordinates. For every $R_0>0$ and $u\ge0$, summing $e^{-R_0S(W)}$ over all grid boxes gives
    \begin{equation}\label{eq:WeightedCount}
        \#\set{W:S(W)\le u}\le e^{R_0u}\Bigl[1+\sum_{n\ge0}(n+1)e^{-R_0w(n)}\Bigr]^d\exp\Bigl(\frac{d}{L^{40}}\Bigr),
    \end{equation}
    where the last factor accounts for the exceptional coordinates and their grid points, and in Step~5 also for the target coordinate and the two grid points of the rounded target interval: its logarithm is at most $C(1+\sqrt d\log T)\log(2d+2T)\le C\sqrt d(L\log L)^2\le d/L^{40}$.

    \emph{Step 4: bounded $s$.} Let $s_0$ be a large absolute constant and suppose $0<s\le s_0$. Let $y_0\coloneqq a_1/2$. By \eqref{eq:H1} with $t=1$, no side is hard at $a_1$, so every side meets $(y_0,1-y_0)$. We use Step 3 with $E=\{1,\dots,d\}$, $R_0\coloneqq d$ and $w(n)\coloneqq d^{-1}J(s)^{-3}\sqrt{(n-3)_+}$. If $w(n)>0$, then $z_j\ge(n-2)/65\ge2/65$ and $z_j\ge(n-3)/65$, and \eqref{eq:MixGain} and \eqref{eq:IndexBounds} give $\log(\mu(I_j)/\vol{I_j})\ge cz_j/(dJ(s)^3\max\{1,\sqrt{z_j}\})\ge c\,w(n)$. Hence every grid box satisfies $\vol W\ge c\,e^{cS(W)}/T$. The bracket in \eqref{eq:WeightedCount} is at most $C(1+J(s))^{12}$, by comparison with $\int_0^\infty(x+1)\exp(-\sqrt x/J(s)^3)\,dx$. Thus the number of grid boxes with $\nu\le S(W)<\nu+1$ is at most $\exp(Cd(\nu+1+\log(2+J(s))))$. Draw $n_0\coloneqq\lceil C_1dT\log(2+J(s))\rceil$ independent points $\xi$ uniformly distributed in $\cube$, and take the points $(\Phi(\xi_j))_{j\le d}$, which have distribution $\mu^{\otimes d}$. For a grid box $W$ we have $\Prob(\xi\in W)=\vol W$, and if $\xi\in W$, then $(\Phi(\xi_j))_{j\le d}$ lies in the original box, since $W\subseteq\prod_j\Phi^{-1}(I_j)$. A grid box with $\nu\le S(W)<\nu+1$ is missed with probability at most $\exp(-cC_1d\log(2+J(s))e^{c\nu})$, and $e^{c\nu}\log(2+J(s))\ge c(\nu+1+\log(2+J(s)))$. For $C_1$ large the union bound over all $\nu\ge0$ succeeds, and every box satisfying \eqref{eq:H1} is met. This costs $n_0\le C_1e^{s_0}dTe^{-s}\log(2+J(s))$ points.

    \emph{Step 5: large $s$.} Let now $s_0<s<16\log L$ and set
    \begin{equation*}
        a\coloneqq(1+s)^8e^s/d.
    \end{equation*}
    For $s_0$ and $d_0$ large we have $4a<a_2\le a_*$, $a_1=(\eta/d)e^s\le a$ and $a\le1/16$. Every remaining box either has all sides meeting $(2a,1-2a)$ (the core), or has a side $I_i$ in $[0,2a]$ or $[1-2a,1]$; we treat $[0,2a]$. In the latter case $I_i$ is hard at $a_2$, so by \eqref{eq:H1} with $t=2$ all other sides meet $(a_2,1-a_2)$, and by \eqref{eq:H1} with $t=1$ we have $\sup I_i>a_1$. By \cref{lem:Bands} with $x_0\coloneqq a_1/4$, there is a band $[X,2X]$ with $x_0\le X<2a$ as in that lemma.

    For the core we use Step 3 with $E=\{1,\dots,d\}$, $y_0\coloneqq a$ and $R_0\coloneqq de^{-s}$. For a band $[X,2X]$ we use Step 3 with $E=\{1,\dots,d\}\setminus\{i\}$, $y_0\coloneqq a_2/2$ and $R_0\coloneqq1/X$; the target side $I_i$ is excluded because the overwrite value $z$ meets it. In both cases let $z_0\coloneqq dy_0$, $\beta\coloneqq R_0/d$ and
    \begin{equation*}
        w(n)\coloneqq d^{-1}\sqrt{e^s\max\{z_0,(n-2)_+/65\}}.
    \end{equation*}
    In both cases $z_0\ge e^s$. If the rounded preimage is non-full at a non-exceptional coordinate $j$, then $I_j$ does not contain $[y_0,1-y_0]$, so $z_j\ge z_0$. Moreover $z_j\ge(n-2)_+/65$, and by \eqref{eq:MixGain} and \eqref{eq:IndexBounds}, $\log(\mu(I_j)/\vol{I_j})\ge c\sqrt{e^sz_j}/d\ge c\,w(n)$. Using $\sqrt{\max\{x,y\}}\ge(\sqrt x+\sqrt y)/2$ and the same integral comparison as before,
    \begin{equation}\label{eq:H5}
        \sum_{n\ge0}(n+1)e^{-R_0w(n)}\le C\exp\Bigl(-\tfrac12\beta\sqrt{e^sz_0}\Bigr)\bigl[1+(\beta e^{s/2})^{-4}\bigr]\le C\beta .
    \end{equation}
    For the last inequality: in the core, $\beta=e^{-s}$ and $\beta\sqrt{e^sz_0}=(1+s)^4$. In a band, $\beta\ge1/(2ad)=e^{-s}/(2(1+s)^8)$ and $\beta\sqrt{e^sz_0}\ge c\,e^{s/4}/(1+s)^8$, because $z_0=da_2/2\ge c\,e^{3s/2}$. In both cases the middle expression is at most $C\beta$ for $s\ge s_0$ when $\beta$ takes its smallest value, and it decreases in $\beta$. By \eqref{eq:WeightedCount} and \eqref{eq:H5}, and since $R_0\ge d/L^{20}$ in both cases, the number of grid boxes with $\nu\le S(W)<\nu+1$ is at most $\exp(CR_0(\nu+2))$.

    \emph{The core.} Every grid box satisfies $\vol W\ge c\,e^{cS(W)}/T$, so for $\lceil C_1dTe^{-s}\rceil$ independent points $\xi$ uniformly distributed in $\cube$, the points $(\Phi(\xi_j))_{j\le d}$ meet all boxes of the core for $C_1$ large, as in Step 4: we have $\Prob(\xi\in W)=\vol W$, and if $\xi\in W$, then $(\Phi(\xi_j))_{j\le d}$ lies in the original box. This costs $C\,dTe^{-s}$ points.

    \emph{A band.} Since $\vol{I_i}\le4X$, we have $\prod_{j\ne i}\vol{I_j}>1/(4TX)$, and every disturbing coordinate contributes at least $X$ to $-\sum_{j\ne i}\log\vol{I_j}$; hence $K(B,i)X<\log(4TX)$. We apply \cref{lem:Masks} with $g=4$ (note $X<2a\le d^{-1/4}$), $\sigma=1$, the random pair consisting of $z$ uniform in $[X,2X]$ and $y=(\Phi(\xi_j))_{j\le d}$ with independent uniform $\xi_j$, where $z$ is chosen independently of the $\xi_j$, and the event $W(B,i)\coloneqq\{z\in J'\}\cap\{(\xi_j)_{j\ne i}\in W\}$, where $J'$ is the inner rounding of $I_i\cap(X,2X)$ as before and $W$ is the grid box for $\prod_{j\ne i}I_j$. Condition (i) holds by construction. For (ii), consider the disturbing coordinates. A non-exceptional disturbing side with full rounded preimage gains at least $\log(1/\vol{I_j})\ge X$. A non-exceptional disturbing side with non-full rounded preimage gains at least $c\,w(n)\ge\frac c2w(n)+X$, because $w(n)\ge d^{-1}\sqrt{e^sz_0}\ge c\,e^{5s/4}/d$ and $X\le2(1+s)^8e^s/d$. Exceptional disturbing coordinates number fewer than $2\sqrt d\log T$, and $4a\sqrt d\log T\le1$. Together with \eqref{eq:MixLoss} we obtain
    \begin{equation*}
        \Prob(W(B,i))\ge c\,\frac{\vol{I_i}}{X}\cdot\frac{e^{cS(W)+K(B,i)X}}{T\vol{I_i}}\ge\frac{c\,e^{R(B,i)}\,2^{h(B,i)}}{TX},\qquad h(B,i)\coloneqq\Bigl\lfloor\frac{cS(W)}{\log2}\Bigr\rfloor.
    \end{equation*}
    For (iii), the pairs $(i,W(B,i))$ with a given value of $h$ have $S(W)\le C(h+1)$, so by the count above their number is at most $\exp(C(h+2)/X)\le\exp(C'2^h/X)$. Hence the band costs $CT/X$ points, and the sum over $X\ge x_0=a_1/4$ is at most $CT/a_1=(C/\eta)dTe^{-s}$.

    \emph{Conclusion.} In all cases the remaining boxes cost at most $C\,dTe^{-s}\log(2+J(s))$ points, with an absolute $C$, and Step 1 costs at most $\frac M4dTe^{-s}\log(2+J(s))$. Choosing $M\ge2C$ completes the induction.
\end{proof}

\subsection{A product measure beyond the transition}

\begin{proposition}
    \label{prop:ProductMeasure}
    For all $d\ge2$ and $T>1$,
    \begin{equation*}
        N_d(T)\le C\,dT\log\Bigl(2+\frac{\log(2T)}{\log(2d)}\Bigr).
    \end{equation*}
\end{proposition}

\begin{proof}
    For bounded $d$ the claim follows from \eqref{eq:BukhChao} and \eqref{eq:EllSup}. If $\log(2T)>d^{1/5}$, the bound $N_d(T)\le16e\,dT\log\log(8T)$ of Arman and Litvak \cite[Theorem~2.1]{ArmanLitvak24} suffices, since then $\log L\le\frac12\log\log(2T)$ for large $d$. So let $d$ be large and $\log(2T)\le d^{1/5}$. Let $a\coloneqq d^{-1/2}$, $p\coloneqq(4+4\log T/\log d)^{-1}$, and let the coordinates of the points be independent with distribution
    \begin{equation*}
        \nu\coloneqq(1-p)\Unif[0,1]+p\Unif[a,1-a].
    \end{equation*}
    Let $B$ be a box with side lengths $\ell_i$ and volume larger than $1/T$. Fewer than $4\log T/\log d$ sides have $\ell_i<d^{-1/4}$, and each of them has $\nu(I_i)\ge(1-p)\ell_i$; their total loss is at most a factor $e^{-2}$. Fewer than $4\log T$ sides have $d^{-1/4}\le\ell_i<3/4$, each with $\nu(I_i)\ge(1-2a/\ell_i)\ell_i\ge(1-2d^{-1/4})\ell_i$, and $d^{-1/4}\log T\le1$. Let $\ell_i\ge3/4$, with left and right end deficits $\delta_{\mathrm L},\delta_{\mathrm R}\le1/4$. The inner uniform distribution gives $I_i$ mass at least $(\ell_i-(a-\delta_{\mathrm L})_+-(a-\delta_{\mathrm R})_+)/(1-2a)\ge\ell_i$, because $\min\{\delta_{\mathrm L},a\}+\min\{\delta_{\mathrm R},a\}\ge2a(\delta_{\mathrm L}+\delta_{\mathrm R})$. If $1-\ell_i\le a$, then $I_i$ contains $(a,1-a)$, so the inner uniform distribution gives it mass one. Hence $\nu(I_i)\ge\ell_i(1+p(1-\ell_i)/\ell_i)$ in the latter case, and with $S\coloneqq\sum_{i:1-\ell_i\le a}(1-\ell_i)$,
    \begin{equation*}
        \prod_i\nu(I_i)\ge\frac cT\exp(c\,pS).
    \end{equation*}
    Round each side $I_i$ inward to the grid of mesh $1/M_i$, where $M_i\coloneqq\lceil100d\rceil$ if $1-\ell_i\le a$ (the coarse grid) and $M_i\coloneqq\lceil100(d+T)\rceil$ otherwise (the fine grid). Since the density of $\nu$ is at most two, each side loses at most $4/M_i$ of its $\nu$-mass. Since $\nu(I_i)\ge(1-p)\ell_i\ge3\ell_i/4$, the relative loss is at most $16/(3M_i\ell_i)$. With $\ell_i\ge1-a$ on the coarse grid and $\sum_i1/\ell_i<d+T$ on the fine grid, the relative losses sum to less than $1/4$. Hence the rounded box keeps at least three quarters of its product mass $\prod_i\nu(I_i)$. The number of sides with $1-\ell_i>a$ is at most $a^{-1}\log T$, and their choice and grid points contribute $\exp(C(1+\sqrt d\log T)\log(2d+2T))=\exp(O(d))$ to the number of rounded boxes. The other non-full sides are described by $2d$ nonnegative integers with sum at most $\lceil100d\rceil(\nu'+1)+2d$ if $\nu'\le S<\nu'+1$, which gives at most $\exp(Cd\log(3+\nu'))$ possibilities. A rounded box of this class is missed by $n_0$ independent points with probability at most $\exp(-c\,(n_0/T)e^{cp\nu'})$. With $n_0=\lceil C_1dT\log(2+1/p)\rceil$ and $\log(3+\nu')\le C\log(2+1/p)e^{cp\nu'}$ (consider $\nu'\le1/p$ and $\nu'>1/p$ separately), the union bound over all $\nu'\ge0$ succeeds for $C_1$ large. Finally, $\log(2+1/p)\le C\log(2+\log(2T)/\log(2d))$.
\end{proof}

\section{Proofs of the main results}
\label{sec:MainProofs}

We prove \cref{thm:PolynomialRefined} first because \cref{thm:Polynomial} follows from it, and we treat the uniform comparison before the transition because parts (c) and (d) of \cref{prop:Transition} use the uniform estimate \eqref{eq:UniformBounds}.

\subsection{The polynomial regime}

\begin{proof}[Proof of \cref{thm:PolynomialRefined}]
    The lower bound, in the larger range, is part of \cref{thm:LowerUniform}. For the upper bound, let $k\ge1$ and $\eta\in(0,1)$. There is $d_0(k,\eta)$ such that for $d\ge d_0(k,\eta)$ we have $k\le2\log_2L+4$, $2^{-k}\log(d/L)\ge16\log L$ and $d^{\eta/2}\ge L$. Let $d\ge d_0(k,\eta)$ and $d^{\alpha_{k-1}+\eta}\le T\le T_k$. If $k=1$, \cref{prop:FirstPhase} gives $N_d(T)\le CT^2(L/\log(2T))^2\le C\eta^{-2}T^2$, since $\log(2T)\ge\eta\log d\ge\eta L/2$. If $k\ge2$, then $\lambda_k(d,T)\ge\lambda_k(d,T_k)=2^{-k}\log(d/L)\ge16\log L$ by \cref{lem:Identities}, and $T\ge d^{\alpha_{k-1}+\eta}\ge T_{k-1}d^{\eta/2}$, so that $v\ge\min\{L,\frac\eta2\log d\}\ge\eta L/4$ and $A_k(d,T)\le(L/v)^2\le16\eta^{-2}$. \Cref{thm:Recursion} with $G=\infty$ gives $N_d(T)\le16M\eta^{-2}P_k(d,T)$. In particular, for $d\ge d_0(k,\eta)$ one can take $C_{k,\eta}=C\eta^{-2}$, as stated after \cref{thm:PolynomialRefined}. For $d<d_0(k,\eta)$ we use $N_d(T)\le\ell_dT$ from \eqref{eq:EllSup}, where $\ell_d$ is bounded in terms of $k$ and $\eta$ by \eqref{eq:BukhChao}, and $P_k(d,T)\ge T$, which holds because $\lambda_k(d,T)\le2^{1-k}\log d\le\log d$ for $T\ge d^{\alpha_{k-1}}$.
\end{proof}

The statement after \cref{thm:PolynomialRefined} about $T_1$ follows from \cref{thm:PolynomialRefined} with $k=1$ and \cref{lem:Identities}(e).

\begin{proof}[Proof of \cref{thm:Polynomial}]
    Let $\alpha\in(\alpha_{k-1},\alpha_k]$ and $\eta\coloneqq\min\{1/2,(\alpha-\alpha_{k-1})/2\}$. Then $T=d^\alpha$ satisfies $d^{\alpha_{k-1}+\eta}\le T\le d^{\alpha_k}\le T_k$, and \cref{thm:PolynomialRefined} gives $N(1/T,d)\asymp_\alpha P_k(d,T)$.
\end{proof}

\subsection{The uniform comparison}

For $d\ge2$ let
\begin{equation}\label{eq:DefK}
    K_d\coloneqq\max\Bigl\{1,\ \sup_{T\ge4}\frac{N(1/T,d)}{F(d,T)}\Bigr\}.
\end{equation}
For fixed $d$, $K_d$ is the least constant $K\ge1$ such that $N(1/T,d)\le KF(d,T)$ for all $T\ge4$. The following refinement of \cref{thm:Uniform} gives the quantitative form of \cref{cor:Equivalence}.

\begin{proposition}[Refined comparison]
    \label{prop:UniformRefined}
    For all $d\ge2$ and $T\ge4$, with $k$ and $v$ as in \eqref{eq:DefF} and $\beta\coloneqq\max\set{0,\alpha-\log_2L}$,
    \begin{equation}\label{eq:UniformBounds}
        c\,F(d,T)\le N(1/T,d)\le C\,F(d,T)\,\min\set{v,L/v}^{1/B_k}\min\set{L,\log(2+\beta)} .
    \end{equation}
    Moreover, for every $d\ge2$, with $G_d$ as in \eqref{eq:DefG},
    \begin{equation}\label{eq:KdEquivalence}
        K_d\asymp\max\set{G_d,\ \ell_d/d}.
    \end{equation}
\end{proposition}

The first factor in \eqref{eq:UniformBounds} satisfies $\min\{v,L/v\}^{1/B_k}\le L^{1/(2B_k)}$, as in \cref{fig:PhaseDiagram}, and for fixed $\eta>0$ it is bounded on $T/T_{k-1}\ge d^\eta$. For fixed $w\ge0$, the second factor is at most $\log(2+w)$ on $\alpha\le\log_2L+w$. Since $G_d\lesssim\log d$ and $\ell_d\lesssim d\log d$ by \cref{thm:Ell}, \eqref{eq:KdEquivalence} recovers $K_d\lesssim\log d$; the bound \eqref{eq:BukhChao} alone would only give $K_d\lesssim d\log d$. Uniform sharpness requires $G_d=O(1)$ and $\ell_d=O(d)$.

\begin{proof}[Proof of \cref{thm:Uniform} and \cref{prop:UniformRefined}]
    We first prove the refined bound \eqref{eq:UniformBounds}, then deduce \cref{thm:Uniform}, and finally prove \eqref{eq:KdEquivalence}.

    \emph{The refined bound.} The lower bound in \eqref{eq:UniformBounds} is \cref{cor:LowerF}. For the upper bound we may assume $d\ge d_0$: for bounded $d$ we have $N_d(T)\le\ell_dT\lesssim T$ by \eqref{eq:EllSup} and \eqref{eq:BukhChao}, and $F(d,T)\ge P_k(d,T)\ge T$ because $\lambda_k(d,T)\le\log d$ in the phase $k$ of $T$. Let $k$ be the phase of $T$; by \cref{lem:PhaseParameters}, $k\le\alpha+2$ and $s\coloneqq\lambda_k(d,T)-\log L/B_k\ge L/2^{k+1}$. We distinguish four cases.

    \emph{Case 1: $k=1$.} Since $T\le T_1\le d$, we have $\log(2T)\le v\le2\log(2T)$, and \cref{prop:FirstPhase} gives $N_d(T)\le CT^2\min\{L,(L/v)^2\}=CF(d,T)\min\{v,L/v\}$.

    \emph{Case 2: $2\le k\le2\log_2L+4$ and $\lambda_k(d,T)\ge16\log L$.} Since $T>T_{k-1}$, \cref{thm:Recursion} with $G=\infty$ gives $N_d(T)\le MP_k(d,T)\min\{L,(L/v)^2\}^{1/B_k}=MF(d,T)\min\{v,L/v\}^{1/B_k}$.

    \emph{Case 3: $2\le k\le2\log_2L+4$ and $\lambda_k(d,T)<16\log L$.} Then $s>0$, and \cref{thm:Several} gives $N_d(T)\le MP_k(d,T)L^{1/B_k}\log(2+J(s))$. From $L/2^{k+1}\le s<16\log L$ we get $B_k\ge2^{k-1}\ge L/(64\log L)$, so $L^{1/B_k}\le C$. Moreover $J(s)\le1+\log^+(2^{k+1}/L)\le1+(k+1-\log_2L)_+\le4+\beta$, and $\beta\le\alpha\le k+1\le C\log L$. Hence $N_d(T)\le CF(d,T)\log(2+\beta)$ and $\log(2+\beta)\le L$.

    \emph{Case 4: $k>2\log_2L+4$.} Then $\alpha\ge \alpha_{k-1}\ge k-2$, so $\beta\ge\alpha/2\ge1$, and $\lambda_k(d,T)\le2^{1-k}\log d\le1$, so $F(d,T)\ge P_k(d,T)\ge dT/e$. By \cref{prop:ProductMeasure}, $N_d(T)\le CdT\log(2+2\alpha)\le CdT\log(2+\beta)$, and by \cref{thm:Ell}, $N_d(T)\le\ell_dT\le CdTL$.

    In all cases \eqref{eq:UniformBounds} holds, since $\min\{v,L/v\}\ge1$ and $\min\{L,\log(2+\beta)\}\ge\log2$.

    \emph{\Cref{thm:Uniform}.} The lower bound is that of \eqref{eq:UniformBounds}. For the upper bound $N_d(T)\le C\log(2d)F(d,T)$, note that if $\beta>0$, then $k\ge\alpha-1\ge\log_2L-1$, hence $B_k\ge L/4$ and $\min\{v,L/v\}^{1/B_k}\le L^{2/L}\le C$; and if $\beta=0$, then the right-hand side of \eqref{eq:UniformBounds} is at most $C\sqrt L\,F(d,T)$.

    \emph{The comparison \eqref{eq:KdEquivalence}.} For fixed $d$ and $T\to\infty$, the phase $k$ tends to infinity, $\lambda_k(d,T)\le2^{1-k}\log d\to0$ and $(L/v)^{1/B_k}\to1$, so $F(d,T)/T\to d$. Since $N_d(T)/T\to\ell_d$, we get $\ell_d\le K_dd$. Fix $2\le r\le\sqrt d$. If $(r+1)e\le\sqrt d$, set $T_r\coloneqq(r+1)e\in[4,\sqrt d]$; then $T_r$ lies in the first phase and $F(d,T_r)\le CT_r^2L/\log(2T_r)$, so \cref{lem:Disjunct}(a) gives $t(r,d)\le N_d(T_r)\le CK_dr^2L/\log(2r)$. If $(r+1)e>\sqrt d$, then $t(r,d)\le d\le Cr^2$. Hence $G_d\le CK_d$.

    Conversely, for $d<d_0$ we have $F(d,T)\ge T$ and $N_d(T)\le\ell_dT$ by \eqref{eq:EllSup}, so $K_d\le\max\{1,\ell_d\}\le d_0\max\{G_d,\ell_d/d\}$. Let now $d\ge d_0$ and $T\ge4$. If $\alpha>\log_2L$, then $k\ge\alpha-1>\log_2L-1$ by \cref{lem:PhaseParameters}, so $2^{k-1}>L/4$ and $\lambda_k(d,T)\le2^{1-k}\log d\le4\log d/L\le4$, so $F(d,T)\ge e^{-4}dT$, and \eqref{eq:EllSup} gives $N_d(T)\le\ell_dT\le e^4(\ell_d/d)F(d,T)$. Let $\alpha\le\log_2L$, so $k\le2\log_2L+4$. If $k=1$, \cref{cor:FirstPhaseG} gives $N_d(T)\le CG_dT^2L/\log(2T)\le CG_dF(d,T)$. If $k\ge2$ and $\lambda_k(d,T)\ge16\log L$, then \cref{thm:Recursion} with $G=G_d$, whose hypothesis holds by \cref{cor:FirstPhaseG}, gives $N_d(T)\le MP_k(d,T)(G_dL/v)^{1/B_k}\le MG_dF(d,T)$. If $k\ge2$ and $\lambda_k(d,T)<16\log L$, then Case~3 with $\beta=0$ gives $N_d(T)\le CF(d,T)$. Hence $K_d\le C\max\{G_d,\ell_d/d\}$.
\end{proof}

The proof shows slightly more: for all $d\ge2$,
\begin{equation}\label{eq:GdBound}
    N_d(T)\le C\,G_d\,F(d,T)\qquad(4\le T\le d^{\log_2L}).
\end{equation}
Thus condition (i) of \cref{cor:Equivalence} alone gives $N_d(T)\asymp F(d,T)$ throughout the range of \eqref{eq:GdBound}.

\begin{proof}[Proof of \cref{cor:Equivalence}]
    By \cref{thm:Uniform}, the uniform estimate $N(1/T,d)\asymp F(d,T)$ for all $d\ge2$ and $T\ge4$ means $\sup_dK_d<\infty$, which by \eqref{eq:KdEquivalence} is equivalent to $\sup_dG_d<\infty$ and $\sup_d\ell_d/d<\infty$. The first condition is equivalent to (i), because $\log(2r)/\log(2D)\asymp\log r/\log D$ for $r\ge2$ and $D\ge4$. The last statement is part of \cref{cor:FirstPhaseG}.
\end{proof}

\subsection{The quasipolynomial transition}

\Cref{thm:Transition} follows from the following quantitative bounds. Parts (a)--(c) give the transition window and the criterion for $N_d(T)=o(dT)$, and part (d) gives the correct order with absolute constants for a number of phases that grows with $d$.

\begin{proposition}[Quantitative transition bounds]
    \label{prop:Transition}
    Let $d\ge2$, $T\ge4$ and $\alpha=\log T/\log d$.
    \begin{enumerate}[label=\textup{(\alph*)}]
        \item $N(1/T,d)\ge c\,dT\exp(-4\log d/2^\alpha)$.
        \item If $\alpha\le\log_2L$, then $N(1/T,d)\le C\,dT\exp\bigl(-L/(8\cdot2^\alpha)\bigr)$.
        \item If $\alpha\ge\log_2L$, then $N(1/T,d)\le C\,dT\log(2+\alpha-\log_2L)$.
        \item Let $k\ge1$ with $T_{k-1}<T\le T_k$. If $2^k\ge\log L$ and $\alpha\le\log_2L+1$, then $N(1/T,d)\asymp P_k(d,T)$ with absolute constants.
    \end{enumerate}
\end{proposition}

\begin{proof}[Proof of \cref{prop:Transition}]
    (a) is part of \cref{thm:LowerUniform}.

    (b) We may assume $d\ge d_0$: for $d<d_0$ we have $N_d(T)\le\ell_dT\lesssim T$ by \eqref{eq:EllSup} and \eqref{eq:BukhChao}, and the right-hand side covers this case since $dT\exp(-L/(8\cdot2^\alpha))\ge dT(2d)^{-1/8}\ge T$. Let $k$ be the phase of $T$. By \cref{lem:PhaseParameters}, $k\le\alpha+2\le\log_2L+2$ and $s\coloneqq\lambda_k(d,T)-\log L/B_k\ge L/(8\cdot2^\alpha)\ge\frac18$. \Cref{thm:Several} gives $N_d(T)\le MdTe^{-s}\log(2+J(s))$ with $J(s)\le1+\log8$.

    (c) Let $\alpha\ge\log_2L$. As in the proof of \cref{thm:Uniform}, $B_k\ge L/4$, so $F(d,T)\le P_k(d,T)L^{4/L}\le CdT$ and $\min\{v,L/v\}^{1/B_k}\le C$; now apply \eqref{eq:UniformBounds}.

    (d) We have $B_k\ge2^{k-1}\ge\frac12\log L$, so $L^{1/B_k}\le e^2$, and $\beta\le1$. Hence the right-hand side of \eqref{eq:UniformBounds} is at most $CP_k(d,T)$, and $F(d,T)\ge P_k(d,T)$.
\end{proof}

\begin{proof}[Proof of \cref{thm:Transition}]
    We use the parts of \cref{prop:Transition}. Let $w>0$ and $\abs{\alpha-\log_2L}\le w$. Then $4\log d/2^\alpha\le4\cdot2^w$, and (a), (b), (c) give $N_d(T)\asymp_wdT$. If $\alpha-\log_2L\to-\infty$, then (b) gives $N_d(T)/(dT)\le C\exp(-2^{\log_2L-\alpha}/8)\to0$. If $\alpha-\log_2L\ge-w$ along a subsequence for some $w>0$, then (a) gives $N_d(T)/(dT)\ge c\,e^{-4\cdot2^w}$ along it. Hence, if $\alpha-\log_2L$ does not tend to $-\infty$, then $N_d(T)/(dT)$ stays bounded away from zero along a subsequence.
\end{proof}

\begin{remark}
    \label{rem:Asymptotics}
    Let $d\to\infty$ and $T=T(d)$ with $\alpha\to\infty$ and $2^\alpha\log L=o(L)$, and let $k$ be the phase of $T$. For large $d$, \cref{lem:PhaseParameters} gives $2\le k\le\alpha+2\le\log_2L+2$. By \cref{lem:PhaseParameters}, $\lambda_k(d,T)\ge L/(8\cdot2^\alpha)$, so $\lambda_k(d,T)/\log L\to\infty$. Hence \cref{thm:Recursion} applies with $G=\infty$ and $A_k(d,T)\le L$, and together with \cref{thm:LowerUniform},
    \begin{equation*}
        \log\frac{dT}{N_d(T)}=\lambda_k(d,T)+O\Bigl(1+\frac{\log L}{B_k}\Bigr)=(1+o(1))\,\frac{(k-\alpha)\log d}{2^k-1}.
    \end{equation*}
    If $k'$ denotes the index with $\alpha_{k'-1}<\alpha\le \alpha_{k'}$, then $k'\in\{k,k+1\}$, and $\lambda_{k'}(d,T)=(1+o(1))\lambda_k(d,T)$, since $\lambda_k$ and $\lambda_{k+1}$ agree at $d^{\alpha_k}$ and $\log(T_k/d^{\alpha_k})\le\log L$.
\end{remark}

\subsection{Large volumes}

The following estimate complements \cref{thm:Uniform} for $\eps>1/4$. Both results apply at $\eps=1/4$.

\begin{proposition}
    \label{prop:LargeVolume}
    For all $d\ge2$ and $1/4\le\eps<1$, with $\delta\coloneqq\eps-1/4$ and $0^{-1/2}\coloneqq\infty$,
    \begin{equation*}
        N(\eps,d)\asymp1+\min\set{\log(2d),\ \delta^{-1/2}},
    \end{equation*}
    and $N(\eps,d)=1$ for $\eps\ge1/2$.
\end{proposition}

MacKay \cite[Theorem~1.1]{MacKay22} proved $N(\eps,d)\le\pi\delta^{-1/2}$ for $1/4<\eps<1/2$ and determined $N(\eps,d)$ exactly when $d$ exceeds a threshold that grows faster than exponentially in $\delta^{-1/2}$ \cite[Theorem~5.8]{MacKay22}. For $\eps=1/4$, the bound $N(1/4,d)\ge\log_2(d+1)$ is stated in \cite[\S1.2]{Sosnovec18}. \Cref{prop:LargeVolume} gives the order of magnitude for all $d$ and $\delta$.

\begin{proof}[Proof of \cref{prop:LargeVolume}]
    \emph{Upper bound.} If $\eps\ge1/2$, every side of a box of volume larger than $\eps$ has length larger than $1/2$ and contains $1/2$, so the centre of the cube is a hitting set. For $1/4\le\eps<1/2$ we have $N(\eps,d)\le N(1/8,d)\le C\log(2d)$ by the upper bound in \eqref{eq:FixedEps} (for bounded $d$ by any finite bound), and $N(\eps,d)\le\pi\delta^{-1/2}$ for $\eps>1/4$ by \cite[Theorem~1.1]{MacKay22}.

    \emph{Lower bound.} Let $n$ points be given, written as the rows of an $n\times d$ matrix $(x^\nu_i)$. Suppose first $\delta=0$ and $d>2^n$. Two columns $i\ne j$ have the same pattern $(\one_{\{x^\nu_i<1/2\}})_\nu$, as in the proof of \cite[Lemma~2]{AHR17}. There is $\theta>0$ such that all entries of column $j$ below $1/2$ are below $1/2-\theta$. The box with sides $(0,1/2)$ at $i$, $(1/2-\theta,1)$ at $j$ and full sides elsewhere is empty and has volume larger than $1/4$. Hence $N(1/4,d)\ge\log_2d$.

    Now let $0<\delta\le1/1024$ and $m\coloneqq\lfloor1/(4\sqrt\delta)\rfloor$. Place $m$ consecutive half-open intervals $[t,t+8\delta)$ in $[\frac12-\sqrt\delta,\frac12+\sqrt\delta]$; this is possible since $8\delta m\le2\sqrt\delta$. For each of them, writing $t=\frac12+y$ with $\abs y\le\sqrt\delta$,
    \begin{equation*}
        (t+8\delta)(1-t)=\tfrac14-y^2+8\delta(\tfrac12-y)\ge\tfrac14+3\delta-8\delta^{3/2}>\tfrac14+\delta .
    \end{equation*}
    Suppose $n\le m/2$ and $d/2>2^n$. Each column has entries in at most $n$ of the $m$ intervals, so by averaging some interval $[t,t+8\delta)$ contains no entry of at least $d/2$ columns. Two of these columns, $i\ne j$, satisfy $\{\nu:x^\nu_i<t\}=\{\nu:x^\nu_j<t\}$. The box with sides $(0,t+8\delta)$ at $i$, $(t,1)$ at $j$ and full sides elsewhere is empty: a point with $x^\nu_i<t+8\delta$ has $x^\nu_i<t$, hence $x^\nu_j<t$. Its volume exceeds $\eps$. Therefore $N(\eps,d)\ge\min\{m/2,\log_2(d/2)\}\ge c\min\{\log(2d),\delta^{-1/2}\}$ for $d\ge4$. The cases $\delta>1/1024$ and $d<4$ are covered by $N(\eps,d)\ge1$.
\end{proof}

\section{The asymptotic dispersion constant}
\label{sec:AsymptoticConstant}

In this section we prove \cref{thm:Ell}. Throughout, boxes in $\R^r$ are bounded and axis-parallel. We construct, in $\R^r$, a periodic set of small density that meets every open box of volume one, and then return to the cube. The density is what matters: if the union of $n$ cosets of a lattice $\Lambda$ meets every open box of volume one in $\R^r$, then \cref{lem:PeriodicToCube} gives $\ell_r\le n/\det\Lambda$. Here $r$ is the degree of a number field, chosen in \cref{sec:Fields} slightly above $d$.

\begin{lemma}
    \label{lem:PeriodicToCube}
    Let $\Lambda\subset\R^r$ be a lattice and let $P$ be a union of $n$ cosets of $\Lambda$ that meets every open box of volume one in $\R^r$. Then $N(\eps,r)\le n/(\eps\det\Lambda)$ for every $\eps\in(0,1)$.
\end{lemma}

\begin{proof}
    Let $T=1/\eps$ and $Q=[0,T^{1/r})^r$. If $x$ is uniformly distributed in a fundamental domain of $\Lambda$, the expected number of points of $P+x$ in $Q$ is $nT/\det\Lambda$, so some translate has at most this many points in $Q$. Let $B$ be a box in $\cube$ (with $r$ in place of $d$) with $\vol B>1/T$. Then $T^{1/r}B\subseteq Q$ has volume larger than one, so it contains an open box of volume one and hence a point of $P+x$. Scaling back, $T^{-1/r}((P+x)\cap Q)$ meets $B$.
\end{proof}

\subsection{Ideal lattices}

Let $K$ be a totally real number field of degree $r\ge2$ with real embeddings $\sigma_1,\dots,\sigma_r$, ring of integers $\OK$, absolute discriminant $D_K=\abs{\operatorname{disc}K}$ and root discriminant $R\coloneqq\rd K\coloneqq D_K^{1/r}$. Write $\sigma(x)\coloneqq(\sigma_1(x),\dots,\sigma_r(x))$ and $\Lambda\coloneqq\sigma(\OK)$, so that $\Delta\coloneqq\det\Lambda=\sqrt{D_K}=R^{r/2}$. For $0\ne x\in\OK$ the norm $\Nm(x)=\prod_i\sigma_i(x)$ is a nonzero integer, so $\prod_i\abs{\sigma_i(x)}\ge1$. A lattice is called admissible if $\inf_{0\ne\lambda\in\Lambda}\prod_i\abs{\lambda_i}>0$. For the lattice above, this infimum is at least one. In fixed dimension, dilates of admissible lattices have dispersion of the optimal order $1/n$ in the unit cube; this was shown by Ullrich \cite{Ullrich19} for admissible lattices and by Temlyakov \cite[Theorem~4.1]{Temlyakov19} for Frolov point sets. For standard facts from algebraic number theory we refer to \cite{Neukirch99}.

For a lattice $\Gamma\subset\R^r$ let $\Gamma^*\coloneqq\{y:\inp xy\in\Z\text{ for all }x\in\Gamma\}$ be its dual lattice and
\begin{equation*}
    \nu(\Gamma^*)\coloneqq\inf_{0\ne y\in\Gamma^*}\prod_{i=1}^r\abs{y_i}
\end{equation*}
its product minimum. The following counting lemma is the reason why a small denominator suffices.

\begin{lemma}
    \label{lem:Counting}
    Let $\Gamma\subset\R^r$ be a lattice with $\nu(\Gamma^*)>0$. For every box $B\subset\R^r$ (open or closed) of volume $V>0$, every $x\in\R^r$ and every $0<\tau\le1$,
    \begin{equation*}
        \bigl|\det\Gamma\cdot\#((x+\Gamma)\cap B)-V\bigr|\le C\tau V+\frac{[C\log(2r/\tau)]^r}{\nu(\Gamma^*)}.
    \end{equation*}
\end{lemma}

\begin{proof}
    Let $h\coloneqq\tau/(8r)$. Let $f_-$ and $f_+$ be the convolutions of the indicators of the centred intervals of lengths $1-2h$ and $1+2h$ with the uniform probability measure on $[-h,h]$. These continuous functions satisfy $f_-\le\one_{(-1/2,1/2)}\le\one_{[-1/2,1/2]}\le f_+$, $\int f_\pm=1\pm2h$, and, with the Fourier transform $\widehat f(\zeta)=\int f(x)e^{-2\pi ix\zeta}\,dx$,
    \begin{equation*}
        \abs{\widehat f_\pm(\zeta)}\le C\min\set{1,\ \abs\zeta^{-1},\ h^{-1}\abs\zeta^{-2}}.
    \end{equation*}
    Let $F_\pm(y)\coloneqq\prod_if_\pm((y_i-c_i)/l_i)$, where $c$ is the centre of $B$ and $l_i$ are its side lengths. Then $F_-\le\one_B\le F_+$ for open and for closed $B$, and by the Poisson summation formula
    \begin{equation*}
        \det\Gamma\sum_{y\in x+\Gamma}F_\pm(y)=\sum_{\xi\in\Gamma^*}\widehat{F_\pm}(\xi)e^{2\pi i\inp\xi x},\qquad\widehat{F_\pm}(\xi)=V\,e^{-2\pi i\inp\xi c}\prod_i\widehat f_\pm(l_i\xi_i),
    \end{equation*}
    which holds pointwise since the right-hand side converges absolutely, as we now show. The term $\xi=0$ equals $V(1\pm2h)^r=V(1+O(\tau))$. The vectors $(l_i\xi_i)_i$, $\xi\in\Gamma^*$, form a lattice $\Gamma'$ with product minimum $\mu=V\nu(\Gamma^*)$. A box of volume $v$ contains at most $1+v/\mu$ points of $\Gamma'$: otherwise two of them would lie in one of $\lfloor v/\mu\rfloor+1$ half-open slices of volume less than $\mu$, and their nonzero difference would have product of coordinates less than $\mu$ in absolute value. Decompose $\R$ into $I_0=[-1,1]$ and the intervals $\pm(2^{j-1},2^j]$, $j\ge1$, and let $s(I_0)=1$ and $s(I)=2^j$ for the latter. If a product $\prod_iI_i$ of such intervals contains a nonzero point of $\Gamma'$, then $\prod_is(I_i)\ge\mu$, and the number of such points is at most $1+2^r\prod_is(I_i)/\mu\le2^{r+1}\prod_is(I_i)/\mu$. Moreover $\sum_Is(I)\sup_{\zeta\in I}\abs{\widehat f_\pm(\zeta)}\le C(1+\log(1/h))$: each of the $O(\log(1/h))$ dyadic levels up to $1/h$ contributes $O(1)$, and the higher levels form a geometric series. Hence the sum of the absolute values of the terms with $\xi\ne0$ is at most $V\cdot2^{r+1}\mu^{-1}(C\log(1/h))^r\le[C\log(2r/\tau)]^r/\nu(\Gamma^*)$. Comparing $\#((x+\Gamma)\cap B)$ with the sums of $F_\pm$ proves the claim.
\end{proof}

\begin{lemma}
    \label{lem:Codifferent}
    For every $q\in\N$, the lattice $\Gamma=q^{-1}\Lambda$ satisfies $\det\Gamma=\Delta/q^r$ and $\nu(\Gamma^*)\ge(q/R)^r$.
\end{lemma}

\begin{proof}
    Since $\inp{\sigma(x)}{\sigma(y)}=\operatorname{Tr}_{K/\Q}(xy)$, the dual lattice of $\Lambda$ is $\sigma(\mathfrak D^{-1})$, where $\mathfrak D^{-1}=\{y\in K:\operatorname{Tr}(y\OK)\subseteq\Z\}$ is the codifferent and $\mathfrak D$ the different, whose norm is $D_K$. For $0\ne y\in\mathfrak D^{-1}$ the ideal $y\mathfrak D$ is integral, so $\abs{\Nm(y)}D_K\ge1$, that is, $\prod_i\abs{\sigma_i(y)}\ge R^{-r}$. Since $\Gamma^*=q\Lambda^*$, the claim follows.
\end{proof}

\subsection{Reduction of all boxes to finitely many tests}

Fix $q\in\N$ and let $G\coloneqq(q^{-1}\Lambda)/\Lambda$, a group of order $q^r$. Every $g\in G$ is a coset of $\Lambda$ in $\R^r$; we say that $g$ \emph{meets} a set $B\subseteq\R^r$ if this coset does. In the next lemma, the relative size $\abs E/q^r$ of a test set $E$ is the probability that a uniformly random coset $g\in G$ belongs to $E$, while the number of test sets enters the union bound logarithmically; in the count, the position and the side lengths of the test boxes each contribute $r\log r$ to the leading term.

\begin{lemma}
    \label{lem:Tests}
    Let $0<\tau\le1$. There is a family $\calE$ of subsets of $G$ with
    \begin{equation}\label{eq:NumberTests}
        \log\abs\calE\le2r\log r+C\,r\bigl(\log(2R)+\log(2/\tau)+\log q\bigr)
    \end{equation}
    such that every $E\in\calE$ satisfies
    \begin{equation}\label{eq:TestMass}
        \frac{\abs E}{q^r}\ge\frac1\Delta\Bigl(1-C\tau-\Bigl[\frac{CR\log(2r/\tau)}{q}\Bigr]^r\Bigr),
    \end{equation}
    and for every open box $B\subset\R^r$ of volume one there is $E\in\calE$ all of whose elements meet $B$.
\end{lemma}

\begin{proof}
    Let $A\coloneqq2\sqrt R$ and $v\coloneqq\tau/(16Ar)$. Fix a maximal $v$-separated set $\Xi$ in $\R^r/\Lambda$ with respect to the quotient of the maximum norm. The cubes of radius $v/2$ around its points are disjoint in $\R^r/\Lambda$ and embed into it, because every nonzero $\lambda\in\Lambda$ satisfies $\prod_i\abs{\lambda_i}\ge1$; hence $\abs\Xi\le\Delta v^{-r}$.

    Let $B$ be an open box of volume one with side lengths $l_i$. The symmetric box $\prod_i[-Al_i,Al_i]$ has volume $(2A)^r>2^r\Delta$, so by Minkowski's theorem there is $0\ne a\in\OK$ with $\abs{\sigma_i(a)}\le Al_i$ for all $i$. Let $h\coloneqq\abs{\Nm(a)}\in[1,A^r]$ and $I\coloneqq a^{-1}\OK\supseteq\OK$. The linear map $\psi(y)\coloneqq(y_i/\sigma_i(a))_i$ satisfies $\psi(\sigma(x))=\sigma(x/a)$, so $\psi(\Lambda)=\sigma(I)\supseteq\Lambda$, and it maps $B$ onto a box $\psi(B)$ with side lengths $b_i=l_i/\abs{\sigma_i(a)}\ge A^{-1}$ and $\prod_ib_i=1/h$. A coset $g=p+\Lambda$, $p\in q^{-1}\Lambda$, meets $B$ if and only if $\psi(p)+\sigma(I)$ meets $\psi(B)$, and $\phi\colon G\to(q^{-1}\sigma(I))/\sigma(I)$, $p+\Lambda\mapsto\psi(p)+\sigma(I)$, is a group isomorphism. Choose $\xi\in\Xi$ within distance $v$ of the centre of $\psi(B)$ modulo $\Lambda$, and let $W$ be the open box centred at a representative of $\xi$ with side lengths $b_i'\coloneqq v(\lfloor b_i/v\rfloor-2)>0$. Then $W+\lambda\subseteq\psi(B)$ for some $\lambda\in\Lambda$, and $h\vol W\ge h\prod_i(b_i-3v)\ge(1-3vA)^r\ge1-\tau$. Let $E\coloneqq\{g\in G:\phi(g)\text{ meets }W\}$. Every $g\in E$ meets $B$, since $\lambda\in\sigma(I)$. Let $\calE$ be the family of all sets $E$ obtained in this way from boxes of volume one.

    The set $E$ is determined by the ideal $a\OK$, the isomorphism $\phi$, the point $\xi$ and the vector $b'$. We first count the ideals and isomorphisms. The ideal has norm at most $A^r$, and the number of integral ideals of norm at most $A^r$ is at most $A^{2r}$ times the sum of $\Nm(\mathfrak a)^{-2}$ over all nonzero integral ideals $\mathfrak a$, which is at most $A^{2r}\zeta(2)^r$ by the Euler product and since at most $r$ prime ideals lie above each rational prime. Two generators of the same principal ideal differ by a unit $u$, and the corresponding isomorphisms differ by multiplication by $u^{-1}$ on $(q^{-1}I)/I$, which depends only on $u$ modulo $q\OK$; so there are at most $q^r$ choices of $\phi$ for a given ideal. Together, the ideal and the isomorphism contribute at most $Cr(\log(2R)+\log q)$ to $\log\abs\calE$. Next we count the centres and side lengths. There are at most $\Delta v^{-r}$ choices of $\xi$. Finally, the vector $(\lceil b_i\rceil)_i$ has product at most $(1+A)^r$, so there are at most $(1+A)^{2r}\zeta(2)^r$ such vectors, and for each of them at most $(1+1/v)^r(1+A)^r$ vectors $b'$. Since $\log(1/v)\le\log r+C(\log(2R)+\log(2/\tau))$ and $\log\Delta=\frac r2\log R$, the choice of $\xi$ and the choice of $b'$ each contribute at most $r\log r+Cr(\log(2R)+\log(2/\tau))$ to $\log\abs\calE$. Adding the three contributions gives \eqref{eq:NumberTests}.

    For \eqref{eq:TestMass}, let $E\in\calE$ arise from the box $B$ as above, and consider the box $\psi^{-1}(W)$, of volume $h\vol W\in[1-\tau,1)$. Every point $p\in q^{-1}\Lambda\cap\psi^{-1}(W)$ gives an element $p+\Lambda\in E$. Two such points are distinct modulo $\Lambda$, because their difference has product of coordinates less than $h\vol W<1$ in absolute value. Hence $\abs E\ge\#(q^{-1}\Lambda\cap\psi^{-1}(W))$, and \cref{lem:Counting,lem:Codifferent} give
    \begin{equation*}
        \abs E\ge\frac{q^r}{\Delta}\Bigl((1-\tau)(1-C\tau)-\frac{[C\log(2r/\tau)]^r}{(q/R)^r}\Bigr). \qedhere
    \end{equation*}
\end{proof}

\begin{proposition}
    \label{prop:IdealLattice}
    Let $K$ be a totally real field of degree $r\ge2$ and root discriminant $R$. There is a union of at most $\Delta\rho_K+1$ cosets of $\Lambda=\sigma(\OK)$ that meets every open box of volume one in $\R^r$, where
    \begin{equation*}
        \rho_K\coloneqq2r\log r+C\,r\bigl(\log\log(3r)+\log(2R)\bigr).
    \end{equation*}
\end{proposition}

\begin{proof}
    Let $\tau\coloneqq c/\log(2r)$ with a sufficiently small absolute $c>0$, so that $C\tau\le1/4$ in \eqref{eq:TestMass}, and then $q\coloneqq\lceil C_0R\log(2r)\rceil$ with $C_0$ sufficiently large. Since $\log(2r/\tau)\le C\log(2r)$, we get $[CR\log(2r/\tau)/q]^r\le128^{-r}\le\min\{1/4,1/\log(2r)\}$. Hence, by \eqref{eq:TestMass}, every test set $E\in\calE$ satisfies $\abs E/q^r\ge(1-\theta)/\Delta$ with a relative loss $\theta\le\min\{1/2,\,C'/\log(2r)\}$, for all $r\ge2$. By \eqref{eq:NumberTests}, $\log\abs\calE\le2r\log r+Cr(\log(2R)+\log\log(3r))$. Choose $n\coloneqq\lceil\Delta\rho_K\rceil$ elements of $G$ independently and uniformly. A fixed test set is missed with probability at most $\exp(-n(1-\theta)/\Delta)\le\exp(-(1-\theta)\rho_K)$. Since $\theta\le C'/\log(2r)$, we have $2\theta r\log r\le2C'r$; together with $\theta\le1/2$ this gives $(1-\theta)\rho_K\ge2r\log r-2C'r+\frac C2r(\log\log(3r)+\log(2R))$, so the union bound over $\calE$ succeeds if the constant in $\rho_K$ is large. The union of the chosen cosets meets every open box of volume one.
\end{proof}

\subsection{Fields with small root discriminant}
\label{sec:Fields}

We choose the degree $r$ and the field $K$ so that $r=d+O(d/\log d)$, which gives $2r\log r=2d\log d+O(d)$, and $R=O(\log d)$, which keeps the contribution $Cr\log(2R)$ of the discriminant at $O(d\log\log d)$.

\begin{lemma}
    \label{lem:Fields}
    \begin{enumerate}[label=\textup{(\alph*)}]
        \item There is $m_0$ such that for every power of two $m\ge m_0$ there is a totally real field $K_m$ of degree $m$ with $\rd K_m\le1059$.
        \item For every integer $s\ge2$ there is a totally real field $F_s$ of degree $s$ with $\rd F_s\le64s$.
        \item If $K$ and $F$ are totally real fields of coprime degrees, then their compositum $KF$ is totally real of degree $[K:\Q][F:\Q]$, and $\rd(KF)\le\rd(K)\rd(F)$.
    \end{enumerate}
\end{lemma}

\begin{proof}
    (a) Martinet \cite{Martinet78} constructed a totally real field $k_0$ whose degree is a power of two and whose Hilbert $2$-class field tower $k_0\subset k_1\subset k_2\subset\cdots$ is infinite; see \cite[Section~3.2]{BelolipetskyLubotzky12}, where its root discriminant $1058.56\ldots$ is recorded. Each $k_n$ is Galois over $k_0$ and unramified over $k_0$ at all places, including the infinite ones, so $k_n$ is totally real and $\rd k_n=\rd k_0$ \cite[Chapter~III, \S2]{Neukirch99}. The group $\operatorname{Gal}(k_n/k_0)$ is a $2$-group of order $[k_n:k_0]\to\infty$, and a finite $2$-group has subgroups of every order dividing its order. The corresponding intermediate fields have every degree $2^j[k_0:\Q]$ up to $[k_n:\Q]$ and the same root discriminant.

    (b) Let $p_0=1$, $p_1=x$, $p_{j+1}=xp_j-p_{j-1}$, so that $p_j(2\cos\theta)=\sin((j+1)\theta)/\sin\theta$, and let $f\coloneqq p_s-3p_{s-1}$. At the zeros $2\cos(j\pi/s)$, $1\le j<s$, of $p_{s-1}$ we have $f=(-1)^j$, and \mbox{$f(-2)=(-1)^s(4s+1)$}, $f(2)=1-2s<0$. Counting sign changes gives $s-1$ zeros in $(-2,2)$ and one zero $\lambda>2$. If $f$ were reducible, some monic irreducible factor would have all its zeros in $(-2,2)$. For such a zero $\beta=z+z^{-1}$, all conjugates of the algebraic integer $z$ have absolute value one, and $f(\beta)=0$ reads $z^{s+1}-z^{-s-1}=3(z^s-z^{-s})$. The algebraic integer $w=z^s-z^{-s}$ is nonzero (otherwise $z^{2s}=z^{2s+2}=1$, so $z=\pm1$ and $\beta=\pm2$), and all its conjugates have absolute value at most $2/3$, which contradicts $\abs{\Nm(w)}\ge1$. Hence $F_s=\Q(\lambda)$ is totally real of degree $s$. Let $q_0=1$ and $q_j=p_j-3p_{j-1}$ for $j\ge1$. The elements $q_0(\lambda),q_1(\lambda)$ and $(q_j-q_{j-2})(\lambda)$, $2\le j<s$, are monic polynomials of degrees $0,1,\dots,s-1$ in $\lambda$ and form a basis of $\Z[\lambda]$. At the zeros $2\cos\theta\in(-2,2)$ we have $(q_j-q_{j-2})(2\cos\theta)=2\cos(j\theta)-6\cos((j-1)\theta)$ and $\abs{q_1}\le5$. At $\lambda$, the sequence $q_j(\lambda)$ satisfies the same recursion as $p_{s-1-j}(\lambda)/p_{s-1}(\lambda)$ with the same initial values, since $p_s(\lambda)=3p_{s-1}(\lambda)$; as $p_j(\lambda)$ is positive and increasing in $j$, the values $q_j(\lambda)$ with $0\le j<s$ lie in $(0,1]$, while $q_s(\lambda)=f(\lambda)=0$. Hence all basis elements have absolute value at most $8$ in all embeddings, and Hadamard's inequality gives $D_{F_s}\le\operatorname{disc}\Z[\lambda]\le(8\sqrt s)^{2s}$.

    (c) Since the degrees are coprime, $K$ and $F$ are linearly disjoint, the embeddings of $KF$ are the pairs of embeddings of $K$ and $F$, and $KF$ is totally real. The products of integral bases generate an order whose embedding matrix is the Kronecker product of the embedding matrices of $\mathcal O_K$ and $\mathcal O_F$. Hence $D_{KF}\le D_K^{[F:\Q]}D_F^{[K:\Q]}$.
\end{proof}

\begin{proof}[Proof of \cref{thm:Ell}]
    We may assume $d\ge d_0$, using \eqref{eq:BukhChao} for smaller $d$. Let $m$ be the largest power of two with $m\le d/\log d$; then $m\ge m_0$ and $m>d/(2\log d)$. Let $s$ be the smallest odd integer with $s\ge d/m$, so that $s\le2\log d+2$ and $r\coloneqq ms$ satisfies $d\le r<d+2m\le d+2d/\log d$. By \cref{lem:Fields}, $K\coloneqq K_mF_s$ is totally real of degree $r$ with $\rd K\le1059\cdot64s\le C\log d$. By \cref{prop:IdealLattice} and \cref{lem:PeriodicToCube},
    \begin{equation*}
        \eps N(\eps,r)\le\rho_K+\Delta^{-1}\le2r\log r+Cr\log\log(3r)\le2d\log d+Cd\log\log(3d)
    \end{equation*}
    for all $\eps\in(0,1)$, where we used $2r\log r\le2(d+2d/\log d)\log(2d)\le2d\log d+Cd$. Finally $N(\eps,d)\le N(\eps,r)$ by \cref{lem:Basic}(b), and letting $\eps\downarrow0$ gives the bound for $\ell_d$.
\end{proof}

\begin{remark}
    \label{rem:FiniteHitting}
    The proof reduces $\ell_r$, for the fields above, to a finite hitting set problem in the group $G$, which has size $\exp(O(r\log\log r))$. The \emph{fractional hitting number} of the test sets of \cref{lem:Tests} is the smallest total weight of nonnegative weights on $G$ for which every test set receives weight at least one. The uniform weights show that it is at most $(1+o(1))\Delta$. Every set of $k$ elements of $G$ that meets every test set gives $\ell_r\le k/\Delta$ by \cref{lem:PeriodicToCube}. Independent uniform choices, as in \cref{prop:IdealLattice}, use $(2+o(1))\Delta\,r\log r$ elements because of the number of tests; a linear bound $\ell_d=O(d)$ would follow from such a set of $O(r\Delta)$ elements.
\end{remark}

\section{Open problems}
\label{sec:Conclusion}

We summarize what remains open, in the order of the parameter $T=1/\eps$. Two open problems connect the following paragraphs: the size of disjunct matrices and the growth of $\ell_d$.

\paragraph{The first phase.}
For $4\le T\le\sqrt d$ the lower bound in \eqref{eq:FixedEps} and the upper bound \eqref{eq:FirstPhaseIntro} differ by a factor of order $\min\{\log(2T),\log(2d)/\log(2T)\}$, which tends to infinity precisely when $T\to\infty$ and $\log T=o(\log d)$. By \cref{cor:Equivalence}, an upper bound of the order of this lower bound is equivalent to $t(r,D)\lesssim r^2\log D/\log r$ for all $2\le r\le\sqrt D$, that is, to the sharpness of the known lower bound for disjunct matrices. By \eqref{eq:GdBound}, $F$ would then be sharp in the whole range $4\le T\le d^{\log_2L}$.

\paragraph{The beginning of the later phases.}
Without condition~(i) of \cref{cor:Equivalence}, the upper and lower bounds proved in \cref{prop:UniformRefined} differ for $\alpha\le\log_2L$ by at most a factor $C\min\{v,L/v\}^{1/(2^k-1)}$. As $T$ approaches $T_{k-1}$ from the right, the $v$-dependent factor tends to one. It attains its maximum $L^{1/(2(2^k-1))}$ at $v=\sqrt L$. For $k\ge2$ this maximum is at most $L^{1/6}$. The hatching in \cref{fig:PhaseDiagram} marks the regions near the lower boundaries of the shifted phases where this factor can grow.

\paragraph{Beyond the transition.}
For $T\ge4$ and $\alpha\ge\log_2L$, \cref{prop:Transition,thm:Ell} give
\begin{equation*}
    c\,\frac d\eps\le N(\eps,d)\le C\,\frac d\eps\min\Bigl\{\log(2+\alpha-\log_2L),\ \log d\Bigr\}.
\end{equation*}
By the upper bound, $N(\eps,d)$ can reach the order $(d/\eps)\log d$ only if $\alpha\ge d^{c'}$ for some $c'>0$ and large $d$, that is, $\eps\le d^{-d^{c'}}$. Bukh and Chao \cite[\S4]{BukhChao22} suspect that $\ell_d\asymp d\log d$. If this holds, how small must $\eps$ be for $N(\eps,d)$ to reach this larger order?

\paragraph{The constant $\ell_d$.}
The bounds $\frac2e\,d<\ell_d\le(2+o(1))d\log d$ leave a gap of order $\log d$. A lower bound of order $d\log d$ would show, by \cref{cor:Equivalence}, that the uniform estimate $N(1/T,d)\asymp F(d,T)$ fails, and that the logarithmic factor in \cref{thm:Uniform} is sharp in the sense of \eqref{eq:KdEquivalence}. Conversely, by \cref{rem:FiniteHitting}, the fractional hitting number of the finite systems of \cref{sec:AsymptoticConstant} is at most $(1+o(1))\det\Lambda$, and a hitting set of size $O(r\det\Lambda)$, where $r$ is the degree of the number field in \cref{sec:AsymptoticConstant}, would give $\ell_d=O(d)$. Can one choose $O(r\det\Lambda)$ elements of the finite group in \cref{rem:FiniteHitting} so that every test set contains at least one of them?

\section*{Acknowledgments}
The author used Anthropic's Claude and OpenAI's Codex to assist with literature research, proof development and checking, and manuscript preparation. The author retains full responsibility for the manuscript, including all mathematical claims and references.

\bibliographystyle{alpha}
\bibliography{References}
\end{document}